\pdfoutput=1
\documentclass[pdflatex,sn-mathphys-num]{sn-jnl}

\usepackage{graphicx}%
\graphicspath{{figures/}{figures/}}
\usepackage{multirow}%
\usepackage{amsmath,amssymb,amsfonts}%
\usepackage{amsthm}%
\usepackage[title]{appendix}%
\usepackage{xcolor}%
\usepackage{booktabs}%
\makeatletter
\let\Hy@savedcaption\caption
\makeatother
\usepackage{algorithm}%
\usepackage{algorithmicx}%
\usepackage{algpseudocode}%
\makeatletter
\let\caption\Hy@savedcaption
\def\Hy@float@caption{%
  \ifx\Hy@float@currentHref\@undefined
    \hyper@makecurrent{\@captype}%
    \global\let\Hy@float@currentHref\@currentHref
  \else
    \let\@currentHref\Hy@float@currentHref
  \fi
  \float@caption
}%
\let\HyOrg@float@makebox\float@makebox
\let\float@makebox\HyNew@float@makebox
\renewcommand{\theHALG@line}{\arabic{algorithm}.\arabic{ALG@line}}
\makeatother
\usepackage{dsfont}%
\usepackage{xspace}
\usepackage{orcidlink}
\usepackage{hyperref}
\makeatletter
\AddToHook{env/appendices/begin}{%
  \gdef\theHfigure{\@Alph\c@section\arabic{figure}}%
  \gdef\theHtable{\@Alph\c@section\arabic{table}}%
  \gdef\theHequation{\@Alph\c@section\arabic{equation}}%
}
\def\toclevel@subparagraph{2}
\makeatother
\DeclareFontShape{OT1}{cmr}{bx}{sc}{<->ssub*cmr/bx/n}{}
\DeclareFontShape{OT1}{cmr}{bx}{scit}{<->ssub*cmr/bx/it}{}
\usepackage{upgreek}
\usepackage{bm}
\usepackage{makecell}
\usepackage{enumitem}

\newgeometry{scale=0.8}

\DeclareRobustCommand{\fbpinn}{\texorpdfstring{\textsc{FBPINN}}{FBPINN}\xspace}
\DeclareRobustCommand{\fbpinns}{\texorpdfstring{\textsc{FBPINNs}}{FBPINNs}\xspace}
\DeclareRobustCommand{\mlfbpinn}{\texorpdfstring{\textsc{ML-FBPINN}}{ML-FBPINN}\xspace}
\DeclareRobustCommand{\mlfbpinns}{\texorpdfstring{\textsc{ML-FBPINNs}}{ML-FBPINNs}\xspace}

\DeclareRobustCommand{\newmethod}{\texorpdfstring{\textsc{RC-FBPINN}}{RC-FBPINN}\xspace}
\DeclareRobustCommand{\newmethods}{\texorpdfstring{\textsc{RC-FBPINNs}}{RC-FBPINNs}\xspace}

\newcommand{\bx}{\mathbf{x}}
\newcommand{\bmu}{\bm{\upmu}}
\newcommand{\iu}{\mathrm{i}}
\newcommand{\norm}[1]{\lVert #1 \rVert}
\newcommand{\uref}{u_{\mathrm{ref}}}

\usepackage{nicefrac}
\usepackage[capitalize,noabbrev,nameinlink]{cleveref}

\usepackage{tikz}
\usetikzlibrary{shapes.geometric, arrows.meta, positioning, calc, fit, backgrounds, decorations.pathmorphing}

\usepackage{pgfplotstable}
\pgfplotsset{compat=1.18}
\pgfkeys{/pgf/number format/err sci/.style={
    sci, sci zerofill, precision=2,
    sci generic={mantissa sep=\times, exponent={10^{##1}}},
}}

\theoremstyle{definition}
\newtheorem{definition}{Definition}[section]

\theoremstyle{remark}
\newtheorem{remark}[definition]{Remark}

\newcommand{\errread}[5]{%
    \edef\errk{#3}\edef\errkeys{#4}\edef\errcolumns{#5}%
    \pgfplotstableread[col sep=comma]{#2}\errtable
    \pgfplotstablegetrowsof{\errtable}%
    \pgfmathtruncatemacro\errlast{\pgfplotsretval-1}%
    \foreach \row in {0,...,\errlast} {%
        \ifx\errk\empty
            \def\pgfmathresult{1}%
        \else
            \pgfplotstablegetelem{\row}{k}\of\errtable
            \pgfmathparse{abs(\pgfplotsretval-#3) < 0.25}%
        \fi
        \ifdim\pgfmathresult pt>0.5pt
            \gdef\errkey{#1}%
            \foreach \errcol in \errkeys {%
                \pgfplotstablegetelem{\row}{\errcol}\of\errtable
                \xdef\errkey{\errkey @\pgfplotsretval}%
            }%
            \foreach \errcol in \errcolumns {%
                \pgfplotstablegetelem{\row}{\errcol}\of\errtable
                \expandafter\xdef\csname err@\errkey @\errcol\endcsname{\pgfplotsretval}%
            }%
        \fi
    }%
}

\newcommand{\errcell}[4]{%
    \pgfmathfloatparsenumber{\csname err@#1@#2@#3\endcsname}\let\errval\pgfmathresult
    \edef\errmethods{#4}%
    \ifx\errmethods\empty\def\errbest{0}\else\def\errbest{1}\fi
    \foreach \errother in \errmethods {%
        \pgfmathfloatparsenumber{\csname err@#1@\errother @#3\endcsname}%
        \pgfmathfloatlessthan{\pgfmathresult}{\errval}%
        \ifpgfmathfloatcomparison\global\def\errbest{0}\fi
    }%
    \if1\errbest
        $\mathbf{\pgfmathprintnumber[err sci]{\csname err@#1@#2@#3\endcsname}}$%
    \else
        $\pgfmathprintnumber[err sci]{\csname err@#1@#2@#3\endcsname}$%
    \fi
}

\def\heterrglobalmethods{FBPINNs,MFBPINN,MFBPINN+}
\def\heterrglobalcolumns{Re_L2,Re_energy,Im_L2,Im_energy}

\newcommand{\heterrglobalrow}[2]{%
    \errcell{hetg@whole domain}{#1}{#2_L2}{\heterrglobalmethods} & \errcell{hetg@whole domain}{#1}{#2_energy}{\heterrglobalmethods} &
    \errcell{hetg@inclusion}{#1}{#2_L2}{\heterrglobalmethods}    & \errcell{hetg@inclusion}{#1}{#2_energy}{\heterrglobalmethods}%
}

\newcommand{\heterrglobaltable}[1]{%
    \errread{hetg}{#1}{}{region,method}{\heterrglobalcolumns}%
    \begin{tabular}{llcccc}
        \toprule
                        &    & \multicolumn{2}{c}{$\Omega_\mathrm{phys}$} & \multicolumn{2}{c}{$\Omega_{\mathrm{inc}}$} \\
        \cmidrule(lr){3-4}\cmidrule(l){5-6}
        \textbf{Method} &    & $L^2$ & $\varepsilon_k$      & $L^2$ & $\varepsilon_k$                     \\
        \midrule
        \multirow{2}{*}{\fbpinns}
                        & Re & \heterrglobalrow{FBPINNs}{Re}                                                \\
                        & Im & \heterrglobalrow{FBPINNs}{Im}                                                \\
        \midrule
        \multirow{2}{*}{\mlfbpinns}
                        & Re & \heterrglobalrow{MFBPINN}{Re}                                                \\
                        & Im & \heterrglobalrow{MFBPINN}{Im}                                                \\
        \midrule
        \multirow{2}{*}{\newmethods}
                        & Re & \heterrglobalrow{MFBPINN+}{Re}                                               \\
                        & Im & \heterrglobalrow{MFBPINN+}{Im}                                               \\
        \bottomrule
    \end{tabular}%
}

\def\errDcolumns{gR_L2,gI_L2,gR_H1k,gI_H1k,DR_L2,DI_L2,DR_H1k,DI_H1k,amp,phase}

\def\errDbold{}
\newcommand{\errDrow}[1]{%
    \errcell{errD@NG}{FBPINN}{#1}{\errDbold}   & \errcell{errD@NG}{Average}{#1}{\errDbold}   &
    \errcell{errD@NG}{Additive}{#1}{\errDbold} &
    \errcell{errD@Adam}{FBPINN}{#1}{\errDbold}   & \errcell{errD@Adam}{Average}{#1}{\errDbold} &
    \errcell{errD@Adam}{Additive}{#1}{\errDbold}%
}

\newif\iferrDshowD
\newcommand{\adamngerrtable}[1]{%
    \errread{errD}{#1}{}{optimizer,method}{\errDcolumns}%
    \begin{tabular}{llcccccc}
        \toprule
                        &                      & \multicolumn{3}{c}{NGD}
                        & \multicolumn{3}{c}{Adam}                                                                \\
        \cmidrule(lr){3-5}\cmidrule(l){6-8}
                        & \textbf{Error}       & \fbpinns & \mlfbpinns & \newmethods
                        & \fbpinns & \mlfbpinns & \newmethods                                                       \\
        \midrule
        \multirow{4}{*}{$\Omega_\mathrm{phys}$}
                        & $L^2$ (Re)       & \errDrow{gR_L2}                                                  \\
                        & $L^2$ (Im)       & \errDrow{gI_L2}                                                  \\
                        & $\varepsilon_k$ (Re) & \errDrow{gR_H1k}                                                 \\
                        & $\varepsilon_k$ (Im) & \errDrow{gI_H1k}                                                 \\
        \iferrDshowD
        \midrule
        \multirow{6}{*}{$D$}
                        & $L^2$ (Re)       & \errDrow{DR_L2}                                                  \\
                        & $L^2$ (Im)       & \errDrow{DI_L2}                                                  \\
                        & $\varepsilon_k$ (Re) & \errDrow{DR_H1k}                                                 \\
                        & $\varepsilon_k$ (Im) & \errDrow{DI_H1k}                                                 \\
                        & $E_{\mathrm{amp}}$   & \errDrow{amp}                                                    \\
                        & $E_{\mathrm{phase}}$ & \errDrow{phase}                                                  \\
        \fi
        \bottomrule
    \end{tabular}%
}

\newif\ifparamerrglobalamp
\def\paramerrmethods{FBPINN,AV,ADD}
\def\paramerrerrors{gR_L2,gI_L2,g_energy,fR_L2,fI_L2,f_energy,f_amp,f_phase}
\def\paramerrstats{mean,std,min,max}

\newcommand{\paramerrread}[2]{%
    \pgfplotstableread[col sep=comma]{#1}\errtable
    \pgfplotstablegetrowsof{\errtable}%
    \pgfmathtruncatemacro\errlast{\pgfplotsretval-1}%
    \foreach \row in {0,...,\errlast} {%
        \pgfplotstablegetelem{\row}{k}\of\errtable
        \pgfmathparse{abs(\pgfplotsretval-#2) < 0.25}%
        \ifdim\pgfmathresult pt>0.5pt
            \foreach \errmethod in \paramerrmethods {%
                \foreach \errname in \paramerrerrors {%
                    \foreach \errstat in \paramerrstats {%
                        \pgfplotstablegetelem{\row}{\errmethod_\errname_\errstat}\of\errtable
                        \expandafter\xdef\csname err@param@\errmethod @\errname_\errstat\endcsname{\pgfplotsretval}%
                    }%
                }%
            }%
        \fi
    }%
}

\newcommand{\paramerrrow}[2]{%
    \errcell{param}{#1}{#2_mean}{\paramerrmethods} & \errcell{param}{#1}{#2_std}{\paramerrmethods} &
    \errcell{param}{#1}{#2_min}{\paramerrmethods}  & \errcell{param}{#1}{#2_max}{\paramerrmethods}%
}

\newcommand{\paramerrgroup}[2]{%
    \multirow{3}{*}{#2} & \fbpinns   & \paramerrrow{FBPINN}{#1} \\
                        & \mlfbpinns & \paramerrrow{AV}{#1}     \\
                        & \newmethods & \paramerrrow{ADD}{#1}%
}

\newcommand{\paramerrtable}[2][14]{%
    \ifparamerrglobalamp\edef\paramerrerrors{\paramerrerrors,g_amp,g_phase}\fi
    \paramerrread{#2}{#1}%
    \begin{tabular}{llcccc}
        \toprule
        \textbf{Error} & \textbf{Method} & \textbf{Mean} & \textbf{Std} & \textbf{Min} & \textbf{Max} \\
        \midrule
        \multicolumn{6}{c}{$\Omega_\mathrm{phys}$}                                                         \\
        \midrule
        \paramerrgroup{gR_L2}{$L^2$ (Re)}                                                \\
        \cmidrule{2-6}
        \paramerrgroup{gI_L2}{$L^2$ (Im)}                                                \\
        \cmidrule{2-6}
        \paramerrgroup{g_energy}{$\varepsilon_k$}                                            \\
        \ifparamerrglobalamp
        \cmidrule{2-6}
        \paramerrgroup{g_amp}{$E_{\mathrm{amp}}$}                                            \\
        \cmidrule{2-6}
        \paramerrgroup{g_phase}{$E_{\mathrm{phase}}$}                                        \\
        \fi
        \midrule
        \multicolumn{6}{c}{$D$}                                                              \\
        \midrule
        \paramerrgroup{fR_L2}{$L^2$ (Re)}                                                \\
        \cmidrule{2-6}
        \paramerrgroup{fI_L2}{$L^2$ (Im)}                                                \\
        \cmidrule{2-6}
        \paramerrgroup{f_energy}{$\varepsilon_k$}                                            \\
        \cmidrule{2-6}
        \paramerrgroup{f_amp}{$E_{\mathrm{amp}}$}                                            \\
        \cmidrule{2-6}
        \paramerrgroup{f_phase}{$E_{\mathrm{phase}}$}                                        \\
        \bottomrule
    \end{tabular}%
}
\tikzset{labeled grid label/.style={font=\bfseries, text height=1.8ex, text depth=0.5ex}}
\pgfkeys{/labeledgrid/.is family, /labeledgrid,
    width/.store in=\lgwidth,          width=0.95\linewidth,
    col first/.store in=\lgcolfirst,   col first=0.129,
    col last/.store in=\lgcollast,     col last=0.786,
    row first/.store in=\lgrowfirst,   row first=0.224,
    row last/.store in=\lgrowlast,     row last=0.749,
    trim left/.store in=\lgtrimleft,   trim left=0,
    trim top/.store in=\lgtrimtop,     trim top=0,
}
\newcommand{\labeledgrid}[4][]{%
    \begingroup
    \pgfkeys{/labeledgrid,#1}%
    \edef\lgincludeopts{width=\noexpand\lgwidth, trim=\lgtrimleft\space 0 0 \lgtrimtop, clip}%
    \begin{tikzpicture}
        \node[anchor=south west, inner sep=0] (img) at (0,0) {\expandafter\includegraphics\expandafter[\lgincludeopts]{#2}};
        \begin{scope}[x={(img.south east)}, y={(img.north west)}]
            \if\relax\detokenize{#3}\relax\else
                \foreach \lglabel [count=\lgi] in {#3} {\xdef\lgn{\lgi}}%
                \foreach \lglabel [count=\lgi] in {#3} {%
                    \pgfmathsetmacro\lgpos{\lgcolfirst + (\lgi-1)*(\lgcollast-\lgcolfirst)/max(\lgn-1,1)}%
                    \node[labeled grid label, anchor=south] at (\lgpos, 1) {\lglabel};
                }%
            \fi
            \if\relax\detokenize{#4}\relax\else
                \foreach \lglabel [count=\lgi] in {#4} {\xdef\lgn{\lgi}}%
                \foreach \lglabel [count=\lgi] in {#4} {%
                    \pgfmathsetmacro\lgpos{\lgrowfirst + (\lgi-1)*(\lgrowlast-\lgrowfirst)/max(\lgn-1,1)}%
                    \node[labeled grid label, anchor=south, rotate=90] at (0, 1-\lgpos) {\lglabel};
                }%
            \fi
        \end{scope}
    \end{tikzpicture}%
    \endgroup
}

\theoremstyle{thmstyleone}%
\theoremstyle{thmstyletwo}%

\theoremstyle{thmstylethree}%

\DeclareMathOperator*{\argmin}{argmin}

\numberwithin{equation}{section}

\algrenewcommand{\algorithmicensure}{\textbf{Return:}}

\let\originalleft\left
\let\originalright\right
\renewcommand{\left}{\mathopen{}\mathclose\bgroup\originalleft}
\renewcommand{\right}{\aftergroup\egroup\originalright}

\makeatletter
\def\runinparagraphfont{\reset@font\fontsize{10bp}{12bp}\bfseries\itshape\selectfont}%
\renewcommand\paragraph{\@startsection{paragraph}{4}{\z@}%
                                      {-12pt \@plus -4pt \@minus-2pt}%
                                      {-0.7em}%
                                      {\runinparagraphfont}}
\makeatother

\begin{document}

\title[Residual-correction \fbpinns (\newmethods)]{%
    Residual-Correction Training for Finite Basis Physics-Informed
    Neural Networks (\newmethods): Parametric Helmholtz Problems with Perfectly Matched Layers}

\author*[1]{\fnm{Victorita} \sur{Dolean}\,\orcidlink{0000-0002-5885-1903}}\email{v.dolean.maini@tue.nl}
\equalcont{These authors contributed equally to this work.}

\author[2]{\fnm{Daria} \sur{Hrebenshchykova}\,\orcidlink{0009-0006-0190-7052}}\email{daria.hrebenshchykova@inria.fr}
\equalcont{These authors contributed equally to this work.}

\author[2]{\fnm{Stéphane} \sur{Lanteri}\,\orcidlink{0000-0001-6394-0487}}\email{stephane.lanteri@inria.fr}
\equalcont{These authors contributed equally to this work.}

\author[3]{\fnm{Victor} \sur{Michel-Dansac}\,\orcidlink{0000-0002-3859-8517}}\email{victor.michel-dansac@inria.fr}
\equalcont{These authors contributed equally to this work.}

\affil*[1]{\orgdiv{Department of Mathematics and Computer Science}, \orgname{Eindhoven University of Technology}, \orgaddress{\city{Eindhoven}, \country{The Netherlands}}}

\affil[2]{\orgdiv{Atlantis project-team}, \orgname{Université Côte d'Azur, Inria, CNRS, LJAD}, \orgaddress{ \city{Sophia-Antipolis}, \country{France}}}

\affil[3]{\orgdiv{Macaron project-team}, \orgname{Université de Strasbourg, CNRS, Inria, IRMA}, \orgaddress{ \city{Strasbourg}, \country{France}}}

\abstract{Physics-Informed Neural Networks (PINNs) offer a mesh-free framework
    for solving partial differential equations but often face significant
    training difficulties when applied to high-frequency time-harmonic wave problems
    such as the Helmholtz equation. Domain-decomposition approaches,
    including Finite Basis PINNs (\fbpinns) and their multilevel extension
    (\mlfbpinns), have recently been proposed to improve scalability by combining local neural approximations across overlapping subdomains.
    In this work, we introduce a new training strategy for \mlfbpinns,
    referred to as \newmethods, in which the levels of the multilevel
    architecture are trained sequentially rather than simultaneously.
    Each level is interpreted as a residual correction that approximates
    the remaining PDE residual left by the previous levels.
    This formulation leads to a sequence of better-scaled
    optimization problems and improves training stability for oscillatory
    solutions.

    The approach is applied to the Helmholtz equation with perfectly
    matched layers (PMLs) to model wave propagation in unbounded domains.
    Combined with feature-enriched neural representations and
    natural gradient optimization, the proposed method enables accurate
    neural approximations of high-frequency wavefields.
    Numerical experiments on five Helmholtz test cases, including
    parametric problems with one and two moving sources and a heterogeneous
    medium, demonstrate improved convergence and robustness compared with
    standard \mlfbpinn training. In the parametric cases, the trained network
    also becomes cheaper than a finite difference solver of matched accuracy after a certain number of parametric simulations.}


\maketitle

\section{Introduction}
\label{sec:introduction}

Wave propagation phenomena appear across a wide range of scientific and
engineering disciplines, including acoustics, electromagnetics, and seismic
imaging. In the frequency domain, these processes are commonly described by
the Helmholtz equation, which has therefore become a central model in wave
physics. Its numerical solution has been extensively studied using classical
approaches such as finite difference (FD) schemes~\cite{fd_helmholtz_1,fd_helmholtz_2}
and finite element methods (FEM)~\cite{fem_helmholtz_1,fem_helmholtz_2}.

Despite this long-standing progress, efficiently solving the Helmholtz
equation remains challenging, particularly in the high-frequency regime. As
the wavenumber increases, the solution becomes highly oscillatory and the
discretization must resolve a wavelength $\lambda \propto 1/\omega$ across the whole
domain, so that the number of degrees of freedom grows rapidly as the frequency $\omega$ increases.
Both FD and FEM approaches then lead to increasingly large and
ill-conditioned linear systems, which can become prohibitively expensive to
assemble and solve in practical simulations.
Hence, the difficulty in approximating a high-frequency Helmholtz equation
lies less in the discretization,
even though the pollution effect requires the
number of points per wavelength to grow with the wavenumber~\cite{fem_helmholtz_1},
than in the solution of the resulting
indefinite linear system, and a large body of literature is devoted to it.
We mention for instance shifted-Laplacian
preconditioners~\cite{erlangga2004shifted}, sweeping and source-transfer
preconditioners~\cite{engquist2011sweeping}, and domain-decomposition methods with
absorbing transmission conditions and spectral coarse
spaces~\cite{gander2019class,bootland2021comparison,bootland2023geneo};
see~\cite{dolean2026guided,dolean2025spectral} for recent overviews.
On the application side, the difficulty is especially
acute in seismic problems, where the frequency-domain Helmholtz equation
is the forward model of seismic imaging and full-waveform inversion
(FWI)~\cite{pratt1999,sirgue2004,tournier2022geophysics}.
Here, accurate wavefield solutions are required for many sources
and many frequencies, and each problem typically demands its own
matrix factorization~\cite{marfurt1984}.

In recent years, machine learning approaches have emerged as an alternative
paradigm for solving parameter-dependent partial differential equations (PDEs).
An example of such a PDE is the Helmholtz equation,
with the source location as parameter.
In particular, Physics-Informed Neural Networks (PINNs), introduced in~\cite{pinns1,pinns2},
approximate the solution of a PDE by training a neural network, minimizing a loss
function that incorporates the differential operator.
A key advantage of PINNs is that they produce a continuous,
mesh-free approximation of the solution over the entire domain, which makes
them attractive for irregular geometries, parametric problems, and inverse
problems. These properties have motivated their use for frequency-domain
wavefield modeling in geophysics, where PINNs solve the Helmholtz equation
for isotropic and anisotropic media~\cite{song2022versatile} and provide
meshless wavefield solutions in complex domains~\cite{huang2025operators}.

Despite these appealing properties, standard PINNs face several well-known
difficulties, when applied to wave problems. Training corresponds to a highly
nonconvex optimization problem, and fully connected networks exhibit a
\emph{spectral bias}~\cite{Spectral_bias_first,Spectral_bias_2020}, which makes them learn
low-frequency components of the target function much faster than high-frequency
ones. Since Helmholtz solutions in the high-wavenumber regime are dominated by
high-frequency oscillations, this bias makes them particularly hard to
approximate with neural networks.
The difficulty is further amplified in heterogeneous media,
where sharp velocity variations may generate fine-scale features in the
wavefield~\cite{song2022swish,wu2023helmholtz}. Overcoming spectral bias is
thus the unifying objective of most of the methodological developments
discussed below.

To improve the scalability and accuracy of PINNs, several complementary
strategies have been proposed. A first family enriches the input
representation using Fourier feature mappings, which lift the coordinates into
a higher-dimensional space of sinusoids and allow the network to capture
high-frequency components more effectively~\cite{FF_first,FF_chai_2024}. This
idea has been adapted to seismic wavefield simulation to recover accurate
multi-frequency solutions~\cite{song2023fourierfeature}. A second family
modifies the activation functions of the neural network.
For instance, sinusoidal activations such as SIREN and adaptive sine activations~\cite{adaptive_activ_func,siren_activ_func}
are better
matched to the oscillatory nature of the Helmholtz solution. A third family
exploits frequency-continuation strategies inspired by multiscale FWI, in
which a network trained at a low frequency is progressively refined toward
higher frequencies, as in the frequency-upscaling and neuron-splitting
approach of~\cite{huang2022pinnup}. More recently, neural-operator approaches
have been used to learn frequency-domain solution maps,
see for instance~\cite{huang2025operators,ma2026picno}.
Neural operators can also be combined with classical solvers in hybrid
methods;
the reliability of such methods depends on the training strategy
as much as on the architecture~\cite{wu2026reliable}.

Another important research direction is domain decomposition. Non-overlapping
approaches, such as extended PINNs~\cite{XPINNs} and conservative PINNs~\cite{cPINNs}, decompose the computational domain into smaller
regions coupled through interface conditions. In this work, we focus on
Finite Basis Physics-Informed Neural Networks (\fbpinns), introduced
in~\cite{fbpinns}, which decompose the computational domain into overlapping
subdomains and represent the solution as a
combination of local neural networks. The key benefit in the high-frequency
regime is that per-subdomain input normalization rescales the local problem,
so that globally high-frequency content becomes locally low-frequency.
This reduces the spectral bias of each local network,
although by how much depends on the architecture and on the loss~\cite{dolean2026gated}.
Building on this idea, multilevel domain-decomposition architectures have been proposed
in~\cite{multilevel}. These multilevel \fbpinns (\mlfbpinns) introduce a
hierarchy of overlapping decompositions inspired by classical multilevel
Schwarz methods in numerical analysis; the link between \fbpinns and Schwarz
methods is made precise in~\cite{dolean2024fbpinnschwarz}.
This enables the network to capture
solution features at multiple spatial scales and restores global
communication between subdomains through the coarse levels when many
subdomains are used. Beyond this line of work, several closely related
extensions have been explored, including ELM-FBPINNs (an efficient multilevel
random feature method)~\cite{mfbpinns_ref_1},
whose conditioning can be improved by local
feature filtering~\cite{vanbeek2025filtering}, and multifidelity
domain-decomposition methods~\cite{mfbpinn_ref_2}, which generalize the
multilevel idea by incorporating random feature representations or combining
information from different fidelity levels. These works highlight the
flexibility of multilevel and hierarchical strategies in physics-informed
learning frameworks.

In this work, we revisit the \mlfbpinn architecture from the
perspective of multilevel residual-correction methods. Instead of training all
levels of the \mlfbpinn architecture simultaneously, as proposed
in~\cite{multilevel}, we introduce a new training paradigm in which the
different levels are trained successively. Each level is interpreted as a
correction that approximates the residual of the PDE left unresolved by the
coarser levels.
The resulting method, which we refer to as \newmethods, combines an additive ansatz
across levels with a sequential, level-by-level training. The ansatz follows
additive multilevel methods in numerical linear algebra and domain
decomposition~\cite{bramble1990parallel,dolean2015introduction}. Since each level
is optimized once and then frozen, the training is closer to nested
iteration and to the cascadic multigrid method~\cite{bornemann1996cascadic}.
Optimizing successive networks on the normalized residual of the previous ones
has also been proposed for single networks, in the multi-level neural
networks of~\cite{aldirany2024multilevel} and the multi-stage neural networks
of~\cite{wang2024multistage}.
The main differences between these works and our approach are
that each level our our architecture is itself a domain-decomposition network,
and that the scaling factors between levels is an optimizable parameter.
This residual-correction viewpoint yields a
sequence of better-scaled optimization problems and leads to a significantly
more stable training process, improving convergence for oscillatory wave problems.

Beyond the multilevel training strategy, we incorporate several complementary
mechanisms designed to improve the approximation of highly oscillatory
solutions. In addition to Fourier feature embeddings, we employ Gabor-based
feature representations~\cite{Gabor1946,gabor_1,gabor_2}. Furthermore, we adopt the natural gradient descent
method~\cite{MueZei2023} to improve on classical first-order gradient methods.
The resulting framework is applied
to the Helmholtz equation with perfectly matched layers
(PMLs)~\cite{pml_basic}, allowing us to simulate wave propagation in
effectively unbounded domains. Preliminary results on the combined use of PML
and domain decomposition (\fbpinns) were presented in~\cite{PML_FBPINNs}, a work
inspired by~\cite{song2022versatile,pml_dd}.
That work established that \fbpinns can be
trained on a Helmholtz problem with PMLs at a fixed wavenumber. The present paper
differs from it in two main aspects: we introduce the residual-correction perspective,
and the method is applied to a heterogeneous medium and to
parametric problems in which the source configuration varies.

We emphasize that we do not claim to compete with classical FD or FEM solvers
for a single right-hand side.
On the contrary, we will show that a direct FD solver is
considerably cheaper for one right-hand side.
The contribution of this work is confined to the parametric regime,
in which the solution is needed for a large number of source configurations
at a fixed wavenumber and the training cost can be amortized over them.
The main contributions of this work can therefore be summarized as follows:

\begin{itemize}[nosep]
    \item We introduce a new multilevel training strategy for PINNs based on a
          residual-correction interpretation of \mlfbpinns;
    \item We propose a successive level-by-level optimization procedure that
          improves the stability of the training process for oscillatory PDEs;
    \item We introduce inter-level scaling factors and make them trainable, allowing us to tackle more challenging problems;
    \item We combine this framework with feature-enriched neural representations and
          natural gradient optimization to better capture high-frequency wavefields;
    \item We show that the improvement is visible at high wavenumbers;
    \item For parametric problems, we estimate the number of
          configurations from which the trained network becomes cheaper than an
          FD solver of matched accuracy.
\end{itemize}

The remainder of the paper is organized as follows. In~\cref{sec:model}, we
introduce the Helmholtz problem together with the PML formulation. \cref{sec:methodology} recalls the \fbpinns and \mlfbpinns approaches, and presents the
proposed \newmethods\ methodology. Numerical experiments demonstrating that the
proposed approach improves the robustness and accuracy of multilevel PINN
architectures for high-frequency Helmholtz problems are reported in~\cref{sec:numerics}, followed by
concluding remarks in~\cref{sec:conclusion}.

\section{Mathematical model}
\label{sec:model}

We consider the time-harmonic wave propagation problem governed by the Helmholtz equation
\begin{equation}
    -\Delta u(\bx,\bmu) - k(\bx)^2 u(\bx,\bmu) = g(\bx,\bmu),
    \qquad \bx \in \mathbb{R}^2 ,
    \qquad \bmu \in \mathcal{P} \subset \mathbb{R}^p ,
    \label{eq:helmholtz}
\end{equation}
where $u \colon \mathbb{R}^2 \times \mathcal{P} \rightarrow \mathbb{C}$ denotes the complex-valued wavefield and
$g \colon \mathbb{R}^2 \times \mathcal{P} \rightarrow \mathbb{C}$ is a source term.
The parameter $k(\bx) = 2\pi/\lambda(\bx)$ is the wavenumber associated with the wavelength $\lambda(\bx) = c(\bx)/f$,
where $c(\bx) > 0$ is the wave speed and $f > 0$ is the frequency. We also define the angular frequency $\omega = 2\pi f$.
We highlight that the source term $g$,
and so the solution $u$,
depends on $p$ physical parameters.
We denote by $\mathcal{P}\subset\mathbb{R}^p$ the parameter space.
In this work, we specifically look for the full map
$u \colon (\bx, \bmu) \mapsto u(\bx,\bmu)$,
which is a function of both the spatial variable $\bx$
and the parameters $\bmu$.
Whenever there is no ambiguity,
we will write $u(\bx)$ instead of $u(\bx,\bmu)$.
Solutions of~\eqref{eq:helmholtz} satisfy the Sommerfeld radiation condition at infinity
\[
    \lim_{|\bx| \to \infty} |\bx|^{\frac{1}{2}}
    \left(
    \frac{\partial u}{\partial |\bx|} + \iu ku
    \right) = 0,
\]
which ensures that waves propagate outward from the source without spurious reflections.

\subsection{Perfectly matched layers}
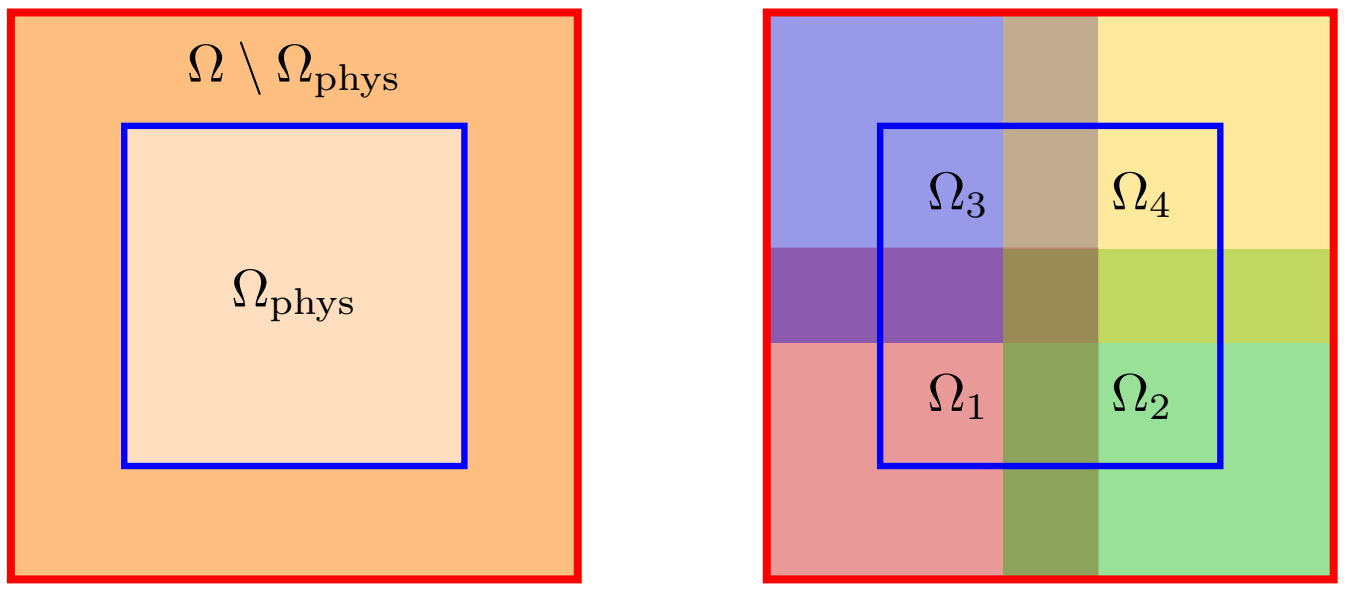
\begin{figure}[!ht]
    \centering

    \begin{tikzpicture}[scale=1.25]
        \def\side{3}          
        \def\overlap{0.25}     
        \def\inner{1.8}       
        \def\gap{1}           

        \begin{scope}
            \fill[orange!50] (0,0) rectangle (\side,\side);
            \draw[red, line width=1.5pt] (0,0) rectangle (\side,\side);
            \draw[blue, line width=1.2pt, fill=orange!25] ({(\side-\inner)/2}, {(\side-\inner)/2}) rectangle ({(\side+\inner)/2}, {(\side+\inner)/2});
            \node at (\side/2, \side/2) {$\Omega_\mathrm{phys}$};
            \node at (\side/2, 0.9*\side) {$\Omega \setminus \Omega_\mathrm{phys}$};
        \end{scope}

        \begin{scope}[shift={(\side+\gap, 0)}]
            \begin{scope}[opacity=0.4]
                \filldraw[red!80!black] (0,0) rectangle (\side/2 + \overlap, \side/2 + \overlap);
                \fill[green!70!black] (\side/2 - \overlap, 0) rectangle (\side, \side/2 + \overlap);
                \fill[blue!80!black] (0, \side/2 - \overlap) rectangle (\side/2 + \overlap, \side);
                \fill[yellow!60!orange] (\side/2 - \overlap, \side/2 - \overlap) rectangle (\side, \side);
            \end{scope}

            \draw[red, line width=1.5pt] (0,0) rectangle (\side,\side);
            \draw[blue, line width=1.2pt] ({(\side-\inner)/2}, {(\side-\inner)/2}) rectangle ({(\side+\inner)/2}, {(\side+\inner)/2});

            \node[anchor=south west] at (0.75,0.75) {$\Omega_{1}$};
            \node[anchor=south east] at (\side-0.75,0.75) {$\Omega_{2}$};
            \node[anchor=north west] at (0.75,\side-0.75) {$\Omega_{3}$};
            \node[anchor=north east] at (\side-0.75,\side-0.75) {$\Omega_{4}$};

        \end{scope}
    \end{tikzpicture}

    \caption{
        Schematic illustration of the computational domains for PINNs (left) and \fbpinns (right) with PML\@.
        The blue rectangle denotes the physical domain $\Omega_\mathrm{phys}$ where the solution is sought.
        The red boundary indicates the outer limit of the computational domain including the
        PML region. The absorbing layer is located between the blue and red boundaries.
        In the \fbpinn case (right), the computational domain $\Omega$ is further decomposed into
        overlapping subdomains $\{\Omega_j\}_{j\in\{1,\dots,4\}}$.
    }
    \label{fig:pml_domains}
\end{figure}

To approximate the radiation condition while working on a finite computational
domain, we employ a perfectly matched layer (PML) introduced by Bérenger~\cite{pml_basic}.
The PML acts as an absorbing layer surrounding the physical
domain, attenuating outgoing waves without reflecting them back into the
interior. We restrict the physical domain to a square region
\[
    \Omega_\mathrm{phys} = [-X,X]^2 ,
\]
and surround it with an absorbing layer of thickness $\delta$.
The resulting computational domain is therefore
\[
    \Omega =
        [-X-\delta,\, X+\delta]^2 .
\]
The geometry of the physical domain and the PML region is illustrated in
\cref{fig:pml_domains}. In the context of \fbpinns, the computational domain
including the PML will later be decomposed into overlapping subdomains.

The PML is implemented through a complex coordinate stretching that attenuates
outgoing waves inside the absorbing layer.
With $\bx = (x, y)$, let
\[
    D_x(x) = \frac{1}{1 - \iu \frac{\sigma(x)}{\omega}},
    \qquad
    D_y(y) = \frac{1}{1 - \iu \frac{\sigma(y)}{\omega}},\, \quad
    \sigma(\Xi)=\sigma_{0} \, \omega
    \left(
    \frac{\max(|\Xi|-X,0)}{\delta}
    \right)^2 .
\]
The parameter $\sigma_0$ controls the absorption strength while
$\delta$ determines the thickness of the layer.
This choice of damping profile follows standard constructions for
Helmholtz PML formulations~\cite{song2022versatile,pml_dd}.

Applying the coordinate stretching leads to the modified Helmholtz operator
\begin{equation}
    \mathcal{D}
    =
    - D_x\frac{\partial}{\partial x}
    \left(
    D_x \frac{\partial}{\partial x}
    \right)
    -
    D_y\frac{\partial}{\partial y}
    \left(
    D_y \frac{\partial}{\partial y}
    \right)
    - k^2,
    \label{eq:PML_eq}
\end{equation}
which yields the parameter-dependent Helmholtz equation with PMLs,
\begin{equation*}
    \mathcal{D}[u](\bx, \bmu) = g(\bx, \bmu),
    \qquad \bx \in \Omega,
    \qquad \bmu \in \mathcal{P}.
\end{equation*}
Thanks to the absorbing layer, outgoing waves are damped inside the PML
and the radiation condition is approximately satisfied,
as long as the PML is thick enough.
This makes it possible to avoid explicitly imposing boundary conditions on the outer boundary of the computational domain.

\subsection{Physical parameters}
In this work, one possibility for the source term $g$
is to represent a localized excitation
whose position may vary within the physical domain.
The coordinates of this position are treated as the physical parameters in the parametric Helmholtz problem.
In this case, the source term is a Gaussian-type source,
representing a regularized Dirac delta function with center $\bmu \in \mathbb{R}^2$,
and given by
\begin{equation}
    \label{eq:definition_of_source}
    g(\bx, \bmu) = \exp\left(- \frac{\norm{\bx - \bmu}^2}{2 \, s(\bx)^2}\right)
    \text{, \qquad with \quad}
    s(\bx) = \frac 1 {\sqrt{2 \, k(\bx)}}.
\end{equation}
In this case, the dimension $p$ of the parameter space $\mathcal{P}$ equals $2$.
This parameter vector may include
other ways of describing the sources
in the case where multiple excitations are present,
as will be proposed in the numerical experiments.
We emphasize once again that the goal is to approximate the full parameter-dependent solution map
\(
u \colon \Omega \times \mathcal{P} \rightarrow \mathbb{C}
\).

\section{Methodology}
\label{sec:methodology}

We describe the neural multilevel domain-decomposition framework used to
approximate the solution of the Helmholtz problem with PML introduced in
\cref{sec:model}. The approach builds on Finite Basis PINNs (\fbpinns)~\cite{fbpinns}
and their multilevel extension (\mlfbpinns)~\cite{multilevel},
and introduces a new residual-correction training strategy, denoted by
\newmethods, in which the levels are trained successively.

\subsection{Multilevel domain-decomposition PINN ansatz}
\label{sec:methodology_fbpinns}

Recall that $\mathcal{D}$ denotes the Helmholtz operator including the PML transformation, as defined in~\eqref{eq:PML_eq}.
To model parametric dependence (as in the source term~\eqref{eq:definition_of_source}), we consider the parametric PDE
\begin{equation*}
    \mathcal{D}[u](\bx,\bmu)=g(\bx,\bmu),
    \qquad \bx\in\Omega,\ \bmu\in\mathcal{P},
\end{equation*}
where $\Omega\subset\mathbb{R}^2$ denotes the computational domain
(including the PML region, as defined in \cref{sec:model}), $\mathcal{P}\subset\mathbb{R}^p$ is a parameter space,
and $g\colon\Omega\times\mathcal{P}\to\mathbb{C}$ is a source term. The goal is to
approximate the solution map $u\colon\Omega\times\mathcal{P}\to\mathbb{C}$.

\begin{definition}[Overlapping subdomains and partition of unity]
    \label{constr:dd_pou}
    Let $\{\Omega_j\}_{j=1}^J$ be an overlapping decomposition of $\Omega$.
    Let $\{\varphi_j\}_{j=1}^J$ be nonnegative window functions
    $\varphi_j\colon\Omega\to[0,1]$ forming a partition of unity:
    \[
        \forall j \in \{1,\dots,J\}, \quad
        \operatorname{supp}(\varphi_j)\subset \Omega_j
        \qquad \text{and} \qquad
        \forall \bx\in\Omega, \quad
        \sum_{j=1}^J \varphi_j(\bx)=1.
    \]
\end{definition}

\subsubsection{\fbpinns and \mlfbpinns}
\label{sec:methodology_fbpinns_fbpinns}

In this section, we present the
\fbpinn and \mlfbpinn methodologies,
from~\cite{fbpinns} and~\cite{multilevel}, respectively.
Conceptually, these architectures represent the solution as a
blend of local neural networks defined on overlapping subdomains.
The window functions ensure a smooth partition of unity so that
the global approximation remains continuous across subdomain interfaces,
removing the need for explicit interface conditions.

\paragraph*{\fbpinns.}

Given \cref{constr:dd_pou}, \fbpinns~\cite{fbpinns} represent the solution by
blending local neural networks. For each subdomain $\Omega_j$, let
\[
    v_j \colon \Omega_j\times\mathcal{P} \times \Theta_j \to\mathbb{C}
\]
denote a neural network with weights and biases $\theta_j\in\Theta_j\subset\mathbb{R}^{N_j}$.
In the remainder of the manuscript,
we will call these weights and biases the
\emph{degrees of freedom (dofs)} of the network.
The global approximation is illustrated in \cref{fig:FBPINN_architecture}, and is given by
\begin{equation*}
    u_\theta^{\mathrm{FB}}(\bx,\bmu)=\sum_{j=1}^J \varphi_j(\bx)\,v_j(\bx,\bmu;\theta_j),
    \qquad \theta=(\theta_1,\dots,\theta_J).
\end{equation*}

\begin{figure}[!ht]
    \centering

    \begin{tikzpicture}[scale=1.25]
        \def\side{3}          
        \def\overlap{0.25}     
        \def\inner{1.8}       
        \def\gap{0.5}           

        \begin{scope}
            \begin{scope}[opacity=0.4]
                \draw[red!80!black] (0,0) rectangle (\side/2 + \overlap, \side/2 + \overlap);
                \draw[green!70!black] (\side/2 - \overlap, 0) rectangle (\side, \side/2 + \overlap);
                \draw[blue!80!black] (0, \side/2 - \overlap) rectangle (\side/2 + \overlap, \side);
                \draw[yellow!60!orange] (\side/2 - \overlap, \side/2 - \overlap) rectangle (\side, \side);
            \end{scope}

            \draw[red, line width=1.5pt] (0,0) rectangle (\side,\side);
            \draw[blue, line width=1.2pt] ({(\side-\inner)/2}, {(\side-\inner)/2}) rectangle ({(\side+\inner)/2}, {(\side+\inner)/2});

            \node[anchor=south west] at (0.75,0.75) {$\Omega_{1}$};
            \node[anchor=south east] at (\side-0.75,0.75) {$\Omega_{2}$};
            \node[anchor=north west] at (0.75,\side-0.75) {$\Omega_{3}$};
            \node[anchor=north east] at (\side-0.75,\side-0.75) {$\Omega_{4}$};

            \node at (0.5*\side, -0.2*\side){\makecell{
                    Domain $\Omega$ with subdomains $\Omega_1, \dots, \Omega_J$, \\
                    local networks $v_1, \dots, v_J$, \\
                    and window functions $\varphi_1, \dots, \varphi_J$
                }};
        \end{scope}

        \begin{scope}[shift={(\side+\gap, 0)}]

            \draw[->] (0, \side/2) -- (\side/8, \side/2) node[right,xshift=10]{\makecell{
                    $    u_\theta^{\mathrm{FB}}(\bx,\bmu)=\displaystyle \sum_{j=1}^J \varphi_j(\bx)\,v_j(\bx,\bmu;\theta_j)$
                }};
        \end{scope}
    \end{tikzpicture}

    \caption{Schematic representation of the \fbpinn architecture.
        Local neural networks are defined on overlapping subdomains and
        combined through window functions forming a partition of unity.}
    \label{fig:FBPINN_architecture}
\end{figure}

The dofs are obtained by minimizing an approximation of the PDE residual.
Let $\{(\bx_i,\bmu_i)\}_{i=1}^{N_c}\subset\Omega\times\mathcal{P}$ be collocation points sampled in the space and parameter domains.
We define $\theta$ as
\begin{equation*}
    \theta=\argmin_{\vartheta\in\Theta}\mathcal{L}(\vartheta),
    \qquad \text{where} \qquad
    \mathcal{L}(\theta)=\frac{1}{N_c}\sum_{i=1}^{N_c}
    \left|\mathcal{D}\left[u_\theta^{\mathrm{FB}}\right](\bx_i,\bmu_i)-g(\bx_i,\bmu_i)\right|^2,
\end{equation*}
with $\Theta=\Theta_1\times\cdots\times\Theta_J$ the set of trainable dofs of all networks.

\begin{remark}[Cartesian decomposition and cosine window functions]
    \label{rem:cos_windows}
    In the numerical experiments, we follow~\cite{fbpinns} and use a Cartesian decomposition
    into overlapping rectangles.
    The coordinates are first rescaled, so that $\Omega$ becomes $[0,1]^2$,
    and we write $\bx = (x, y)$.
    The decomposition is made of $J_x \times J_y$ subdomains, with $J_x, J_y \geq 2$ and $J = J_x J_y$,
    and we denote by $r_{j,x} \in \{0,\dots,J_x-1\}$ and $r_{j,y} \in \{0,\dots,J_y-1\}$
    the indices of subdomain $j$ along the two coordinates.
    We define the center and the half-width of $\Omega_j$ along each coordinate as
    \[
        \xi_{j,x}=\frac{r_{j,x}}{J_x-1},
        \qquad
        \psi_{j,x}=\frac{\eta}{2(J_x-1)},
        \qquad
        \xi_{j,y}=\frac{r_{j,y}}{J_y-1},
        \qquad
        \psi_{j,y}=\frac{\eta}{2(J_y-1)},
    \]
    where $\eta\in(1,2)$ controls the overlap (we use $\eta=1.5$).
    The centers thus form a uniform grid that includes the boundary of $[0,1]^2$,
    and the subdomain $\Omega_j$ is the box
    $\bigl([\xi_{j,x}-\psi_{j,x},\,\xi_{j,x}+\psi_{j,x}]\times[\xi_{j,y}-\psi_{j,y},\,\xi_{j,y}+\psi_{j,y}]\bigr)\cap[0,1]^2$.
    The associated cosine windows are given by
    \[
        \varphi_j(\bx)=\frac{\hat\varphi_j(\bx)}{\sum_{m=1}^J\hat\varphi_m(\bx)},
        \text{\qquad where \qquad}
        \hat\varphi_j(\bx)=
        \left[1+\cos\left(\pi\frac{x-\xi_{j,x}}{\psi_{j,x}}\right)\right]^2
        \left[1+\cos\left(\pi\frac{y-\xi_{j,y}}{\psi_{j,y}}\right)\right]^2
        \mathds{1}_{\Omega_j}(\bx).
    \]
\end{remark}

\paragraph*{\mlfbpinns.}

To improve on \fbpinns, \mlfbpinns~\cite{multilevel}  introduce a hierarchy of overlapping decompositions.
Let $L$ denote the number of levels. For each level $\ell\in\{1,\dots,L\}$,
let $\{\Omega_j^{(\ell)}\}_{j=1}^{J^{(\ell)}}$ be an overlapping decomposition of $\Omega$,
equipped with window functions $\{\varphi_j^{(\ell)}\}_{j=1}^{J^{(\ell)}}$ forming a partition of unity
at that level. Typically, $J^{(1)}=1$ and $J^{(1)}<\cdots<J^{(L)}$.

For each subdomain $\Omega_j^{(\ell)}$, let
$v_j^{(\ell)}\colon\Omega_j^{(\ell)}\times\mathcal{P}\times\Theta_j^{(\ell)}\to\mathbb{C}$
denote a neural network with dofs $\theta_j^{(\ell)}$.
The \mlfbpinn approximation is
\begin{equation*}
    u_\theta^\mathrm{ML}(\bx,\bmu)=\frac{1}{L}\sum_{\ell=1}^L \sum_{j=1}^{J^{(\ell)}}
    \varphi_j^{(\ell)}(\bx)\,v_j^{(\ell)}(\bx,\bmu;\theta_j^{(\ell)}),
\end{equation*}
and the corresponding optimization problem is
\begin{equation*}
    \theta=\argmin_{\vartheta\in\Theta}\mathcal{L}(\vartheta),
    \qquad \text{where} \qquad
    \mathcal{L}(\theta)=\frac{1}{N_c}\sum_{i=1}^{N_c}
    \left|\mathcal{D}[u^\mathrm{ML}_\theta](\bx_i,\bmu_i)-g(\bx_i,\bmu_i)\right|^2,
\end{equation*}
with $N_c$ collocation points $\{(\bx_i,\bmu_i)\}_{i=1}^{N_c}\subset\Omega\times\mathcal{P}$.

The symbols used in the description of the \fbpinn and \mlfbpinn architectures are summarized in \cref{tab:notation_ML_FBPINN}.

\begin{table}[!ht]
    \centering
    \caption{Notation for the \fbpinn and \mlfbpinn architectures.}
    \label{tab:notation_ML_FBPINN}
    \begin{tabular}{ll}
        \toprule
        Symbol         & Meaning                               \\
        \midrule
        $\Omega_j$     & $j$-th overlapping subdomain          \\
        $v_j$          & neural network on $\Omega_j$          \\
        $\varphi_j$    & window function (partition of unity)  \\
        $L$            & number of levels                      \\
        $J^{(\ell)}$   & number of subdomains at level $\ell$  \\
        $v_j^{(\ell)}$ & neural network on $\Omega_j^{(\ell)}$ \\
        \bottomrule
    \end{tabular}
\end{table}

\subsubsection{\newmethods: a multilevel residual-correction training}
\label{sec:methodology_fbpinns_newmethod}

The proposed method modifies the training strategy of \mlfbpinns
while retaining the same multilevel architecture.
Instead of optimizing all levels simultaneously, we interpret each level
as a correction that reduces the PDE residual left by the previous ones. More precisely, the first level provides a coarse approximation of the
solution over the whole domain.
Each subsequent level then approximates the residual of the PDE
generated by the partial approximation constructed so far.
This sequential strategy is inspired by additive multilevel methods and
residual-correction techniques used in numerical linear algebra.

\paragraph*{General additive multilevel setting.}

We start by defining the method in its general setting, before providing an illustration for the case of two levels.

\begin{definition}[\newmethod approximation]
    \label{def:newmethod_ansatz}
    For each level $\ell$, define the level-wise \fbpinn approximation
    \[
        u_{\theta^{(\ell)}}^{(\ell)}(\bx,\bmu)=\sum_{j=1}^{J^{(\ell)}} \varphi_j^{(\ell)}(\bx)\,
        v_j^{(\ell)}(\bx,\bmu;\theta_j^{(\ell)}).
    \]
    The global approximation is
    \begin{equation*}
        u_\theta(\bx,\bmu)=\sum_{\ell=1}^L \alpha^{(\ell)} u_{\theta^{(\ell)}}^{(\ell)}(\bx,\bmu),
    \end{equation*}
    where $\alpha^{(\ell)}\in\mathbb{C}$ are scaling factors used to balance the contribution of each level.
    We take $\alpha^{(1)}=1$ without loss of generality,
    and a procedure for setting the other scaling factors $\alpha^{(\ell)}$
    will be described later.
\end{definition}

\begin{definition}[Level-wise residual loss and sequential training]
    \label{def:newmethod_training}
    Assume that levels $1,\dots,\ell-1$ have been trained and frozen.
    The dofs $\theta^{(\ell)}$ of level $\ell$
    are optimized to minimize the residual of the partial sum
    with respect to $\theta^{(\ell)}$ only (all previous dofs are frozen).
    This leads to the optimization problem
    \begin{equation}
        \label{eq:newmethod_loss_function}
        \theta^{(\ell)} = \argmin_{\vartheta \in \Theta^{(\ell)}}
        \mathcal{L}(\vartheta),
        \text{\qquad with \qquad}
        \mathcal{L}(\vartheta)
        =
        \frac{1}{N_c}\sum_{i=1}^{N_c}
        \left|
        \mathcal{D}\!\left[
            \sum_{m=1}^{\ell - 1}\alpha^{(m)}u_{\theta^{(m)}}^{(m)}
            +
            \alpha^{(\ell)}u_{\vartheta}^{(\ell)}
            \right](\bx_i,\bmu_i)
        -
        g(\bx_i,\bmu_i)
        \right|^2.
    \end{equation}
\end{definition}

\begin{remark}[Residual formulation]
    \label{rk:residual_formulation}
    Because the Helmholtz operator $\mathcal{D}$ is linear,
    level $\ell$ can be interpreted as solving the same PDE
    with a modified right-hand side. Let
    \[
        g^{(\ell)}(\bx,\bmu)
        =
        g(\bx,\bmu)
        -
        \sum_{m=1}^{\ell-1}
        \alpha^{(m)}
        \mathcal{D}[u_{\theta^{(m)}}^{(m)}](\bx,\bmu).
    \]
    With this definition, we have
    \begin{equation*}
        \mathcal{D}\!\left[
            \sum_{m=1}^{\ell - 1}\alpha^{(m)}u_{\theta^{(m)}}^{(m)}
            +
            \alpha^{(\ell)}u_{\vartheta}^{(\ell)}
            \right] - g
        =
        \mathcal{D}[
            \alpha^{(\ell)}u_{\vartheta}^{(\ell)}
        ]
        +
        \mathcal{D}\!\left[
            \sum_{m=1}^{\ell - 1}\alpha^{(m)}u_{\theta^{(m)}}^{(m)}
            \right] - g
        =
        \alpha^{(\ell)}\mathcal{D}[u_{\vartheta}^{(\ell)}]
        -
        g^{(\ell)}.
    \end{equation*}
    Minimizing~\eqref{eq:newmethod_loss_function}
    is therefore equivalent to solving
    \begin{equation}
        \label{eq:newmethod_loss_function_residual}
        \theta^{(\ell)} = \argmin_{\vartheta \in \Theta^{(\ell)}}
        \mathcal{\tilde L}(\vartheta),
        \text{\qquad with \qquad}
        \mathcal{\tilde L}(\vartheta)
        =
        \frac{1}{N_c}\sum_{i=1}^{N_c}
        \left|
        \mathcal{D}[
            u_{\vartheta}^{(\ell)}
        ](\bx_i,\bmu_i)
        -
        \frac{g^{(\ell)}(\bx_i,\bmu_i)}{\alpha^{(\ell)}}
        \right|^2,
    \end{equation}
    where we have divided the residual by
    the constant $\alpha^{(\ell)}$
    (indeed, this does not affect the optimization problem).
    We highlight that the operator in~\eqref{eq:newmethod_loss_function_residual}
    is nothing but the Helmholtz operator $\mathcal{D}$,
    and that the only modification compared to the original
    PDE is in the right-hand side.
    This interpretation motivates the choice of scaling factors
    $\alpha^{(\ell)}$ described below,
    and it simplifies implementation by only
    requiring a single definition of the operator $\mathcal{D}$.
\end{remark}

\begin{remark}[Nonlinear problems]
    For nonlinear PDEs, \cref{rk:residual_formulation}
    is not applicable and the training of each level cannot be interpreted as solving a PDE with a modified right-hand side. However, the sequential training strategy can still be applied by minimizing the level-wise loss~\eqref{eq:newmethod_loss_function} with respect to $\theta^{(\ell)}$ while keeping previous levels frozen.
    The harder part becomes finding an initial guess for the scaling factors $\alpha^{(\ell)}$.
\end{remark}

To finalize the description of the \newmethod training procedure,
we need to specify how to choose the scaling factors $\alpha^{(\ell)}$ for $\ell\geq 2$.
To stabilize the optimization process, we choose them
so that the real and imaginary parts of the rescaled residual
are $\mathcal{O}(1)$.
This ensures that the optimization problem is well-scaled, and that its solution is easier to approximate with a neural network.
We thus set
\begin{equation*}
    \alpha^{(\ell)}
    =
    \frac 1 2 \left(1 + \iu\right) \left[\max_{i = 1}^{N_c} \left| \Re\left(g^{(\ell)}(\bx_i, \bmu_i)\right) \right| + \max_{i = 1}^{N_c} \left| \Im\left(g^{(\ell)}(\bx_i, \bmu_i)\right) \right|\right],
\end{equation*}
which balances the real and imaginary components of the residual.

The resulting sequential training procedure is reported in \cref{alg:newmethod},
and the main differences between \mlfbpinns and \newmethods are summarized in \cref{tab:comparison_mlfbpinns_+}.

\begin{algorithm}
    \caption{\newmethod\ training}
    \label{alg:newmethod}
    \begin{algorithmic}[1]

        \medskip

        \Require number $L$ of levels, right-hand side $g$, number $N_c$ of collocation points
        \Ensure optimized dofs $\theta$ of the \newmethod\ approximation

        \medskip

        \State Compute the dofs $\theta^{(1)}$ of the first level:
        \begin{equation*}
            \theta^{(1)} = \argmin_{\vartheta \in \Theta^{(1)}}
            \mathcal{L}(\vartheta),
            \text{\qquad with \qquad}
            \mathcal{L}(\vartheta)
            =
            \frac{1}{N_c} \sum_{i=1}^{N_c} \left| \mathcal{D}[u_{\vartheta}^{(1)}](\bx_i, \bmu_i) - g(\bx_i, \bmu_i) \right|^2,
        \end{equation*}
        resampling collocation points $\{(\bx_i, \bmu_i)\}_{i=1}^{N_c}$ at each iteration of the optimization algorithm

        \For{$\ell \in \{2, \dots, L\}$}
        \State Freeze the dofs $\theta^{(1)}, \dots, \theta^{(\ell-1)}$
        \State For all $(\bx, \bmu) \in \Omega \times \mathcal{P}$, define the right-hand side of the $\ell$\textsuperscript{th} level as
        \begin{equation*}
            g^{(\ell)}(\bx, \bmu) = g(\bx, \bmu) - \sum_{m=1}^{\ell-1} \alpha^{(m)} \mathcal{D}[u_{\theta^{(m)}}^{(m)}](\bx, \bmu).
        \end{equation*}
        \State\label{step:newmethod_alpha} Compute the scaling factor $\alpha^{(\ell)}$ as
        \begin{equation}
            \label{eq:alpha_l}
            \alpha^{(\ell)}
            =
            \frac 1 2 \left(1 + \iu\right) \left[\max_{i = 1}^{N_c} \left| \Re\left(g^{(\ell)}(\bx_i, \bmu_i)\right) \right| + \max_{i = 1}^{N_c} \left| \Im\left(g^{(\ell)}(\bx_i, \bmu_i)\right) \right|\right].
        \end{equation}
        \State\label{step:newmethod_theta} Compute the dofs $\theta^{(\ell)}$ of level $\ell$ by approximating the solution to the Helmholtz equation with source term $g^{(\ell)}$:
        \begin{equation*}
            \theta^{(\ell)} = \argmin_{\vartheta \in \Theta^{(\ell)}}
            \mathcal{\tilde L}(\vartheta),
            \text{\qquad with \qquad}
            \mathcal{\tilde L}(\vartheta)
            =
            \frac{1}{N_c} \sum_{i=1}^{N_c} \left| \mathcal{D}[u_{\vartheta}^{(\ell)}](\bx_i, \bmu_i) - \frac{g^{(\ell)}(\bx_i, \bmu_i)}{\alpha^{(\ell)}} \right|^2.
        \end{equation*}
        \EndFor
        \State Return the optimized dofs $\theta = (\theta^{(1)}, \dots, \theta^{(L)})$.

        \medskip

    \end{algorithmic}
\end{algorithm}

\begin{table}[!ht]
    \centering
    \caption{Comparison between \mlfbpinns and \newmethods.}
    \label{tab:comparison_mlfbpinns_+}
    \begin{tabular}{lll}
        \toprule
                               & \mlfbpinns~\cite{multilevel}         & \newmethods                            \\
        \midrule
        Architecture           & \mlfbpinn                            & Same architecture                      \\
        Training strategy      & Joint optimization                   & Sequential levels                      \\
        Level interaction      & Averaging across levels              & Residual correction                    \\
        Optimization variables & All $\theta^{(\ell)}$ simultaneously & Only $\theta^{(\ell)}$ at level $\ell$ \\
        Interpretation         & Ensemble approximation               & Multilevel correction                  \\
        \bottomrule
    \end{tabular}
\end{table}

\paragraph*{The two-level case ($L=2$).}

In the numerical experiments of this work, for simplicity,
we focus only on the case of two levels, $L=2$.
This helps to clarify the residual-correction mechanism.

\medskip

\textbf{Level 1.}
The first level corresponds to a single subdomain covering the entire
domain $\Omega$. The network $u_{\theta^{(1)}}^{(1)}$ is trained by
minimizing the standard PINN residual loss
\[
    \theta^{(1)} = \argmin_{\vartheta \in \Theta^{(1)}}
    \mathcal{L}(\vartheta),
    \text{\qquad with \qquad}
    \mathcal{L}(\vartheta)
    =
    \frac{1}{N_c}\sum_{i=1}^{N_c}
    \left|
    \mathcal{D}[u_{\vartheta}^{(1)}](\bx_i,\bmu_i)-g(\bx_i,\bmu_i)
    \right|^2 .
\]
After this step, the dofs $\theta^{(1)}$ are frozen.

\medskip

\textbf{Level 2.}
The second level learns a correction to the first approximation.
The dofs $\theta^{(2)}$ are obtained by minimizing~\eqref{eq:newmethod_loss_function_residual},
as
\begin{equation*}
    \theta^{(2)} = \argmin_{\vartheta \in \Theta^{(2)}}
    \mathcal{\tilde L}(\vartheta),
    \text{\qquad with \qquad}
    \mathcal{\tilde L}(\vartheta)
    =
    \frac{1}{N_c}\sum_{i=1}^{N_c}
    \left|
    \mathcal{D}[
        u_{\vartheta}^{(2)}
    ](\bx_i,\bmu_i)
    -
    \frac{g^{(2)}(\bx_i,\bmu_i)}{\alpha^{(2)}}
    \right|^2.
\end{equation*}

\paragraph*{Trainable scaling factors.}

In \cref{alg:newmethod}, the value of the scaling factor $\alpha^{(\ell)}$
is computed at each level $\ell$ based on the residual of the previous levels.
However, this value, resulting from a heuristic analysis of the problem,
may prevent the next level from being properly trained.
To remedy this issue, we propose to make the scaling factors
$\alpha^{(\ell)}$ additional dofs of the model.
This means that, during the training of level $\ell$,
we optimize both the dofs $\theta^{(\ell)}$
of the local networks and the scaling factor $\alpha^{(\ell)}$,
the latter being initialized from the magnitude of the real and imaginary parts of $g^{(\ell)}$.
In practice, steps~\ref{step:newmethod_alpha} and~\ref{step:newmethod_theta}
of \cref{alg:newmethod} are replaced with a loop
that alternates between updates of $\theta^{(\ell)}$ and of $\alpha^{(\ell)}$.
If $E_{\theta^{(\ell)}}$ denotes the number of epochs used to train $\theta^{(\ell)}$
in step~\ref{step:newmethod_theta},
these epochs are split into $K_{\alpha^{(\ell)}}$ blocks of $E_{\theta^{(\ell)}} / K_{\alpha^{(\ell)}}$ epochs.
After each block, $\theta^{(\ell)}$ is frozen and $\alpha^{(\ell)}$ is trained
for $E_{\alpha^{(\ell)}}$ epochs with the Adam optimizer~\cite{KinBa2015}.
This procedure is described in \cref{alg:newmethod_trainable_alpha}.
Taking $E_{\alpha^{(\ell)}} = 0$ for every level recovers \cref{alg:newmethod},
up to the initial value of $\alpha^{(\ell)}$.

\begin{algorithm}
    \caption{Training of level $\ell$ of \newmethods, with a trainable scaling factor}
    \label{alg:newmethod_trainable_alpha}
    \begin{algorithmic}[1]

        \medskip

        \Require right-hand side $g^{(\ell)}$, number $E_{\theta^{(\ell)}}$ of epochs for $\theta^{(\ell)}$, number $K_{\alpha^{(\ell)}}$ of blocks (dividing $E_{\theta^{(\ell)}}$), number $E_{\alpha^{(\ell)}}$ of epochs for $\alpha^{(\ell)}$ per block, number $N_c$ of collocation points
        \Ensure dofs $\theta^{(\ell)}$ and scaling factor $\alpha^{(\ell)}$ of level $\ell$

        \medskip

        \State Initialize $\alpha^{(\ell)}$ from the magnitude of $g^{(\ell)}$, and define, for $\vartheta \in \Theta^{(\ell)}$ and $a \in \mathbb{C}$,
        \begin{equation*}
            \mathcal{L}^{(\ell)}(\vartheta, a)
            =
            \frac{1}{N_c} \sum_{i=1}^{N_c} \left| \mathcal{D}[u_{\vartheta}^{(\ell)}](\bx_i, \bmu_i) - \frac{g^{(\ell)}(\bx_i, \bmu_i)}{a} \right|^2.
        \end{equation*}
        \For{$t \in \{1, \dots, K_{\alpha^{(\ell)}}\}$}
        \State Update $\theta^{(\ell)}$ with $E_{\theta^{(\ell)}} / K_{\alpha^{(\ell)}}$ epochs of minimization of $\vartheta \mapsto \mathcal{L}^{(\ell)}(\vartheta, \alpha^{(\ell)})$
        \State Update $\alpha^{(\ell)}$ with $E_{\alpha^{(\ell)}}$ epochs of Adam on $a \mapsto \mathcal{L}^{(\ell)}(\theta^{(\ell)}, a)$
        \EndFor

        \medskip

    \end{algorithmic}
\end{algorithm}

\subsection{Feature enrichment}
\label{sec:methodology_feature_enhancement}

Solving the Helmholtz equation with neural networks presents specific
difficulties due to the oscillatory nature of the solution.
In particular, when the wavenumber $k$ is large, the solution contains
high-frequency components that are difficult for standard neural
networks to approximate because of the well-known \emph{spectral bias}, namely
their tendency to learn low-frequency functions first
when using first-order optimization methods.
The domain decomposition used in \fbpinns and \mlfbpinns partially
alleviates this difficulty by restricting each neural network to a
smaller spatial region.
Nevertheless, additional improvements can be obtained by enriching the
representation of the neural network through \emph{feature enrichment}
techniques. Starting from a neural approximation
\[
    u_\theta \colon \Omega \times \mathcal{P} \to \mathbb{C},
\]
we construct a modified approximation $\tilde u_\theta$ by augmenting
the inputs or outputs of the network with additional features tailored to the
Helmholtz problem.
These feature enrichment techniques are not mutually exclusive and are
combined in practice, although we present them separately for clarity.

\begin{itemize}

    \item \textbf{Fourier features.}
          To improve the approximation of high-frequency functions, we enrich the
          input of the network with sinusoidal features~\cite{FF_first}.
          This technique has recently been applied to PINNs for wave propagation
          problems~\cite{FF_with_pinns}.
          The modified network takes the form
          \[
              \tilde u_\theta(\bx,\bmu)
              =
              u_\theta\big(\bx,\bmu,\sin(W \mathbf{z}),\cos(W \mathbf{z})\big),
              \qquad
              \mathbf{z} = (\bx, \bmu) \in \mathbb{R}^{2 + p},
          \]
          where $\sin$ and $\cos$ are applied componentwise,
          $W \in \mathbb{R}^{m \times (2 + p)}$ is the matrix of frequencies
          and $m$ is the number of features.
          The entries of $W$ are initialized independently
          following a centered normal distribution with standard deviation $\rho$,
          and $W$ is then optimized jointly with the network dofs $\theta$.
          The scale $\rho$ is chosen according to the wavenumber;
          its value for each experiment is given in \cref{sec:hyperparameters}.

          \medskip

    \item \textbf{Gabor basis functions.}
          To capture the oscillatory structure of the Helmholtz solutions,
          we can also modify the output of the neural network,
          following for instance~\cite{gabor_1}.
          Instead of predicting $u$, the network predicts the arguments of~$N_G$ Gabor functions,
          and $\tilde u_\theta$ is obtained as a trainable linear combination of these functions.
          More precisely, the network $u_\theta$ has $2 N_G$ outputs,
          followed by a $\tanh$ activation:
          \[
              u_\theta(\bx, \bmu) = \big( \tilde x_1, \dots, \tilde x_{N_G}, \tilde y_1, \dots, \tilde y_{N_G} \big) \in [-1, 1]^{2 N_G}.
          \]
          For all $j \in \{1, \dots, N_G\}$,
          the pair $(\tilde x_j, \tilde y_j)$ represents the position of $\bx$
          relative to the center of the $j$-th Gabor function.
          It is then rescaled by $X$, the half-width of the physical domain $[-X, X]^2$ (PML excluded),
          and rotated by a fixed angle $\beta_j$:
          \[
              \begin{pmatrix}
                  \hat x_j \\ \hat y_j
              \end{pmatrix}
              =
              X
              \begin{pmatrix}
                  \cos(\beta_j) & \sin(\beta_j) \\ -\sin(\beta_j) & \cos(\beta_j)
              \end{pmatrix}
              \begin{pmatrix}
                  \tilde x_j \\ \tilde y_j
              \end{pmatrix}.
          \]
          We fix the linearly spaced angles to $\beta_j = 2 \pi (j - 1) / N_G$.
          The $j$-th Gabor function $G_j$ is then a Gaussian envelope multiplied by a plane wave
          propagating in the direction $\beta_j$,
          whose wavenumber $k_G$ is set to $\min_{\Omega} k$.
          Thus,
          \[
              G_j(\bx, \bmu) =
              \exp\left( -\frac{\hat x_j^2 + \hat y_j^2}{2 \Sigma_j^2} \right)
              \exp\left( \iu \, \frac{k_G}{\nu_j} \, \hat x_j \right),
          \]
          and the real and imaginary parts of the approximate solution are two separate linear combinations
          of the real and imaginary parts of $G_j$:
          \[
              \tilde u_\theta(\bx, \bmu)
              =
              \left( a_0 + \sum_{j=1}^{N_G} a_j \, \Re\big(G_j(\bx, \bmu)\big) \right)
              + \iu \left( b_0 + \sum_{j=1}^{N_G} b_j \, \Im\big(G_j(\bx, \bmu)\big) \right).
          \]
          The trainable dofs of the Gabor layer are the widths $\Sigma_j$, initialized to $0.5$,
          the relative velocities $\nu_j$, initialized to $1$,
          and the coefficients $a_0, \dots, a_{N_G}$ and $b_0, \dots, b_{N_G}$.
          They are trained jointly with the dofs $\theta$ of the network,
          and are counted among the dofs~$\theta$ in the remainder of the paper.
          This feature enrichment is also
          supported by approximation theory, since high-frequency Helmholtz solutions admit
          efficient approximations by Gaussian coherent states, with explicit rates in
          the wavenumber~\cite{chaumontfrelet2024coherent}.
          The Gabor functions used
          here are such states.

\end{itemize}

\subsection{Natural gradient descent}
\label{sec:methodology_NGD}

The previous sections introduced architectural and representational
choices designed to improve the approximation of oscillatory solutions.
In particular, the multilevel domain decomposition and the feature
enrichment techniques introduce inductive biases that make the
Helmholtz solution easier to represent.
However, even when the representation is well adapted to the problem,
training PINNs remains a challenging
nonlinear optimization problem.

Indeed, the training of PINNs typically involves minimizing a
high-dimensional nonconvex loss function whose landscape may exhibit
ill-conditioning and strong anisotropy.
As a result, standard first-order optimization methods such as Adam~\cite{KinBa2015}
may converge slowly or become trapped in poor local
minima.
Recent studies have highlighted the importance of improving the
optimization strategy for PINNs~\cite{KiyShuUrbDarKar2025,SchFur2025,FraMicNavVig2026,JniKiyShuUrbAhmMue2026}.

In this work, we adopt the \emph{natural gradient descent} (NGD)
method proposed in~\cite{MueZei2023}.
From a numerical optimization perspective, NGD can be interpreted as a
\emph{preconditioned gradient descent} method that takes into account
the geometry of the neural network space. Let $\mathcal{L}\colon\Theta\to\mathbb{R}$ denote the loss function.
Standard gradient descent updates the dofs as
\(
\theta \gets \theta - \gamma \nabla \mathcal{L}(\theta)
\),
where $\gamma$ is the learning rate.
In contrast, natural gradient descent updates the dofs according
to
\begin{equation}
    \label{eq:NGD_update}
    \theta \gets \theta - \gamma\,G^\dagger(\theta)\nabla \mathcal{L}(\theta),
\end{equation}
where $G(\theta)$ is the Gram matrix associated with the neural network
and $G^\dagger(\theta)$ denotes its pseudo-inverse. In the context of the present work, NGD complements the inductive biases
introduced earlier.

\paragraph*{Gram matrix.}

Assume that the $\ell$-th level of the \newmethod\ architecture
contains $P^{(\ell)}$ dofs.
The Gram matrix $G(\theta^{(\ell)})$ is a
$P^{(\ell)}\times P^{(\ell)}$ matrix whose entries are
\begin{equation*}
    \big(G(\theta^{(\ell)})\big)_{r,q}
    =
    \Re
    \left(
    \int_\Omega
    \int_\mathcal{P}
    \overline{\partial_{\theta_{r}}
        \big(\mathcal{D}[u^{(\ell)}_{\theta^{(\ell)}}]\big)(\bx,\bmu)}
    \,
    \partial_{\theta_q}
    \big(\mathcal{D}[u^{(\ell)}_{\theta^{(\ell)}}]\big)(\bx,\bmu)
    \,\mathrm{d}\bmu\,\mathrm{d}\bx
    \right).
\end{equation*}
The matrix $G(\theta)$ acts as a preconditioner for the gradient
descent process.
The natural gradient update~\eqref{eq:NGD_update} rescales the
gradient direction
according to this Gram matrix,
representing the local curvature of the loss function in the dof space.

\paragraph*{Practical details.}

In practice, the integrals defining $G$ are approximated using the same
Monte Carlo collocation points as those used for the loss function.
The learning rate $\gamma$ is determined using an Armijo backtracking line
search.
The pseudo-inverse of $G$ is computed in a least-squares sense,
but the matrix $G$ is very often ill-conditioned,
which leads to numerical instabilities in the computation of this pseudo-inverse.
To avoid such an issue, we replace the pseudo-inverse $G^\dagger$
in~\eqref{eq:NGD_update}
by a regularization $(G + \Lambda I)^{-1}$,
where $\Lambda>0$ is a (small) regularization parameter
and~$I$ is the identity matrix of size $P^{(\ell)}\times P^{(\ell)}$.
This parameter $\Lambda$ is often fixed during the optimization process,
but to improve results in some cases,
we use a Levenberg-Marquardt strategy
to adapt~$\Lambda$ during the optimization.

\paragraph*{Relation to Gauss-Newton methods, and cost.}
The matrix $G(\theta^{(\ell)})$ defined above is the Gramian of the Jacobian of the
residual map \smash{$\theta^{(\ell)} \mapsto \mathcal{D}[u^{(\ell)}_{\theta^{(\ell)}}]$}, so
that the update~\eqref{eq:NGD_update} is a Gauss-Newton step on the least-squares
problem~\eqref{eq:newmethod_loss_function}, regularized in the
Levenberg-Marquardt sense.
The accompanying cost
is the price paid for the improved conditioning. Forming $G$ requires the
$N_c \times P^{(\ell)}$ Jacobian and costs $\mathcal{O}\big((P^{(\ell)})^2 N_c\big)$
operations, and solving the regularized system costs
$\mathcal{O}\big((P^{(\ell)})^3\big)$. This is why the local networks used in
\cref{sec:numerics} are deliberately kept small, with a few thousand dofs
per level.
For domain-decomposed networks, $G$ inherits a block-sparse structure from the
decomposition, which can be exploited to reduce this cost~\cite{heinlein2026gaussnewton}.

\subsection{Summary of the methodology}
\label{sec:methodology_summary}

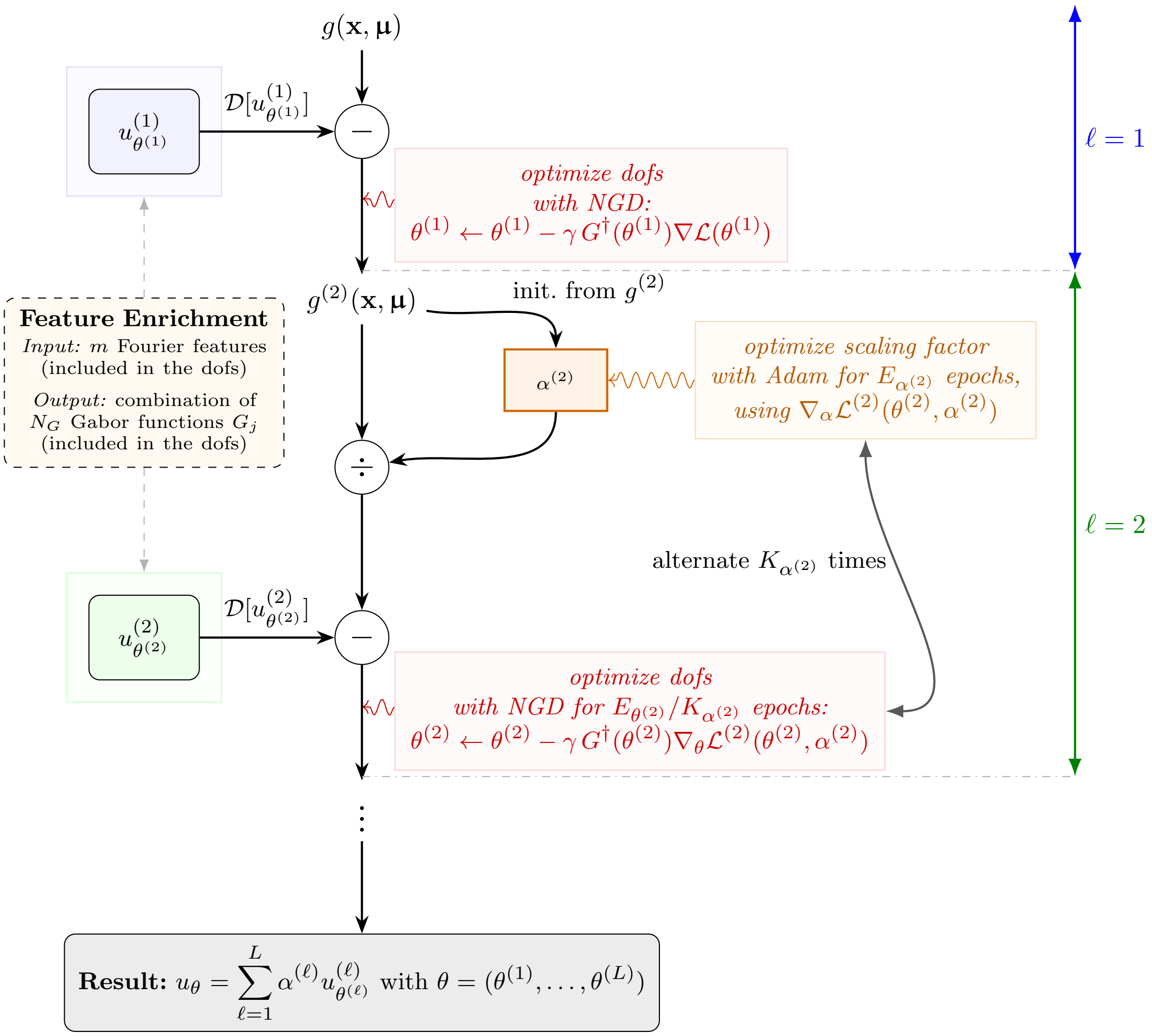
\begin{figure}[!ht]
    \centering

    \begin{tikzpicture}[
            node distance=1.5cm and 2cm,
            block/.style={
                    rectangle, draw, fill=blue!5, text width=1.2cm, align=center, minimum height=1.1cm, rounded corners, font=\small
                },
            block2/.style={
                    rectangle, draw, fill=green!8, text width=1.2cm, align=center, minimum height=1.1cm, rounded corners, font=\small
                },
            trainable_scale_block/.style={
                    rectangle, draw=orange!80!black, thick, fill=orange!10, text width=1.1cm, align=center, minimum height=0.8cm, font=\footnotesize
                },
            feat_zoom/.style={
                    rectangle, draw, fill=orange!5, text width=3.4cm, align=center, minimum height=2.2cm, rounded corners, dashed, font=\small
                },
            op/.style={
                    circle, draw, fill=white, inner sep=0pt, minimum size=7mm, font=\large\bfseries
                },
            arrow/.style={
                    -Stealth, thick
                },
            update_node/.style={
                    font=\small\itshape, text=red!80!black, align=center
                },
            alpha_update_node/.style={
                    font=\small\itshape, text=orange!70!black, align=center
                }
        ]

        \coordinate (centerline) at (7cm,0);

        \node (input) at (3.25cm,0) {};
        \node (target) at (centerline |- input) {$g(\bx, \bmu)$};

        \node (sum1) [below=1cm of centerline, op] {$-$};

        \node (nn1) [left=1.75cm of sum1, block] {$u_{\theta^{(1)}}^{(1)}$};

        \draw[arrow] (nn1) -- node[above, font=\scriptsize] {$\mathcal{D}[u_{\theta^{(1)}}^{(1)}]$} (sum1);
        \draw[arrow] (target) -- (sum1);

        \node (res1) [below=1.5cm of sum1] {$g^{(2)}(\bx, \bmu)$};
        \draw[arrow] (sum1) -- node (optim1) [pos=0.4, xshift=0.5cm, right, update_node] {optimize dofs \\ with NGD: \\ $\theta^{(1)} \gets \theta^{(1)} - \gamma \, G^\dagger(\theta^{(1)}) \nabla \mathcal{L}(\theta^{(1)})$} (res1);
        \coordinate (optim1_pos) at ($(sum1)!0.4!(res1)$);

        \node (div2) [below=1.5cm of res1, op] {$\div$};
        \node (alpha2) [right=1cm of res1, trainable_scale_block, yshift=-1.05cm] {$\alpha^{(2)}$};

        \node (sum2) [below=1.5cm of div2, op] {$-$};

        \node (nn2) [left=1.75cm of sum2, block2] {$u_{\theta^{(2)}}^{(2)}$};

        \draw[arrow] (res1) to [out=-10, in=90] node[pos=0.45, above right, font=\scriptsize] {init.\ from $g^{(2)}$} (alpha2);
        \draw[arrow] (alpha2) to [out=-90, in=10] (div2);

        \draw[arrow] (res1) -- (div2);
        \draw[arrow] (div2) -- (sum2);
        \draw[arrow] (nn2) -- node[above, font=\scriptsize] {$\mathcal{D}[u_{\theta^{(2)}}^{(2)}]$} (sum2);

        \node (optim_alpha2) [right=1.2cm of alpha2, alpha_update_node] {optimize scaling factor \\ with Adam for $E_{\alpha^{(2)}}$ epochs, \\ using $\nabla_{\alpha} \mathcal{L}^{(2)}(\theta^{(2)}, \alpha^{(2)})$};

        \node[feat_zoom, below=1.6cm of nn1] (fourier_box) {
            \textbf{Feature Enrichment}

            \smallskip

            {\footnotesize
                \begin{tabular}{@{}c@{}}
                    \textit{Input:} $m$ Fourier features \\
                    (included in the dofs)
                \end{tabular}\par
            }

            \smallskip

            {\footnotesize
                \begin{tabular}{@{}c@{}}
                    \textit{Output:} combination of \\
                    $N_G$ Gabor functions $G_j$     \\
                    (included in the dofs)
                \end{tabular}\par
            }
        };

        \node (dots) [below=1.5cm of sum2, font=\LARGE] {$\vdots$};
        \draw[arrow] (sum2) -- node (optim2) [pos=0.4, xshift=0.5cm, right, update_node] {optimize dofs \\ with NGD for $E_{\theta^{(2)}} / K_{\alpha^{(2)}}$ epochs: \\ $\theta^{(2)} \gets \theta^{(2)} - \gamma \, G^\dagger(\theta^{(2)}) \nabla_{\theta} \mathcal{L}^{(2)}(\theta^{(2)}, \alpha^{(2)})$} (dots);
        \coordinate (optim2_pos) at ($(sum2)!0.4!(dots)$);

        \node (final) [below=1.2cm of dots, block, fill=gray!15, text width=7.5cm] {
            \textbf{Result:} $u_{\theta} = \displaystyle \sum_{\ell=1}^{L} \alpha^{(\ell)} u_{\theta^{(\ell)}}^{(\ell)}$ with $\theta = (\theta^{(1)}, \dots, \theta^{(L)})$

        };
        \draw[arrow] (dots) -- (final);

        \begin{scope}[on background layer]
            \node(nn1_border) [draw, blue!15, fill=blue!2, fit=(nn1), inner sep=8pt] {};
            \node(nn2_border) [draw, green!20, fill=green!2, fit=(nn2), inner sep=8pt] {};
            \node(optim1_border) [draw, red!20, fill=red!2, fit=(optim1), inner sep=2pt] {};
            \draw[->, red!80!black, style={decorate, decoration={snake, segment length=2mm, amplitude=1mm}}] (optim1_border) -- (optim1_pos);
            \node(optim2_border) [draw, red!20, fill=red!2, fit=(optim2), inner sep=2pt] {};
            \draw[->, red!80!black, style={decorate, decoration={snake, segment length=2mm, amplitude=1mm}}] (optim2_border) -- (optim2_pos);
            \node(optim_alpha2_border) [draw, orange!30, fill=orange!3, fit=(optim_alpha2), inner sep=2pt] {};
            \draw[->, orange!80!black, style={decorate, decoration={snake, segment length=2mm, amplitude=1mm}}] (optim_alpha2_border) -- (alpha2);
            \draw[dashed, gray!60, -Latex] (fourier_box.north) -- (nn1_border.south);
            \draw[dashed, gray!60, -Latex] (fourier_box.south) -- (nn2_border.north);
        \end{scope}

        \draw[Latex-Latex, thick, gray!70!black] (optim_alpha2_border.south) to [out=-90, in=0] node[pos=0.35, left, font=\small, text=black] {alternate $K_{\alpha^{(2)}}$ times} (optim2_border.east);

        \coordinate (rightedge) at ($(optim_alpha2_border.east)+(0.5cm,0)$);
        \coordinate (sep0) at (target.north);
        \coordinate (sep1) at ($(res1.north)+(0,0.05cm)$);
        \coordinate (sep2) at ($(dots.north)+(0,0.05cm)$);
        \draw[dashdotted, gray!60] (centerline |- sep1) -- (sep1 -| rightedge);
        \draw[dashdotted, gray!60] (centerline |- sep2) -- (sep2 -| rightedge);
        \draw[Latex-Latex, thick, blue] (sep0 -| rightedge) -- node[right] {$\ell=1$} (sep1 -| rightedge);
        \draw[Latex-Latex, thick, green!50!black] (sep1 -| rightedge) -- node[right] {$\ell=2$} (sep2 -| rightedge);

    \end{tikzpicture}
    \caption{Pipeline of the \newmethod\ approach, illustrating the successive training of each level of the \mlfbpinn method, the feature enrichment techniques, and the use of natural gradient preconditioning for optimizing the dofs at each level.}
    \label{fig:methodology_summary}
\end{figure}

To summarize, our methodology in the \newmethod\ approach consists in training the approximations defined on each level of the \mlfbpinn method successively, starting from the first level and ending with the last one.
We further improve the training process by using feature enrichment techniques, and by preconditioning the gradient descent process with the natural gradient method.
This whole pipeline is illustrated in \cref{fig:methodology_summary}.

\section{Numerical experiments}
\label{sec:numerics}

In this section, we evaluate the proposed method on five Helmholtz test cases of increasing complexity.
They range from a standard bounded problem to problems with unbounded domains, varying source configurations, and heterogeneous media.

Before the presentation of the results, we describe the setup of the numerical experiments in \cref{subsec:experemental_setup}.
We then start with two easier test cases
in \cref{subsec:baseline}.
We first compare Adam and natural gradient descent
in a low-frequency setting,
allowing us to eliminate Adam
as a potential optimization algorithm for the remaining experiments.
We then compare the three architectures in a higher-frequency setting
but with Dirichlet boundary conditions.
Next, in \cref{subsec:parametric_comparison}, we consider
parametric Helmholtz problems,
showing that neural methods
are more efficient than an FD solver
in terms of dofs.
Finally, in \cref{subsec:heterogeneous_comparison},
we apply the method to a heterogeneous medium with spatially varying wave speed.

\subsection{Experimental setup}\label{subsec:experemental_setup}

To compare the methods, we consider several test cases of the Helmholtz equation with different source terms and boundary conditions.
All the experiments share most of their settings.
These default choices, concerning the problems, the architectures, and the training,
are listed in \cref{subsubsec:default_settings}.
To measure the accuracy of the approximations,
we also need a reference solution for each test case.
Depending on the problem,
it is computed either from the fundamental solution of the Helmholtz operator
or with an FD solver,
as explained in \cref{subsubsec:reference_solution}.
Finally, since the relative $L^2$ error alone can hide
how well the outgoing waves are captured,
we complete it with other error metrics,
introduced in \cref{subsubsec:error_metrics}.

\subsubsection{Default settings}
\label{subsubsec:default_settings}

Unless otherwise stated, all experiments share the settings described below.
The settings that change from one experiment to another
are summarized in \cref{tab:experiment_settings},
and the complete list of hyperparameters is given in \cref{sec:hyperparameters}.

\paragraph*{Problem, wavenumbers and PMLs.}
Except for the Dirichlet problem of \cref{subsubsec:dirichlet_comparison},
the physical domain is $\Omega_\mathrm{phys} = [-5, 5]^2$.
We choose the wavenumber $k$ away from the resonances of the
truncated problem. As a proxy for these resonances, we use the eigenfrequencies
$\frac{\pi}{10} \sqrt{n^2 + m^2}$, $n, m \in \mathbb{N}^*$,
of the Dirichlet Laplacian on $\Omega_\mathrm{phys}$,
and take $k$ halfway between two consecutive eigenfrequencies,
at the midpoint closest to a target value.
This is why, for instance, the case denoted by $k = 5$ in the following
actually corresponds to $k \approx 5.0018$.
The thickness of the PML is one wavelength, $\delta = \lambda = \nicefrac{2\pi}{k}$,
and the absorption strength in~\eqref{eq:PML_eq} is $\sigma_0 = 1.79$,
following~\cite{song2022versatile,pml_dd}.
The networks are trained by continuation in $k$.
The problem is thus solved successively for an increasing sequence of wavenumbers,
and each optimization problem is initialized with the networks obtained for the previous wavenumber.

\paragraph*{Architectures.}
The multilevel methods (\mlfbpinns and \newmethods) use $L = 2$ levels,
with $J^{(1)} = 1$ subdomain on the first level
and $J^{(2)} = 4$ subdomains ($2 \times 2$) on the second level.
For a fair comparison, \fbpinns use the decomposition of the second level, with $J = 4$ subdomains.
In all cases, the overlap ratio is $\eta = 1.5$.
Unless stated otherwise, each local network is a multilayer perceptron (MLP) with sine activation functions, whose input is enriched with
$m=10$ trainable Fourier features,
initialized with a standard deviation $\rho$ equal to the wavenumber of the first continuation step
(the wavenumber of the outer medium in the heterogeneous case), and then trained and inherited through the continuation.
The MLP has $3$ hidden layers, whose width depends on the experiment.
It has two outputs, the real and the imaginary parts of the solution,
except in the Dirichlet case where the solution is real-valued.

\paragraph*{Collocation points and number of epochs.}
The collocation points are sampled uniformly in $\Omega \times \mathcal{P}$,
and are resampled at each epoch.
Their number $N_c$ grows linearly with the wavenumber.
The optimization algorithm runs for a fixed number of iterations
(called epochs in the following).
The values used in the numerical experiments
are given in \cref{sec:hyperparameters}.
The only exception is the Dirichlet problem,
where some runs are given a fixed time budget instead.

\paragraph*{Pre-training with a modified source term.}
In all problems with PMLs, the source term $g$~\eqref{eq:definition_of_source} is real-valued,
so that the imaginary part of the right-hand side of the PDE is zero.
In the physical domain $\Omega_\mathrm{phys}$,
the equations satisfied by the real and the imaginary parts of the solution are decoupled,
and these parts only interact through the PML\@.
As a consequence, the network can easily reach a poor local minimum
where the imaginary part of the solution is (almost) zero. The residual of the imaginary equation then vanishes in $\Omega_\mathrm{phys}$,
and is only nonzero in the PML\@.
In practice, we observed that, starting from such a state,
the imaginary part was not able to converge toward the correct solution.
To avoid this local minimum,
we first pre-train the networks with a modified source term,
whose imaginary part is a small oscillating function:
\begin{equation}
    \label{eq:wrong_rhs}
    g_{\mathrm{start}}(\bx, \bmu)
    =
    g(\bx, \bmu)
    +
    \iu \, \frac{1}{(2 X)^2} \cos\big(k(\bx) \, \norm{\bx - \bx_c}^2\big),
\end{equation}
where $\bx_c$ is the position of the source when it is fixed,
and the origin in the parametric experiments.
This term forces the imaginary part of the approximation to oscillate with the right wavenumber
from the beginning of the training.
After this first phase of training,
$g_{\mathrm{start}}$ is replaced by the true source term $g$ from~\eqref{eq:definition_of_source},
and the training goes on in a second phase.
For \fbpinns and \mlfbpinns, the two phases concern all the networks.
For \newmethods, only the first level is trained in two phases:
the second level directly uses the source term~$g^{(2)}$ of \cref{alg:newmethod},
which is built from the true source term~$g$
and whose imaginary part is no longer zero.
This pre-training phase always uses $N_c = 3000$ collocation points,
except for the heterogeneous medium, where it uses $N_c = 5000$.

\paragraph*{Regularization of the Gram matrix.}
In all experiments,
we use the NGD optimizer of \cref{sec:methodology_NGD}.
By default, the Gram matrix is regularized with a fixed parameter $\Lambda = 10^{-6}$.
For the harder problems (parametric and heterogeneous),
we use the adaptive Levenberg-Marquardt strategy instead,
starting from $\Lambda = 10^{-2}$.
To keep the regularized Gram matrix invertible,
$\Lambda$ never goes below a floor $\Lambda_{\min}$,
equal to $10^{-12}$ by default.
When this value is too small for a given method, we increase it,
and sometimes we also change the initial value of $\Lambda$.
The values used in each experiment are reported in \cref{sec:hyperparameters}.

\paragraph*{Scaling factor of \newmethods.}
In the comparison of optimizers (\cref{subsubsec:adam_ng_comparison})
and in the Dirichlet problem (\cref{subsubsec:dirichlet_comparison}),
the scaling factor $\alpha^{(2)}$ is fixed and given by~\eqref{eq:alpha_l}.
In the three remaining experiments,
$\alpha^{(2)}$ is also optimized,
following \cref{alg:newmethod_trainable_alpha}.
We observe that the maxima of $g^{(2)}$ in~\eqref{eq:alpha_l}
may be polluted by abnormally large values of
the second derivatives of the first-level network at a few points.
To avoid this, we remove the $0.1\%$ largest values of
$g^{(2)}$ before taking the maxima.
Each of the $K_{\alpha^{(2)}}$ blocks of network training
is followed by $E_{\alpha^{(2)}} = 10$ Adam steps on $\alpha^{(2)}$.
We take $K_{\alpha^{(2)}} = 8$ for the parametric problems
and $K_{\alpha^{(2)}} = 4$ for the heterogeneous problem.

\begin{table}[!ht]
    \centering
    \small
    \caption{Main parameters of the numerical experiments:
        (A) comparison of optimizers, \cref{subsubsec:adam_ng_comparison};
        (D) Dirichlet problem, \cref{subsubsec:dirichlet_comparison};
        (P1) parametric problem with one source, \cref{subsubsec:one_source_param_comparison};
        (P2) parametric problem with two sources, \cref{subsubsec:two_source_param_comparison};
        (H) heterogeneous problem, \cref{subsec:heterogeneous_comparison}.
        In all experiments, the multilevel methods use $1$ and $4$ subdomains on the two levels,
        \fbpinns use $4$ subdomains, and the overlap ratio is $\eta = 1.5$.
        The reported number $N_c$ of collocation points corresponds to the main training at the final wavenumber
        (for \newmethods, to the training of the second level).
        The Gram matrix of NGD is regularized either with a fixed parameter
        or with the adaptive strategy of \cref{subsubsec:default_settings}.
        The complete list of hyperparameters is given in \cref{sec:hyperparameters}.}
    \label{tab:experiment_settings}
    \begin{tabular}{@{}lccccc@{}}
        \toprule
         & (A)
         & (D)
         & (P1)
         & (P2)
         & (H)                                    \\
        \midrule
        physical domain $\Omega_\mathrm{phys}$
         & $[-5, 5]^2$
         & $[0, 1]^2$
         & $[-5, 5]^2$
         & $[-5, 5]^2$
         & $[-5, 5]^2$                            \\
        wavenumber
         & $k \approx 5.00$
         & $k \approx 62.83$
         & $k \approx 19.50$
         & $k \approx 14.00$
         & $\omega \approx 11.51$                 \\
        boundary treatment
         & PML
         & Dirichlet
         & PML
         & PML
         & PML                                    \\
        PML thickness
         & $\lambda \approx 1.26$
         & ---
         & $\lambda \approx 0.32$
         & $\lambda \approx 0.45$
         & $\nicefrac{8\pi}{\omega} \approx 2.18$ \\
        parameter space $\mathcal{P}$
         & ---
         & ---
         & $[-1, 1]^2$
         & $[0, \pi] \times [1, 2]$
         & ---                                    \\
        \midrule
        hidden layers
         & $3 \times 8$
         & $3 \times 16$
         & $3 \times 12$
         & $3 \times 12$
         & $3 \times 12$                          \\
        Fourier features
         & $10$
         & $30$
         & $10$
         & $10$
         & $10$                                   \\
        Gabor functions $N_G$
         & ---
         & ---
         & $16$
         & $16$
         & $16$                                   \\
        outputs
         & $2$
         & $1$
         & $2$
         & $2$
         & $2$                                    \\
        \midrule
        $N_c$
         & $14003$
         & $20000$
         & $43008$
         & $32007$
         & $47295$                                \\
        optimizer
         & NGD, Adam
         & NGD
         & NGD
         & NGD
         & NGD                                    \\
        Gram regularization
         & fixed
         & fixed
         & adaptive
         & adaptive
         & adaptive                               \\
        pre-training~\eqref{eq:wrong_rhs}
         & yes
         & no
         & yes
         & yes
         & yes                                    \\
        trainable $\alpha^{(2)}$ ($K_{\alpha^{(2)}}$)
         & no
         & no
         & yes ($8$)
         & yes ($8$)
         & yes ($4$)                              \\
        \bottomrule
    \end{tabular}
\end{table}

\paragraph*{Implementation and hardware.}
All methods are implemented in the PyTorch library Scimba~\cite{scimba},
available at \url{https://www.scimba.org/}.
The experiments are conducted in double precision
to make ill-conditioned numerical linear algebra operations
in the optimization algorithm more stable.
All networks are trained and evaluated on a single NVIDIA H100 GPU
of the Grid'5000 testbed,
except for the Dirichlet problem of \cref{subsubsec:dirichlet_comparison},
where the GPU time is measured on a single AMD MI210.
The FD solver is implemented with SciPy
and runs on an Intel Core i9-13950HX CPU\@.

\paragraph*{Budgets, tuning and reproducibility.}
Two conventions hold throughout this section. First, every reported result is a
single training run with a fixed random seed; we therefore avoid drawing conclusions
from differences of a few percent between methods, and say so explicitly where they
occur. Second, the number of epochs and the regularization parameters of the Gram
matrix were tuned separately for each method, so that each is reported at the best
result it could reach rather than at a common setting. Since this makes a comparison at equal epoch
count meaningless, the Dirichlet test case of \cref{subsubsec:dirichlet_comparison}
reports the error against GPU time and compares the three methods at a strict
wall-clock budget, and the parametric cases of \cref{subsec:parametric_comparison}
report the training time alongside the error.

\subsubsection{Reference solutions}
\label{subsubsec:reference_solution}

To compute the errors,
we need a reference solution $\uref$ for each test case.
Except for the Dirichlet problem of \cref{subsubsec:dirichlet_comparison},
the source term is given by~\eqref{eq:definition_of_source}
(or by a sum of two source terms in \cref{subsubsec:two_source_param_comparison}).
The reference solution is therefore the outgoing solution
of the Helmholtz equation in the whole plane,
restricted to the physical domain $\Omega_\mathrm{phys}$.

\paragraph*{Homogeneous problems.}
When the wavenumber $k$ is constant,
this solution is given, for each parameter $\bmu \in \mathcal{P}$,
by the convolution of the source term
with the outgoing fundamental solution of the Helmholtz operator,
\begin{equation}
    \label{eq:green_reference}
    \uref(\bx, \bmu) = \int_{\mathbb{R}^2} \Phi(\bx - \mathbf{y}) \, g(\mathbf{y}, \bmu) \, \mathrm{d}\mathbf{y},
    \qquad
    \Phi(\bx) = -\frac{\iu}{4} H_0^{(2)}\big(k \norm{\bx}\big),
\end{equation}
where $H_0^{(2)}$ is the Hankel function of the second kind and order zero.
For a single source centered at $\bmu$, we have
$g(\mathbf{y}, \bmu) = g(\mathbf{y} - \bmu, \mathbf{0})$,
so that $\uref(\bx, \bmu)$ is a translation of the solution
obtained for a source centered at the origin.
For two sources, $g(\cdot, \bmu)$ is the sum of two such Gaussians,
and, by linearity, $\uref(\cdot, \bmu)$ is the sum of the two corresponding solutions.
The sign convention of $\Phi$ is the one consistent with the PML stretching of \cref{sec:model},
for which outgoing waves behave like $e^{-\iu k \norm{\bx}}$.
Since the Gaussian source decays very fast,
the integral in~\eqref{eq:green_reference} is computed on the square
$[-X_{\mathrm{ref}}, X_{\mathrm{ref}}]^2$, with $X_{\mathrm{ref}} = X + \delta + 1$,
using a uniform grid of $1025 \times 1025$ points
and a fast Fourier transform convolution.
The reference solution is then evaluated at any point of $\Omega_\mathrm{phys}$
by cubic interpolation of these grid values.
In the parametric experiments, this procedure is repeated
for each value of the parameter $\bmu$ at which the error is measured.

\paragraph*{Heterogeneous problem.}
When the wavenumber $k(\bx)$ depends on the space variable,
there is no exact solution in closed form,
and the reference solution is computed with an FD solver.
The operator $\mathcal{D}$ is discretized
with the standard second-order five-point scheme in divergence form,
the stretching coefficients $D_x$ and $D_y$ being evaluated at the cell interfaces,
on a uniform grid of $2048 \times 2048$ points
covering $\Omega_\mathrm{phys}$.

\paragraph*{Finite difference solver for the parametric problems.}
In \cref{subsubsec:one_source_param_comparison,subsubsec:two_source_param_comparison},
we also compare the cost of the neural approaches
with that of a classical FD solver.
This solver uses the same second-order scheme as above,
with a PML of thickness $1.5$ and a quadratic absorption profile.
Contrary to the neural approaches,
for which the degrees of freedom are the trainable weights and biases
of a single network shared by all parameters $\bmu$,
FD has to compute one new solution vector (one complex unknown per grid point including the PML) for each~$\bmu$.

\subsubsection{Error metrics}\label{subsubsec:error_metrics}

There are two natural ways to assess the quality of an approximation $u_\theta$.
The first one is the loss function, that is,
the mean squared residual of the PDE,
\begin{equation*}
    \mathcal{L}(\theta)
    =
    \frac{1}{N_c}
    \sum_{i=1}^{N_c}
    \left|\mathcal{D}[u_\theta](\bx_i,\bmu_i)-g(\bx_i,\bmu_i)\right|^2.
\end{equation*}
It is available during the optimization process and does not require a reference solution,
but it only tells us how well the equation is satisfied,
not how close $u_\theta$ is to the solution.
The second one is the relative $L^2$ error with respect to a reference solution $\uref$,
described in \cref{subsubsec:reference_solution}.
For a region $A \subset \Omega_\mathrm{phys}$, it reads
\begin{equation*}
    E_{L^2}(A)
    = \frac{\norm{u_\theta - \uref}_{L^2(A)}}{\norm{\uref}_{L^2(A)}}.
\end{equation*}
Unless otherwise stated, we take $A = \Omega_\mathrm{phys}$.
We compute this error separately for the real and the imaginary parts of the solution.

For wave problems, however, the relative $L^2$ error alone can be misleading.
When the source is localized, the solution consists of a near field of large amplitude
around the source and of outgoing waves whose amplitude decays with the distance to the source.
The $L^2$ norm is dominated by the near field.
As a consequence, an approximation that captures the near field
but not the outgoing waves can still have a relative $L^2$ error similar
to that of an approximation that captures both well.
Hence, the $L^2$ norm may hide a
better approximation of the oscillatory part of the solution,
even though this part is the hardest to learn
because of the spectral bias of neural networks.
We therefore complement the relative $L^2$ error in three ways.

\paragraph*{Measuring oscillations through the $k$-weighted norm.}
The gradient of a wave with wavenumber $k$ is roughly
$k$ times larger than the wave,
so errors in the oscillations are much more visible
in the gradient than in the function values.
This motivates the use of the $k$-weighted norm
(or Helmholtz energy norm), defined by
\begin{equation*}
    \norm{v}_{k,A}^2 = \norm{\nabla v}_{L^2(A)}^2 + \norm{k v}_{L^2(A)}^2,
\end{equation*}
and of the corresponding relative error
\begin{equation*}
    \varepsilon_k(A) = \frac{\norm{u_\theta - \uref}_{k,A}}{\norm{\uref}_{k,A}}.
\end{equation*}
For the heterogeneous problem, $k = k(\bx)$ is the local wavenumber,
so that the weight adapts to the local wavelength.

\paragraph*{Errors away from the source.}
To remove the influence of the near field,
we also measure the errors away from the source.
Recall that the source term~\eqref{eq:definition_of_source}
is a Gaussian centered at $\bmu$ with standard deviation $s$.
We then measure the errors on the region
\begin{equation*}
    D = \Omega_\mathrm{phys} \setminus B(\bmu, n_s s),
\end{equation*}
where $B(\bmu, n_s s)$ is the disk of radius $n_s s$ centered at the source position $\bmu$.
In practice, we take $n_s = 5$ so that the source is negligible on $D$.
Hence, $D$ mostly contains outgoing waves,
and measuring $E_{L^2}(D)$ and $\varepsilon_k(D)$ allows us to assess how well
the oscillatory part of the solution is captured.

\paragraph*{Amplitude and phase errors.}
Away from the source, the reference solution is a superposition of outgoing waves,
and we can write $\uref \approx \lvert \uref \rvert e^{\iu \varphi_{\mathrm{ref}}}$.
Hence, an approximation of such a field may fail in two ways:
either the amplitude is wrong (for instance, the waves decay too fast),
or the waves are not at the right place (the wavefronts are shifted,
or the wavelength is slightly off).
Both failures increase the $L^2$ and energy-norm errors,
but these errors cannot tell them apart.
We therefore measure the amplitude and the phase separately.
The relative amplitude error on $D$ is
\begin{equation*}
    E_{\mathrm{amp}}
    = \frac{\big\| \lvert u_\theta \rvert - \lvert \uref \rvert \big\|_{L^2(D)}}
    {\norm{\uref}_{L^2(D)}}.
\end{equation*}
It only compares the moduli of the two fields
and does not see where the wavefronts are.
For the phase, we define the error
\begin{equation*}
    E_{\mathrm{phase}}
    = \bigg( \frac{1}{\lvert D \rvert} \int_{D} \Delta\varphi(\bx)^2 \, \mathrm{d}\bx \bigg)^{1/2}
    \text{, \qquad with \quad}
    \Delta\varphi(\bx) = \operatorname{Arg}\big( u_\theta(\bx)\, \overline{\uref(\bx)} \big).
\end{equation*}
The phase is not defined where one of the two fields vanishes;
in practice, the fields are never identically zero,
so $E_{\mathrm{phase}}$ is computed on the whole of~$D$.

\paragraph*{Heterogeneous problem.}
For the heterogeneous problem, the most interesting region is
the inclusion $\Omega_{\mathrm{inc}} \subset \Omega_\mathrm{phys}$,
the disk in which the wave speed differs from that of the background medium.
There, the local wavelength changes,
and the waves are refracted at the interface.
Hence, for this problem, we report errors on $\Omega_\mathrm{phys}$ and~$\Omega_{\mathrm{inc}}$.
The errors on~$\Omega_{\mathrm{inc}}$ show whether the methods resolve the solution
inside the inclusion,
which a global error can hide since the inclusion only covers a small part of the domain.

\subsection{Baseline comparison of domain-decomposition architectures}\label{subsec:baseline}

As a baseline, we start with two simpler test cases.
The first one, in \cref{subsubsec:adam_ng_comparison},
compares the Adam and NGD optimizers in a low-frequency setting
for the problem with PMLs.
The goal of this test case is to eliminate Adam as a candidate optimizer
for the remainder of the paper.
The second one, in \cref{subsubsec:dirichlet_comparison},
compares the three domain-decomposition architectures in a higher-frequency setting
for the simpler problem with Dirichlet boundary conditions.
This test case aims at establishing that \newmethods
can beat the other two architectures in
a simpler setting than the problem with PMLs,
even in its basic version where
the scaling factors $\alpha^{(\ell)}$ are not trainable.

\subsubsection{Comparison of optimization strategies}
\label{subsubsec:adam_ng_comparison}

We compare the three architectures under consideration
(\fbpinns, \mlfbpinns, \newmethods)
with two different optimizers: Adam and NGD\@.
Note that we do not consider the original PINNs in this comparison,
as they were deemed inadequate for solving highly oscillatory problems, see~\cite{fbpinns}.
The hyperparameters of this experiment are reported in \cref{sec:hyperparameters}.
Most notably, we take $k=5$,
a rather low-frequency setting for the Helmholtz equation.
The purpose of this test is not to rank the three architectures,
but to assess the influence of the optimizer.

\begin{figure}[!ht]
    \centering
    \includegraphics[width=0.5\linewidth]{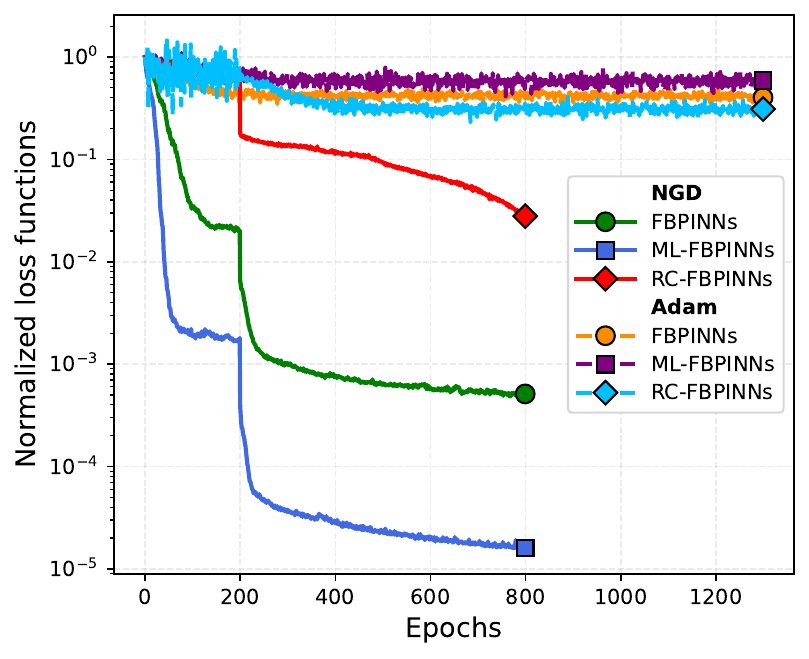}
    \caption{Adam vs.\ NGD test case from \cref{subsubsec:adam_ng_comparison} for $k = 5$: Evolution of the loss function with respect to the epoch number during the optimization process, with the three methods trained with NGD and Adam. The starting point of the loss function is normalized to 1 for better visualization.}
    \label{fig:baseline_loss_k_5.00}
\end{figure}

We start by displaying the loss function with respect to the epoch
number in \cref{fig:baseline_loss_k_5.00}.
All loss functions are normalized to $1$ at the starting point
of the optimization process, for better visualization.
Recall that all methods start their optimization process with a right-hand side
that has a nonzero imaginary part, as explained in \cref{subsec:experemental_setup}.
Replacing it by the correct one explains the drop in the loss functions
at epoch $200$ with NGD for \fbpinns\ and \mlfbpinns.
For \newmethods, the two levels are trained one after the other,
and we display their loss functions one after the other on the same curve.
The modified right-hand side is only used for the first level,
during its first $100$ epochs of training,
while the second level is directly trained with the correct source term.
The first level is trained for $200$ epochs in total,
and the drop at epoch $200$ corresponds to the switch to the training of the second level.
From this point on, the curve shows the loss function of the second-level problem.
Note that the loss function of the second level
is rescaled compared to \fbpinns\ and \mlfbpinns
with a division by the scaling factor $\alpha^{(2)}$.
Hence, the value of the loss function for the second level
is not directly comparable to those of the other two methods.
The main observation we can make from this figure
is that the Adam optimizer fails to converge,
while the loss function decreases with NGD for all three methods.
This means that, as mentioned in e.g.~\cite{pml_dd,JniKiyShuUrbAhmMue2026},
the Adam optimizer is not suitable for solving the current task
with a reasonable epoch budget.

\begin{figure}[!ht]
    \centering

    \labeledgrid[col first=0.129, col last=0.786]
    {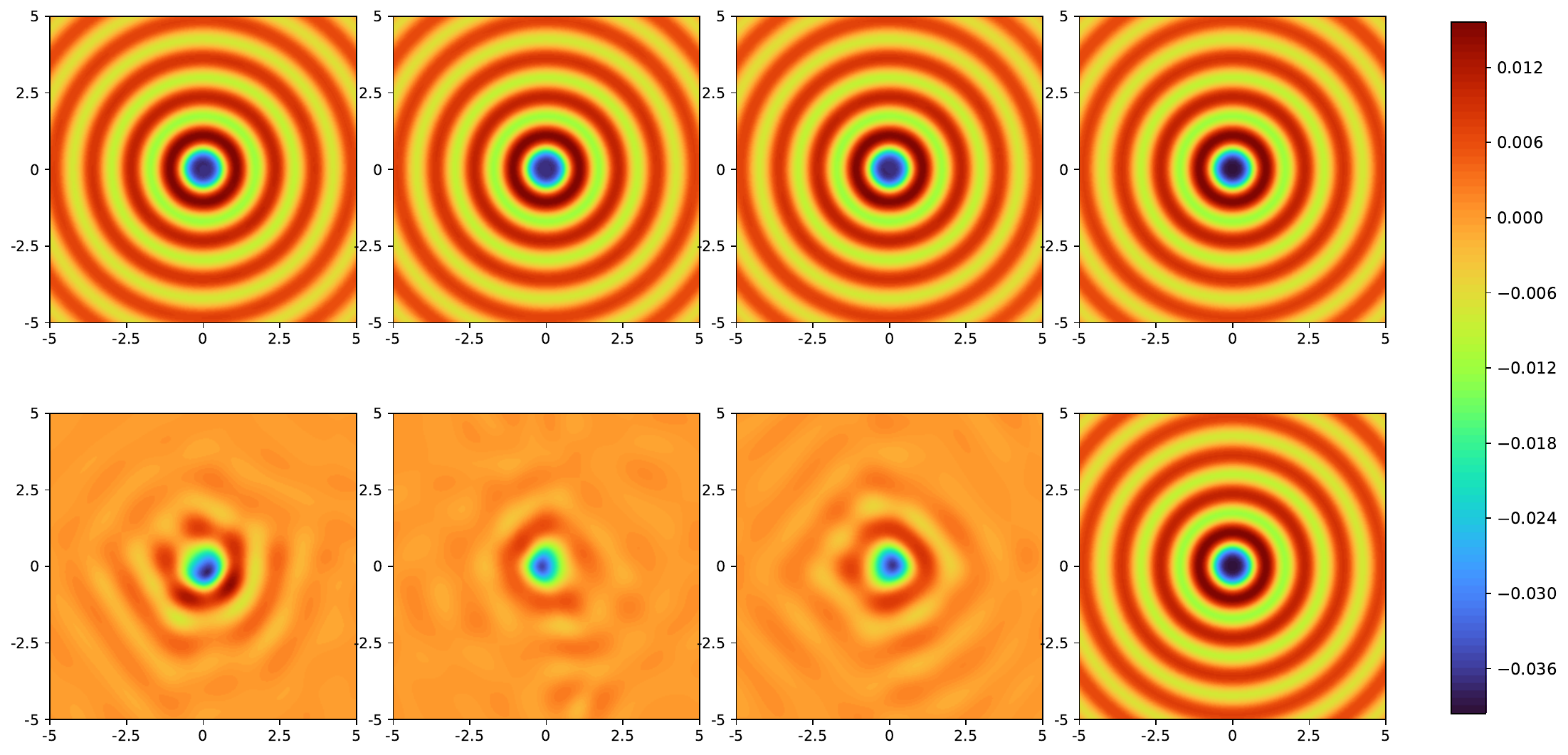}
    {\fbpinn, \mlfbpinn, \newmethod, Reference}
    {NGD, Adam}

    \caption{%
        Adam vs.\ NGD test case from \cref{subsubsec:adam_ng_comparison} for $k = 5$:
        Comparison of \fbpinns, \mlfbpinns, and \newmethods,
        trained with NGD (top row) and Adam (bottom row),
        showing the real part of the approximate solutions (left three columns)
        and of the reference solution (right column).
        All plots share the same color map.%
    }
    \label{fig:parametric_real_k5_optimizers}
\end{figure}

\begin{figure}[!ht]
    \centering

    \labeledgrid[col first=0.128, col last=0.780]
    {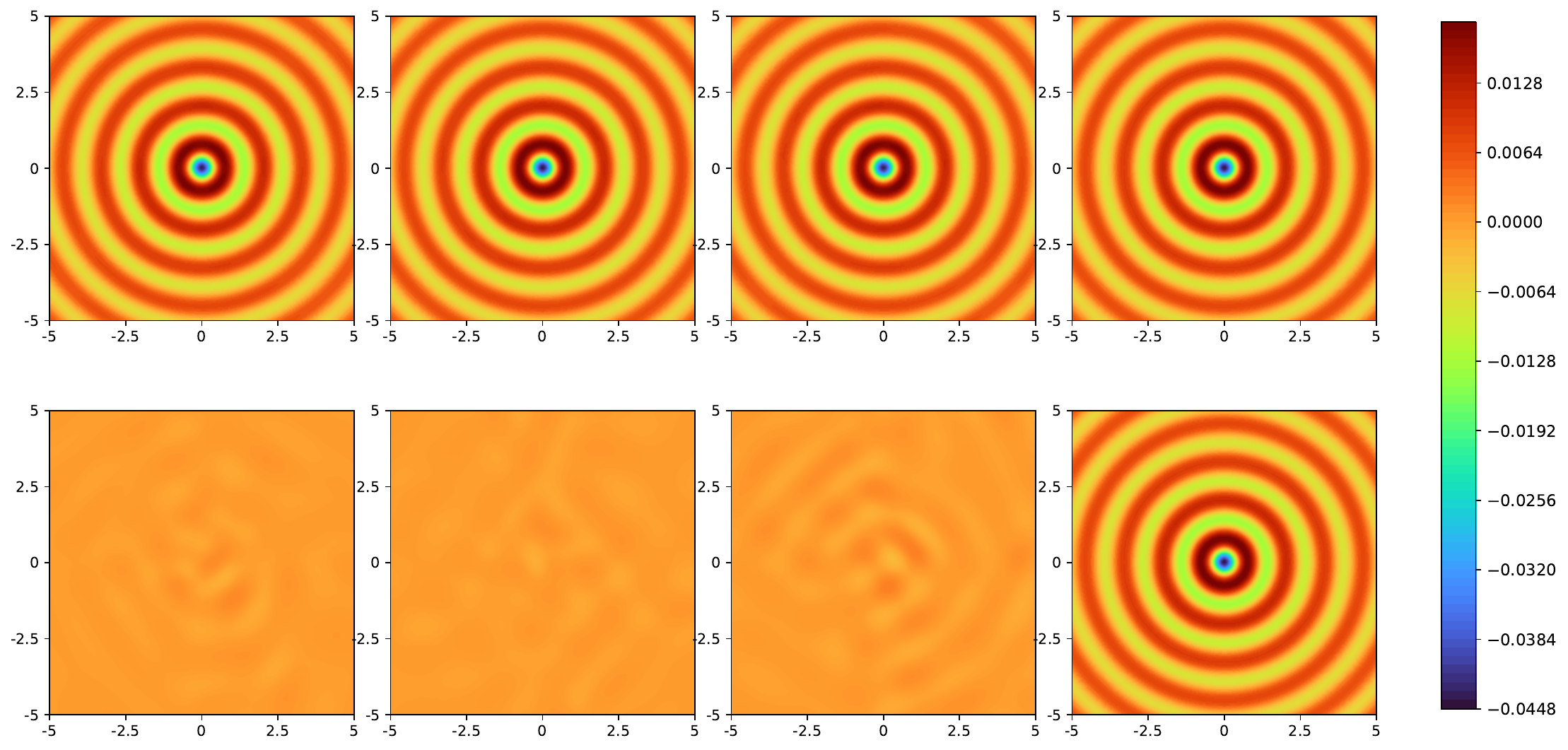}
    {\fbpinn, \mlfbpinn, \newmethod, Reference}
    {NGD, Adam}

    \caption{%
        Adam vs.\ NGD test case from \cref{subsubsec:adam_ng_comparison} for $k = 5$:
        Comparison of \fbpinns, \mlfbpinns, and \newmethods,
        trained with NGD (top row) and Adam (bottom row),
        showing the imaginary part of the approximate solutions (left three columns)
        and of the reference solution (right column).
        All plots share the same color map.%
    }
    \label{fig:parametric_imag_k5_optimizers}

\end{figure}

These observations on the loss function are confirmed by
displaying in \cref{fig:parametric_real_k5_optimizers,fig:parametric_imag_k5_optimizers}
the real and imaginary parts of the approximate solutions, respectively,
for the three methods and the two optimizers.
We see that the Adam optimizer is able to capture a rough outline of the solution,
but completely fails to capture the oscillations, while NGD is able to capture both.
Visually, all three methods seem to perform similarly with NGD\@.

\begin{table}[!ht]
    \centering
    \caption{Comparison of optimization strategies from \cref{subsubsec:adam_ng_comparison}
        for $k = 5$: errors of the approximations obtained with \fbpinns, \mlfbpinns, and \newmethods,
        trained with the NGD and Adam optimizers.
        We report the $L^2$ and $k$-weighted errors of the real (Re) and imaginary (Im) parts
        on $\Omega_\mathrm{phys}$.}
    \label{tab:adam_ng_errors}
    \adamngerrtable{figures/baseline/adam_ng/errors_D_k_5.00.csv}
\end{table}

This is further confirmed by reporting the relative
$L^2$ and $k$-weighted errors in \cref{tab:adam_ng_errors}.
We see that the Adam relative errors are all above $80\%$, indicating a poor approximation of the solution.
On the contrary, the NGD relative errors lie between $1\%$ and $5\%$
for all three methods.
The conclusion of this test is that the Adam optimizer fails
to approximate the solution where NGD succeeds,
and this holds for all three architectures.
Moreover, $k=5$ is a low-frequency setting,
in which we do not expect the additional level of
\newmethods\ to bring a significant benefit.
The advantage of \newmethods\ is expected to appear
at higher frequencies.
Therefore, to disambiguate the three architectures,
we consider a higher-frequency setting in what follows.

\subsubsection{Helmholtz problem in a bounded domain with Dirichlet boundary condition}
\label{subsubsec:dirichlet_comparison}

Equipped with the results of \cref{subsubsec:adam_ng_comparison},
we no longer use the Adam optimizer for the remainder of the paper.
The goal of this section is to compare the three domain-decomposition architectures,
\fbpinns, \mlfbpinns, and \newmethods,
on a simple Helmholtz problem with homogeneous
Dirichlet boundary conditions on the unit square $\Omega=[0,1]^2$.
This is done to reduce the difficulty of the problem (compared to PMLs)
and to focus on the comparison of the three architectures.

The solution is real-valued and satisfies the Helmholtz equation
\begin{equation*}
    \begin{aligned}
        -\Delta u(\bx) - k^2 u(\bx) &= g(\bx),
        && \bx \in \Omega, \\
        u(\bx) &= 0, && \bx \in \partial\Omega,
    \end{aligned}
\end{equation*}
where $u \colon \Omega \to \mathbb{R}$ is real-valued,
$g \colon \Omega \to \mathbb{R}$ is a source term,
and $k$ is a constant wavenumber.
The boundary condition is imposed strongly,
by multiplying the output of each network by $x(1-x)y(1-y)$,
so that the loss function only contains the residual of the Helmholtz equation.
We choose the Gaussian source term
\begin{equation*}
    g(x,y)=\exp\left(-\frac{(x-\nicefrac 1 2)^2+(y-\nicefrac 1 2)^2}{2 s^2}\right).
\end{equation*}
The constant wavenumber is given by $k=\frac{2^q \pi}{1.6}$, while the source width parameter is defined as $s=\frac{0.8}{2^q}$.
Here, $q \in \mathbb{N}$ is an integer
controlling the frequency regime of the problem.
Increasing $q$ leads to higher-frequency solutions and a more localized source term.
In this experiment, we set $q=5$, which corresponds to a wavenumber of $k \approx 62.83$.
We remark that, for $q \in \{3,4,5\}$, the wavenumber is a Dirichlet eigenvalue of the unit square.
The problem, however, remains solvable, since
the solution is unique up the the corresponding eigenfunctions.
The reference solution is obtained using an FD solver on a fine grid
with $2048$ points in each direction.
The hyperparameters of this experiment are reported in \cref{sec:hyperparameters}.

\begin{figure}[!ht]
    \centering
    \includegraphics[width=\textwidth]{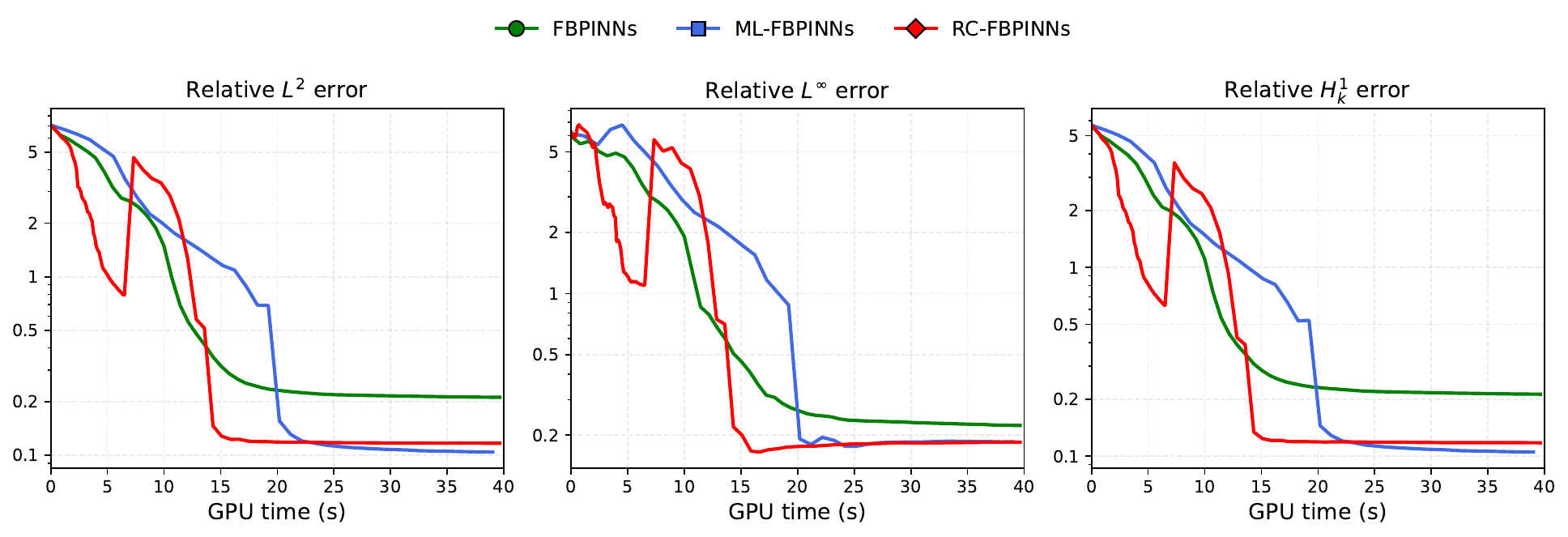}
    \caption{Dirichlet test case from \cref{subsubsec:dirichlet_comparison} for $q=5$ and $k \approx 62.83$: Evolution of the error with respect to the GPU time during the optimization process, with the three methods.
        From left to right, the panels show the relative $L^2$ error, the relative $L^\infty$ error,
        and the relative $k$-weighted ($H^1_k$) error $\varepsilon_k$.}
    \label{fig:dirichlet_error_k_5}
\end{figure}

\begin{figure}[!ht]
    \centering

    \labeledgrid[col first=0.115, col last=0.814, row first=0.240, row last=0.733]
    {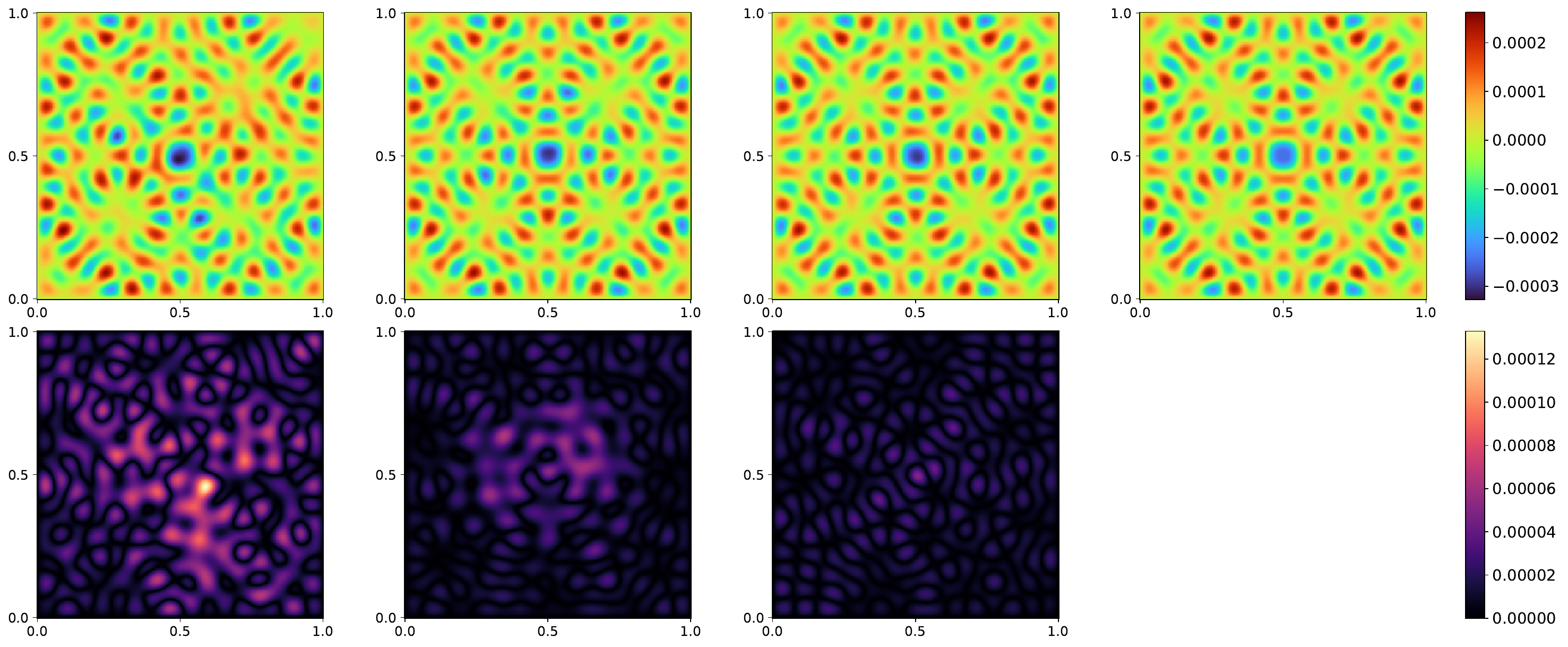}
    {\fbpinn, \mlfbpinn, \newmethod, Reference}
    {Approximation, Pointwise error}

    \caption{%
        Dirichlet test case from \cref{subsubsec:dirichlet_comparison} for $q=5$ and $k \approx 62.83$:
        Comparison of \fbpinns, \mlfbpinns, and \newmethods,
        showing the approximate solution (top row) and the pointwise error (bottom row)
        between the approximation and the reference solution.
        All approximation plots and all error plots
        share the same color map.
        The figure is obtained for networks trained for around $17$ seconds.%
    }
    \label{fig:dirichlet_L_5}

\end{figure}

\cref{fig:dirichlet_error_k_5} shows the evolution of
the error with respect to the GPU time during the optimization process.
In this figure and in \cref{fig:dirichlet_L_5},
the Fourier features are scaled to the wavenumber, as in the default settings of \cref{subsec:experemental_setup}.
More precisely, they are initialized with $\rho = k \approx 7.85$ for $q = 2$,
and then inherited through the continuation in $q$ (see \cref{sec:hyperparameters}).
The GPU time is measured on a single AMD MI210.
We observe that, in all cases, the errors decrease rapidly
during the first few epochs,
owing to the effectiveness of the NGD optimizer.
The error of the \fbpinn method stagnates at a higher value than
that of the other two methods,
which converge toward similar error values.
However, \newmethods\ converge faster than \mlfbpinns,
reaching the error plateau in about $15$ seconds,
compared to about $20$ seconds for \mlfbpinns.
The sharp increase in the error on the
\newmethod\ curves is simply due to the fact that
we first train the first level,
and then the second level,
with a different loss function.
This of course resets the error.

Now, in \cref{fig:dirichlet_L_5},
we show the approximate solutions given by the three methods,
as well as the pointwise error between the approximation and the reference solution.
We emphasize that, to obtain this figure, we have given a strict $17$-second
time budget to all three methods.
This is to measure the regime of interest according to
\cref{fig:dirichlet_error_k_5},
namely, after \newmethods have reached a plateau but before the other two methods have.
We indeed observe that the approximation given by \newmethods
is more accurate than those of the other two methods,
despite all methods being able to correctly capture
the main features of the solution.

\begin{figure}[!ht]
    \centering

    \labeledgrid[col first=0.115, col last=0.814, row first=0.240, row last=0.733]
    {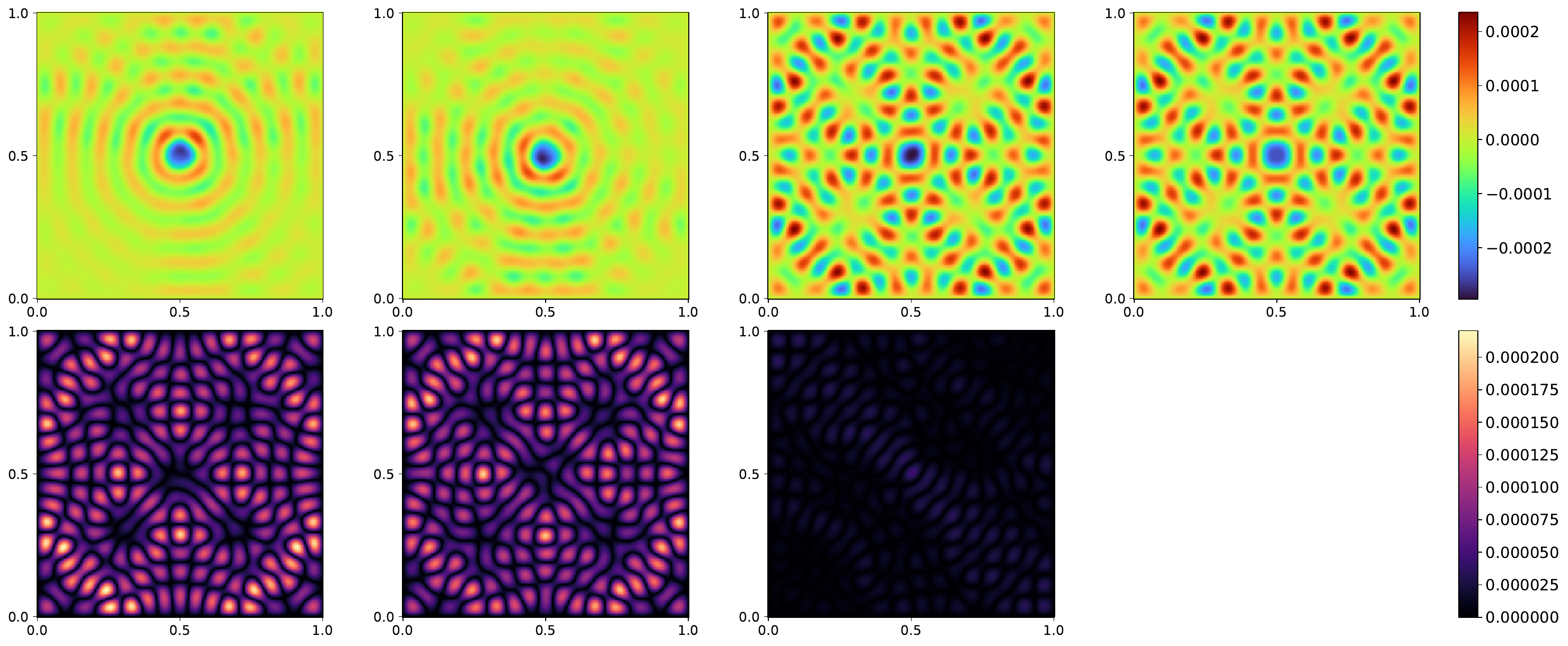}
    {\fbpinn, \mlfbpinn, \newmethod, Reference}
    {Approximation, Pointwise error}

    \caption{%
        Dirichlet test case from \cref{subsubsec:dirichlet_comparison} for $q=5$ and $k \approx 62.83$:
        Comparison of \fbpinns, \mlfbpinns, and \newmethods,
        showing the approximate solution (top row) and the pointwise error (bottom row)
        between the approximation and the reference solution.
        All approximation plots and all error plots
        share the same color map.
        The Fourier features are initialized with the scale $\rho = 1$,
        which is not adapted to the wavenumber.%
    }
    \label{fig:dirichlet_L_5_wrong_FF}

\end{figure}

Lastly, in \cref{fig:dirichlet_L_5_wrong_FF},
we show a configuration similar to that of \cref{fig:dirichlet_L_5},
but with two main differences.
First, the training time is increased to $140$ seconds.
Second, the Fourier features are initialized with the scale $\rho = 1$
instead of a scale adapted to the wavenumber,
so that they are poorly balanced with respect to the frequency of the solution.
Despite this longer training budget,
we observe that the \fbpinn and \mlfbpinn methods
fail to capture the oscillations of the solution,
while \newmethods\ still manage to capture them.
\newmethods\ are therefore less sensitive to the scaling of the Fourier features than the other two architectures, and overcome the spectral bias of the network in this setting.

\subsection{Parametric homogeneous  problems}\label{subsec:parametric_comparison}

We now consider higher-frequency problems in a PML setting.
Namely, \cref{subsubsec:one_source_param_comparison} and
\cref{subsubsec:two_source_param_comparison}
describe two parametric Helmholtz problems with one and two sources, respectively.

\subsubsection{Parametric homogeneous problem with one source}\label{subsubsec:one_source_param_comparison}

We first consider a parametric Helmholtz problem with a single source whose position varies within the computational domain. The source location is described by two parameters, $\bmu=(\mu_1,\mu_2)$, with $\mu_1,\mu_2\in[-1,1]$.
Thus, the parameter space is given by
$\mathcal{P}=[-1,1]^2$.
We once again highlight that we are looking for the full solution map
$u \colon \Omega_\mathrm{phys} \times \mathcal{P} \to \mathbb{C}$,
which is a function of the four variables $x$, $y$, $\mu_1$, and $\mu_2$.
Thus, once optimized, the networks provide an approximation of the solution
for any source position $\bmu \in \mathcal{P}$, at the cost of a single forward evaluation.

The hyperparameters of this experiment are reported in \cref{sec:hyperparameters}.
In particular, we take $k \approx 19.5$,
the highest wavenumber among the homogeneous problems with PML considered in this paper.
The scaling factor~$\alpha^{(2)}$ of \newmethods is now trainable,
as described in \cref{subsubsec:default_settings}.
In this problem, the Gram matrix becomes singular with the default floor $\Lambda_{\min}$
for all three methods,
and we had to increase it for each of them (see \cref{tab:hp_optimizer}).

\begin{figure}[!ht]
    \centering
    \includegraphics[width=0.5\linewidth]{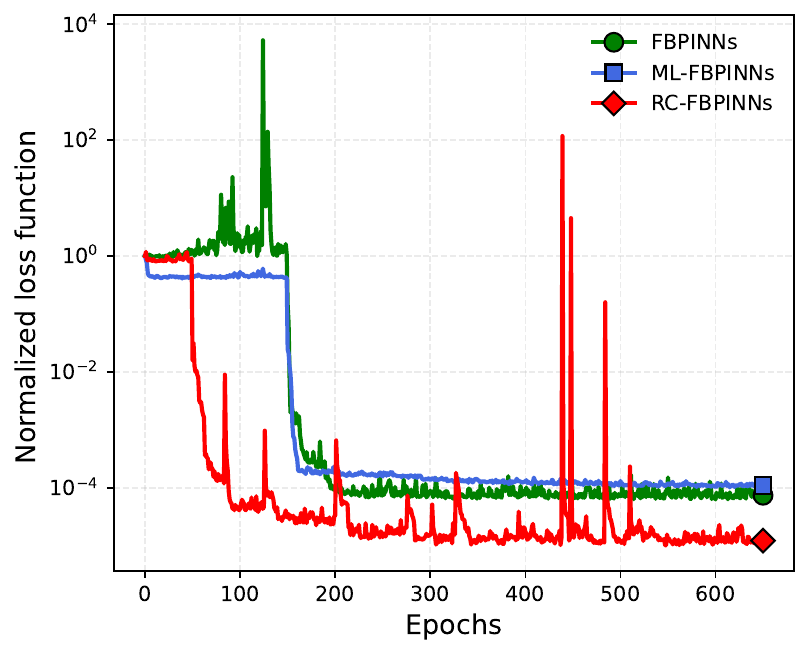}
    \caption{Parametric test case with one source from \cref{subsubsec:one_source_param_comparison} for $k \approx 19.5$: Evolution of the loss function with respect to the epoch number during the optimization process, with the three methods. The starting point of the loss function is normalized to 1 for better visualization.}
    \label{fig:param_loss_k_19_5}
\end{figure}

We start by displaying the evolution of the loss function during the optimization process
in \cref{fig:param_loss_k_19_5}.
As in the other problems with PML, the training starts with the modified right-hand side~\eqref{eq:wrong_rhs}.
Replacing it by the correct one explains the drop in the loss functions
of \fbpinns and \mlfbpinns after about $150$ epochs,
and of \newmethods after about $50$ epochs.
After this drop, the loss functions of \fbpinns and \mlfbpinns stagnate
until the end of the training.
The second level of \newmethods is trained from epoch $150$ onwards.
The loss function of \newmethods reaches a lower plateau,
about one order of magnitude below that of the other two methods.
It exhibits a few isolated peaks during the training of the second level,
after which the optimizer quickly recovers the previous level of the loss function.

\begin{figure}[!ht]
    \centering

    \labeledgrid[width=0.9\linewidth, trim left=90, trim top=20, col first=0.137, col last=0.805, row first=0.114, row last=0.855]
    {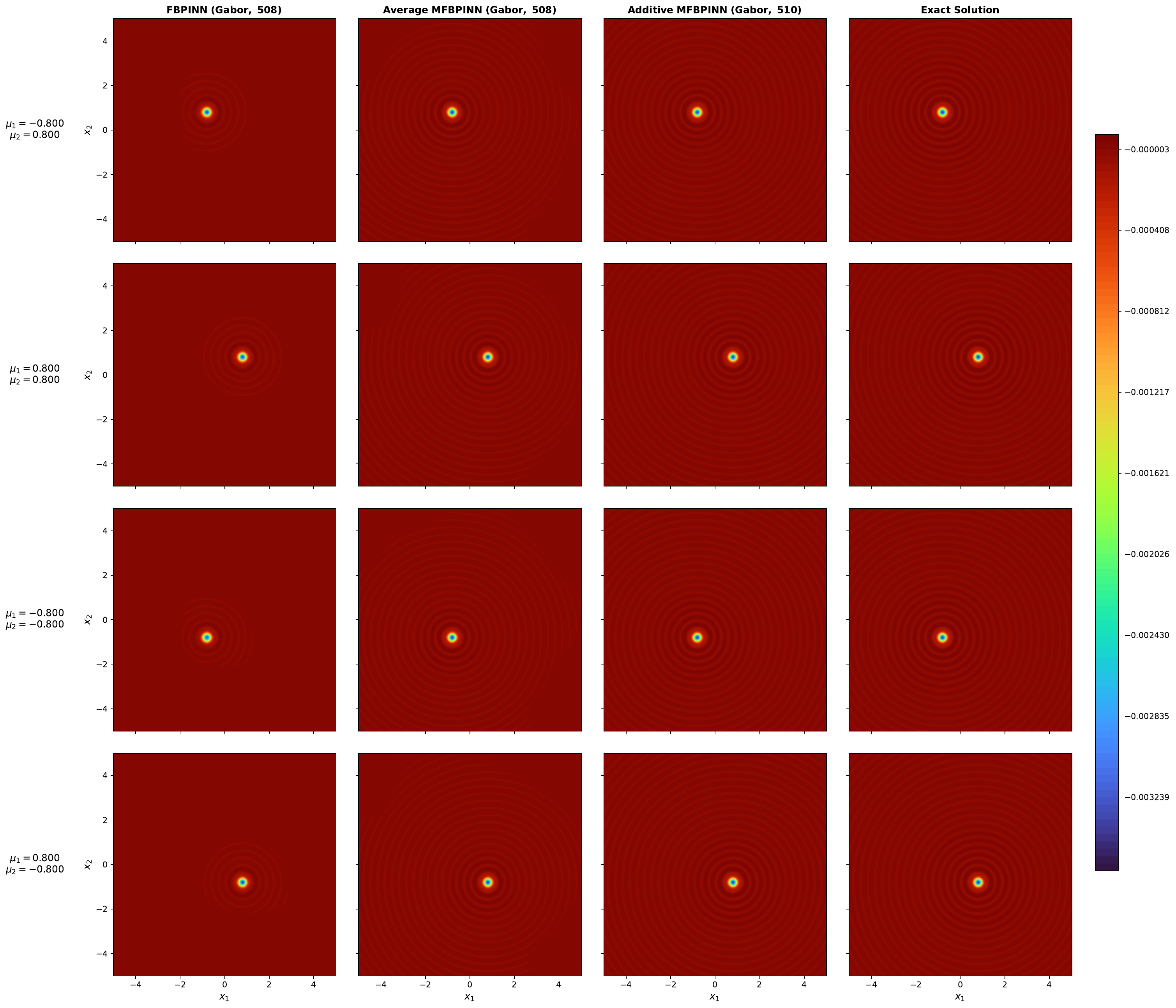}
    {\fbpinn, \mlfbpinn, \newmethod, Reference}
    {{$\bmu=(-0.8,\,0.8)$}, {$\bmu=(0.8,\,0.8)$}, {$\bmu=(-0.8,\,-0.8)$}, {$\bmu=(0.8,\,-0.8)$}}

    \caption{%
        Parametric test case with one source from \cref{subsubsec:one_source_param_comparison} for $k \approx 19.5$:
        Comparison of \fbpinns, \mlfbpinns, and \newmethods,
        showing the real part of the approximate solutions (left three columns)
        and of the reference solution (right column),
        for four values of the parameters $\bmu = (\mu_1, \mu_2)$ (one per row).
        All plots share the same color map.%
    }
    \label{fig:parametric_real_k19_5}

\end{figure}

\begin{figure}[!ht]
    \centering

    \labeledgrid[width=0.9\linewidth, trim left=90, trim top=20, col first=0.137, col last=0.801, row first=0.114, row last=0.855]
    {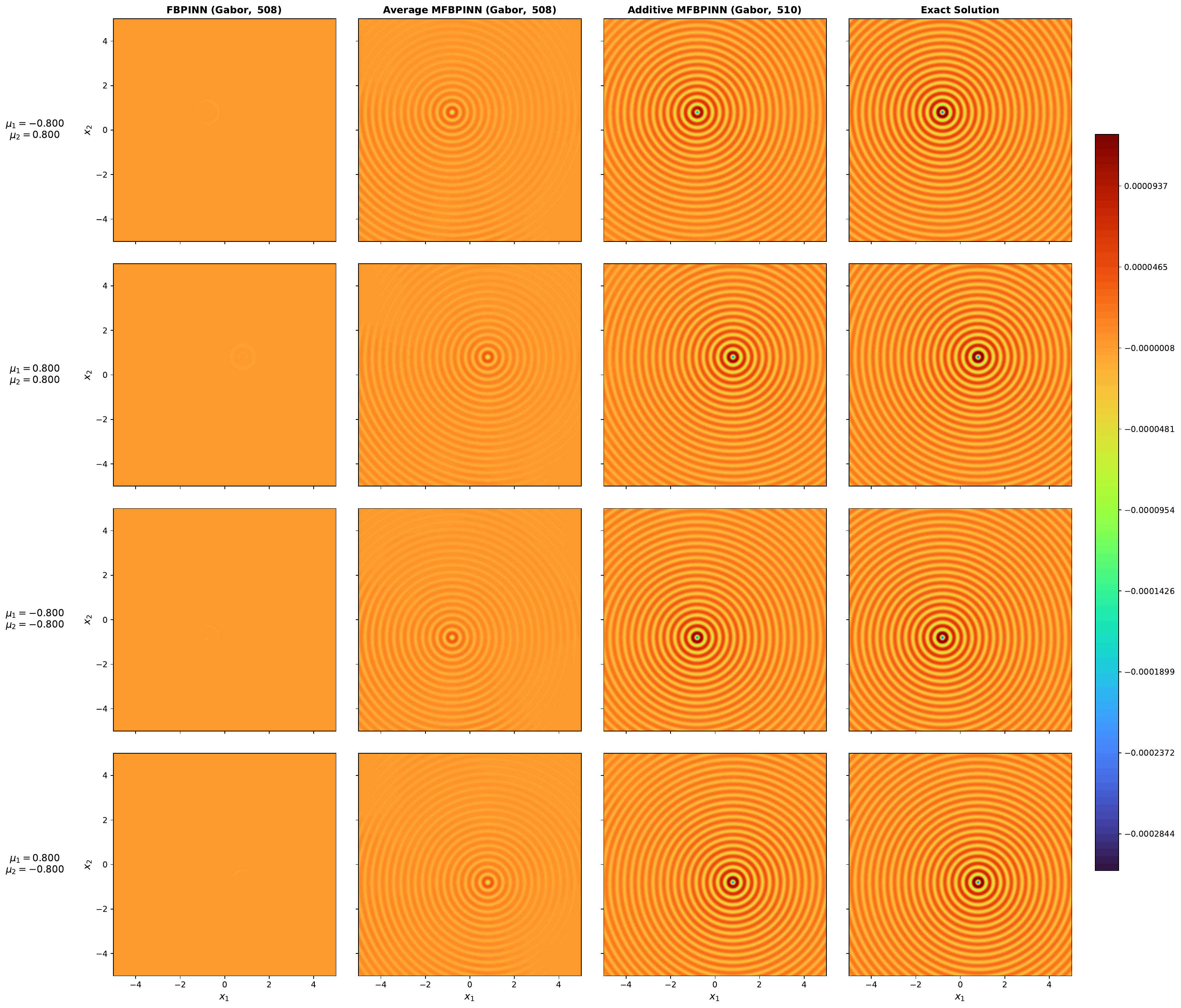}
    {\fbpinn, \mlfbpinn, \newmethod, Reference}
    {{$\bmu=(-0.8,\,0.8)$}, {$\bmu=(0.8,\,0.8)$}, {$\bmu=(-0.8,\,-0.8)$}, {$\bmu=(0.8,\,-0.8)$}}

    \caption{%
        Parametric test case with one source from \cref{subsubsec:one_source_param_comparison} for $k \approx 19.5$:
        Comparison of \fbpinns, \mlfbpinns, and \newmethods,
        showing the imaginary part of the approximate solutions (left three columns)
        and of the reference solution (right column),
        for four values of the parameters $\bmu = (\mu_1, \mu_2)$ (one per row).
        All plots share the same color map.%
    }
    \label{fig:parametric_imag_k19_5}

\end{figure}

Then, we display the real and imaginary parts of the approximate solutions in
\cref{fig:parametric_real_k19_5,fig:parametric_imag_k19_5},
respectively, for four values of the parameters,
$\bmu \in \{(-0.8, 0.8), (0.8, 0.8), (-0.8, -0.8), (0.8, -0.8)\}$.
For the real part, the solution is dominated by the near field around the source,
which the three methods locate correctly for every value of $\bmu$.
The amplitude of this near field is however underestimated,
especially by \fbpinns.
The differences between the methods are clearer on the imaginary part.
The approximation given by \fbpinns is almost zero in the whole domain.
\mlfbpinns recover the outgoing waves, but with a much smaller amplitude than the reference one.
\newmethods approximate the outgoing waves with the correct wavelength
and amplitude in the whole physical domain
and for the four source positions.
Moreover, only \newmethods reproduce the peak of the imaginary part
located at the source.

\begin{table}[!ht]
    \centering
    \caption{%
        Parametric test case with one source from \cref{subsubsec:one_source_param_comparison} for $k \approx 19.5$:
        statistics of the errors between the approximation given by each method
        and the reference solution, over $1000$ randomly sampled parameters $\bmu \in \mathcal{P}$.
        We report the mean, standard deviation (Std), minimum, and maximum of
        all error metrics defined in \cref{subsubsec:error_metrics}.
        The smallest value among the three methods is in bold.%
    }
    \label{tab:parametric_error_statistics}
    \paramerrtable[19.5]{figures/parametric/1_source_k19.5/statistics_k_19.50_Nmu_1000.csv}
\end{table}

To quantify these observations,
we report in \cref{tab:parametric_error_statistics}
statistics of the errors over $1000$ pairs of parameters
sampled uniformly at random in $\mathcal{P}$.
On $\Omega_\mathrm{phys}$, \newmethods achieve the lowest mean errors,
both on the real and imaginary parts and for the $k$-weighted error.
The errors on $D$, where the peak placed at the source is removed,
show how well each method captures the outgoing waves.
There, the errors of \fbpinns are close to $100\%$ on both the real and the imaginary part,
which confirms that this method only captures the near field.
In contrast, \newmethods once again perform the best
among the three methods.

\begin{table}[!ht]
    \centering
    \caption{%
        Parametric test case with one source from \cref{subsubsec:one_source_param_comparison} for $k \approx 19.5$:
        number of points $N_x$ per direction in $\Omega_\mathrm{phys}$ (FD only),
        number of dofs (for FD, counts the dofs in the physical and the PML domains, multiplied by $2$ for the real and imaginary parts, and for the networks, includes the Fourier frequencies, the trainable parameters of the Gabor layer and, for \newmethods, the two real components of $\alpha^{(2)}$),
        mean error $\varepsilon_k(D)$,
        offline and online cost of the evaluation of the solution for $1000$ randomly sampled parameters.
        The FD schemes are run on the coarsest grid whose error $\varepsilon_k(D)$
        is not larger than the error of the corresponding neural approach.
    }
    \label{tab:parametric_computation_time}
    \begin{tabular}{lrrrrr}
        \toprule
        \textbf{Method} & $\boldsymbol{N_x}$   & \textbf{dofs}                     & $\boldsymbol{\varepsilon_k(D)}$
                        & \textbf{Offline (s)} & \textbf{Online, 1000 param.\ (s)}                                                           \\
        \midrule
        \fbpinns        & ---                   & $4\,408$                          & $97.0\,\%$                      & $865.36$  & $18.61$   \\
        \mlfbpinns      & ---                   & $5\,510$                          & $64.5\,\%$                      & $1255.50$ & $25.21$   \\
        \newmethods     & ---                   & $5\,512$                          & $13.1\,\%$                      & $1078.56$ & $21.39$   \\
        \midrule
        FD(\fbpinns)    & $280$                & $264\,992$                        & $94.9\,\%$                      & $5.79$    & $110.43$  \\
        FD(\mlfbpinns)  & $352$                & $419\,528$                        & $63.3\,\%$                      & $9.83$    & $167.74$  \\
        FD(\newmethods) & $832$                & $2\,341\,448$                     & $11.8\,\%$                      & $100.94$  & $1034.36$ \\
        \bottomrule
    \end{tabular}
\end{table}

\begin{figure}[!ht]
    \centering
    \begin{tikzpicture}
        \begin{axis}[
                width=0.48\linewidth,
                height=0.40\linewidth,
                xmode=log, ymode=log,
                xmin=1, xmax=100000,
                ymin=2.5, ymax=10000,
                xtick={1,10,100,1000,10000,100000},
                xticklabels={$10^0$,$10^1$,$10^2$,$10^3$,$10^4$,$10^5$},
                ytick={1,10,100,1000,10000},
                yticklabels={$10^0$,$10^1$,$10^2$,$10^3$,$10^4$},
                xlabel={Number $N$ of evaluated parameters},
                ylabel={Total cost (s)},
                legend to name=leg_parametric_one_source,
                legend cell align=left,
                legend columns=3,
                legend style={font=\small, /tikz/every even column/.append style={column sep=0.6em}},
                grid=major,
                grid style={gray!25},
            ]
            \addplot[domain=0:5, samples=100, thick, blue]                   ({10^x}, {865.36  + 10^x*18.61/1000});
            \addlegendentry{\fbpinns}
            \addplot[domain=0:5, samples=100, thick, orange]                 ({10^x}, {1255.50 + 10^x*25.21/1000});
            \addlegendentry{\mlfbpinns}
            \addplot[domain=0:5, samples=100, thick, green!60!black]         ({10^x}, {1078.56 + 10^x*21.39/1000});
            \addlegendentry{\newmethods}
            \addplot[domain=0:5, samples=100, thick, dashed, blue]           ({10^x}, {5.79    + 10^x*110.43/1000});
            \addlegendentry{FD(\fbpinns)}
            \addplot[domain=0:5, samples=100, thick, dashed, orange]         ({10^x}, {9.83    + 10^x*167.74/1000});
            \addlegendentry{FD(\mlfbpinns)}
            \addplot[domain=0:5, samples=100, thick, dashed, green!60!black] ({10^x}, {100.94  + 10^x*1034.36/1000});
            \addlegendentry{FD(\newmethods)}
            \addplot[only marks, mark=*, mark size=2pt, blue]           coordinates {(9361, 1039.6)};
            \addplot[only marks, mark=*, mark size=2pt, orange]         coordinates {(8740, 1475.8)};
            \addplot[only marks, mark=*, mark size=2pt, green!60!black] coordinates {(965, 1099.2)};
            \draw[densely dotted, thick, green!60!black] (axis cs:965,1099.2) -- (axis cs:965,5)
            node[anchor=east, font=\footnotesize, text=green!60!black, inner sep=2pt] {$N \approx 970$};
            \draw[densely dotted, thick, orange] (axis cs:8740,1475.8) -- (axis cs:8740,5)
            node[anchor=east, font=\footnotesize, text=orange, inner sep=2pt] at (axis cs:9361,15) {$N \approx 8740$};
            \draw[densely dotted, thick, blue] (axis cs:9361,1039.6) -- (axis cs:9361,5)
            node[anchor=west, font=\footnotesize, text=blue, inner sep=2pt] {$N \approx 9360$};
        \end{axis}
    \end{tikzpicture}\hfill
    \begin{tikzpicture}
        \begin{axis}[
                width=0.48\linewidth,
                height=0.40\linewidth,
                xmode=log, ymode=log,
                xmin=0.75, xmax=1000,
                ymin=2000, ymax=5e9,
                xtick={1,10,100,1000,10000,100000},
                xticklabels={$10^0$,$10^1$,$10^2$,$10^3$,$10^4$,$10^5$},
                ytickten={2,3,4,5,6,7,8,9,10,11},
                yticklabels={$10^2$,$10^3$,$10^4$,$10^5$,$10^6$,$10^7$,$10^8$,$10^9$,$10^{10}$,$10^{11}$},
                xlabel={Number $N$ of evaluated parameters},
                ylabel={Total number of dofs},
                grid=major,
                grid style={gray!25},
            ]
            \addplot[domain=0:5, samples=100, thick, blue]                   ({10^x}, {4408});
            \addplot[domain=0:5, samples=100, thick, orange]                 ({10^x}, {5510});
            \addplot[domain=0:5, samples=100, thick, green!60!black]         ({10^x}, {5512});
            \addplot[domain=0:5, samples=100, thick, dashed, blue]           ({10^x}, {10^x*264992});
            \addplot[domain=0:5, samples=100, thick, dashed, orange]         ({10^x}, {10^x*419528});
            \addplot[domain=0:5, samples=100, thick, dashed, green!60!black] ({10^x}, {10^x*2341448});
            \draw[densely dotted, thick, blue, Latex-Latex] (axis cs:1,4408) -- (axis cs:1,264992)
            node[anchor=west, font=\scriptsize, text=blue, inner sep=1pt] at (axis cs:1.1,22000) {$\times 60$};
            \draw[densely dotted, thick, orange, Latex-Latex] (axis cs:1,5510) -- (axis cs:1,419528)
            node[anchor=west, font=\scriptsize, text=orange, inner sep=1pt] at (axis cs:1.1,80000) {$\times 76$};
            \draw[densely dotted, thick, green!60!black, Latex-Latex] (axis cs:1,5512) -- (axis cs:1,2341448)
            node[anchor=west, font=\scriptsize, text=green!60!black, inner sep=1pt] at (axis cs:1.1,1800000) {$\times 425$};
        \end{axis}
    \end{tikzpicture}

    \pgfplotslegendfromname{leg_parametric_one_source}
    \caption{%
        Parametric test case with one source from \cref{subsubsec:one_source_param_comparison} for $k \approx 19.5$:
        total cost (left) and total number of stored dofs (right) of each method
        with respect to the number $N$ of evaluated parameters $\bmu$.
        Each neural approach (solid line) is compared with the FD solver of the same accuracy
        (dashed line of the same color).
        Left panel: the total cost is the offline cost plus the online cost of the $N$ evaluations;
        the dots are the break-even points.
        Right panel: the dofs are the total number of dofs stored by each method for the $N$ evaluations;
        the arrows show the ratio between the dof count of each FD solver and of the corresponding network, at $N = 1$.
    }
    \label{fig:parametric_break_even_one_source}
\end{figure}
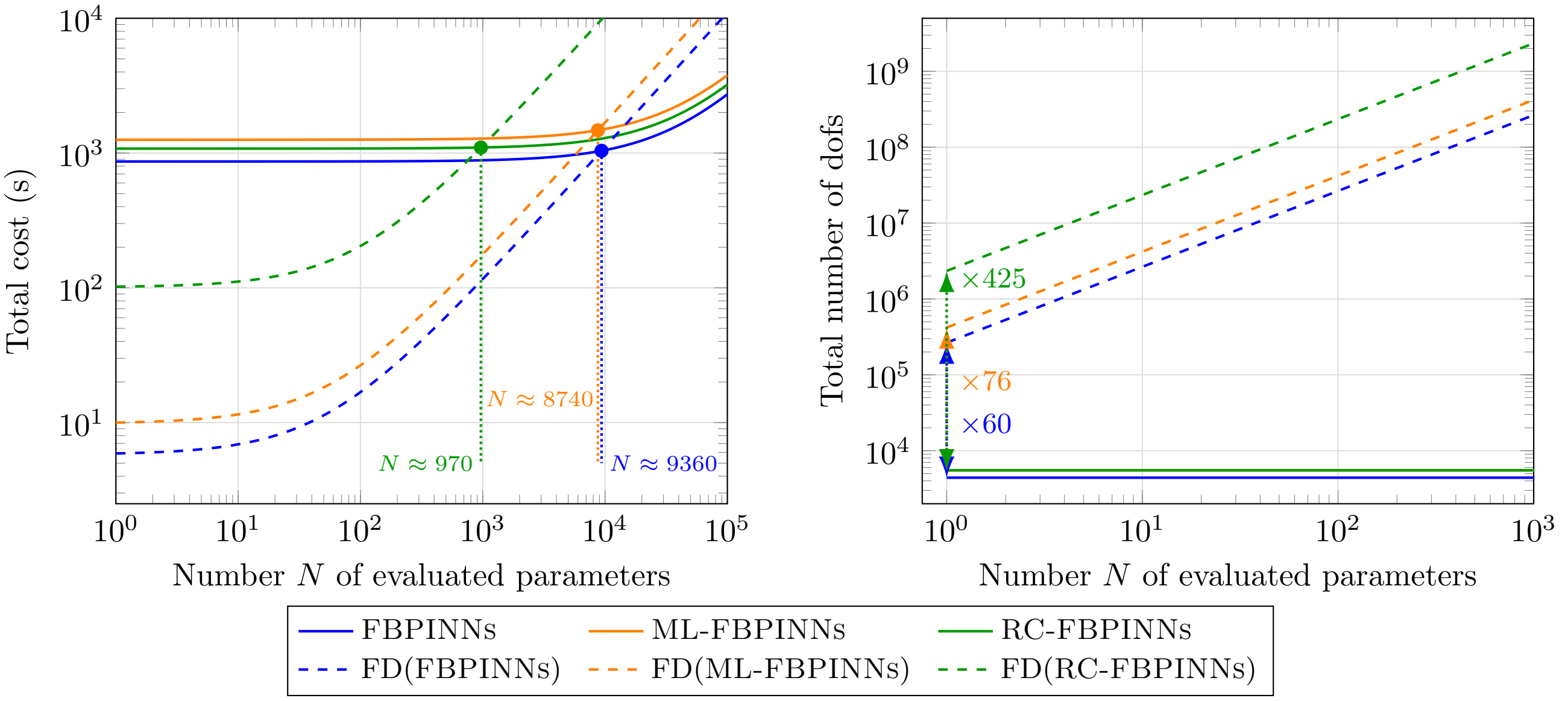

Lastly, in \cref{tab:parametric_computation_time},
we compare the cost of the three methods
with that of the FD solver described in \cref{subsubsec:reference_solution}.
More specifically, we compare both the computational time
and the storage (using the number of stored dofs) used by each method and FD\@.
Each neural approach is compared with the FD solver that reaches the same error $\varepsilon_k(D)$,
and is evaluated on a $256 \times 256$ grid in the physical domain.
\begin{itemize}[nosep]
    \item Starting with computation time, the offline cost of the neural approaches is the training time,
          while that of the FD solver is the assembly and the factorization of the matrix.
          The FD solvers have a much smaller offline cost,
          between $6$ and $100$ seconds against about $15$ to $20$ minutes of training,
          since their matrix does not depend on $\bmu$ and is factorized only once.
          The situation is reversed for the online cost.
          Evaluating the neural approaches for $1000$ parameters takes about $20$ seconds,
          which is much quicker than an error-matched FD solver.
          In the left panel of \cref{fig:parametric_break_even_one_source},
          we display the total cost of each method
          with respect to the number~$N$ of parameters $\bmu$.
          This total cost is the sum of the offline cost and of the online cost of $N$ evaluations.
          \newmethods become cheaper than FD of the same accuracy from
          about a thousand parametric simulations,
          whereas roughly ten times more are needed for
          \mlfbpinns and \fbpinns to be competitive with FD
          in terms of computational time.
    \item In addition to the computational time,
          we also report the number of dofs
          required for each method to reach the same error.
          The networks have about $5000$ trainable dofs,
          shared by all the source positions,
          while FD has to compute a new solution with $60$ to $425$ times more dofs
          for each source position.
          The accuracy of \newmethods requires a fine FD grid
          with more than two million dofs.
          This is illustrated in the right panel of \cref{fig:parametric_break_even_one_source}:
          the dof count of the networks does not depend on $N$,
          whereas that of FD grows linearly and is larger from the first parameter on.
\end{itemize}
We regard the dof count as the most robust part of the comparison.
The online times depend on the hardware and on the implementation:
parallel FD solvers would reduce the gap in wall-clock time,
and a higher-order scheme would be more cost-effective than the second-order one we use.
Even if the dof count may be affected by these choices,
any grid-based solver stores at least a few unknowns per wavelength and per direction,
and one solution vector of that size for each parameter.
In contrast, a single set of a few thousand trainable dofs
covers the whole four-dimensional problem,
with two dimensions of space and two of parameters.

\subsubsection{Parametric homogeneous problem with two sources}\label{subsubsec:two_source_param_comparison}

We now consider a parametric Helmholtz problem with two sources
whose positions vary within the computational domain.
The two sources are placed symmetrically about the origin,
and their positions are described by two parameters,
$\bmu=(\mu_1,\mu_2)$, where $\mu_1\in[0,\pi]$ is an angle
and $\mu_2\in[1,2]$ is the distance of each source from the origin.
Thus, the parameter space is given by
$\mathcal{P}=[0,\pi] \times [1,2]$.
The centers of the two sources are
\[
    \bx_0(\bmu) = \big(\mu_2 \cos(\mu_1), \mu_2 \sin(\mu_1)\big)
    \quad \text{and} \quad
    \bx_1(\bmu) = -\bx_0(\bmu),
\]
so that both sources lie on the line through the origin
making the angle $\mu_1$ with the $x$-axis.
The source term~\eqref{eq:definition_of_source} is then replaced by
\begin{equation*}
    g_2(\bx, \bmu) = g\big(\bx, \bx_0(\bmu)\big) + g\big(\bx, \bx_1(\bmu)\big).
\end{equation*}
The hyperparameters of this experiment are reported in \cref{sec:hyperparameters}.
In particular, we take $k \approx 14$
to get a reasonably high-frequency problem.

This problem is the one where the methods differ the most in terms of tuning.
For \fbpinns and \mlfbpinns, the Gram matrix becomes singular
unless the floor $\Lambda_{\min}$ is increased up to $10^{-5}$ and $10^{-3}$ respectively,
which slows down the training.
For \newmethods, a floor of $10^{-10}$ is enough,
which is close to the default value.

\begin{figure}[!ht]
    \centering
    \includegraphics[width=0.5\linewidth]{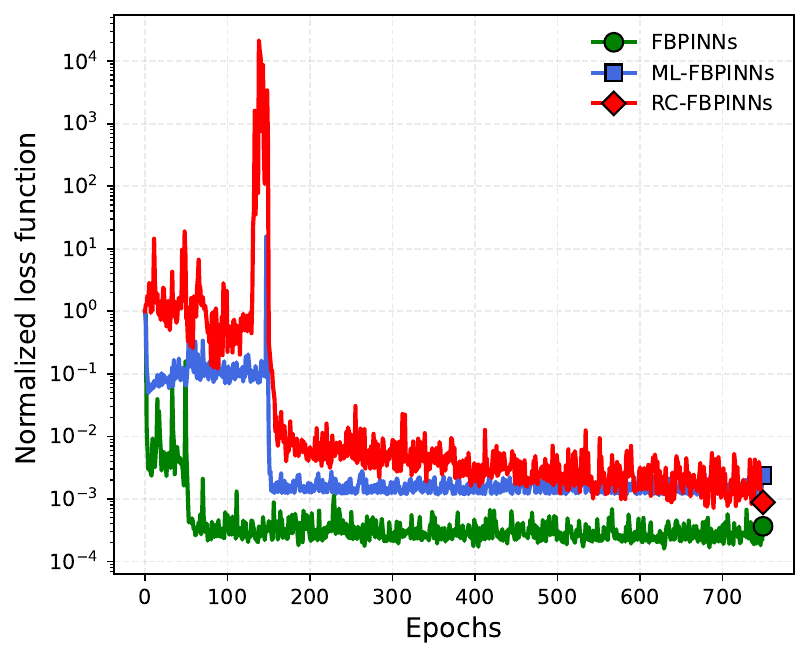}
    \caption{Parametric test case with two sources from \cref{subsubsec:two_source_param_comparison} for $k \approx 14$: Evolution of the loss function with respect to the epoch number during the optimization process, with the three methods. The starting point of the loss function is normalized to 1 for better visualization.}
    \label{fig:2param_loss_k_14}
\end{figure}

We start by displaying the evolution of the loss function during the optimization process
in \cref{fig:2param_loss_k_14}.
We observe similar drops in the loss function
as in the previous cases,
whenever the right-hand side is changed
or the second level of \newmethods starts being optimized.
After these drops, the loss functions of \fbpinns and \mlfbpinns stagnate
until the end of the training,
while the loss function of \newmethods keeps decreasing slowly
and reaches the level of \mlfbpinns.
Note that \fbpinns reach the smallest value of the normalized loss function,
even though they have by far the largest errors,
as we will see in \cref{tab:parametric_error_statistics_two_sources}.
This is not a contradiction, since each loss function is normalized
by its initial value, the minimal values obtained by different methods
are not directly comparable.

\begin{figure}[!ht]
    \centering

    \labeledgrid[width=0.9\linewidth, col first=0.137, col last=0.793, row first=0.122, row last=0.852]
    {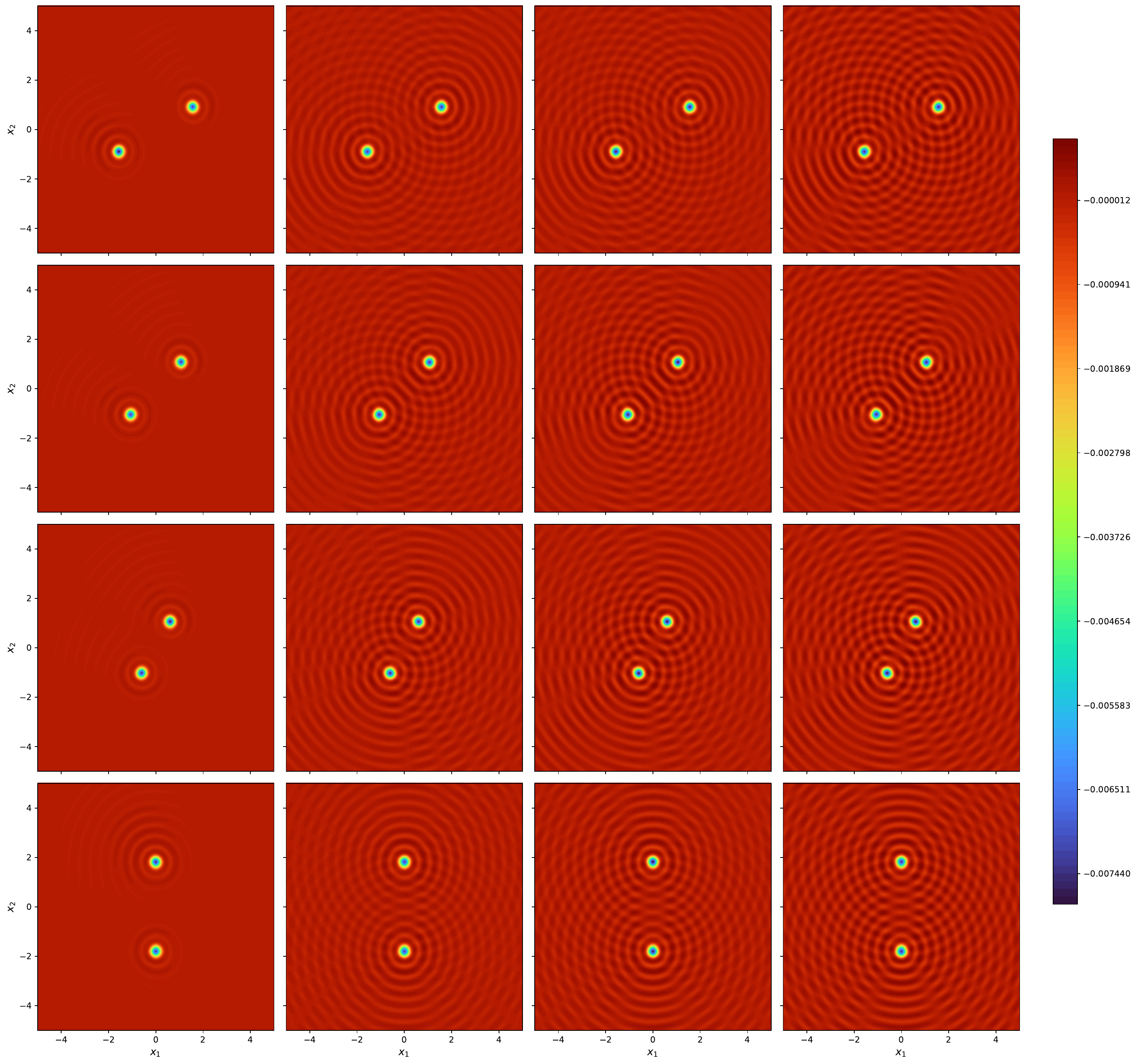}
    {\fbpinn, \mlfbpinn, \newmethod, Reference}
    {{$\bmu=(\nicefrac{\pi}{6},\,1.8)$}, {$\bmu=(\nicefrac{\pi}{4},\,1.5)$}, {$\bmu=(\nicefrac{\pi}{3},\,1.2)$}, {$\bmu=(\nicefrac{\pi}{2},\,1.8)$}}

    \caption{%
        Parametric test case with two sources from \cref{subsubsec:two_source_param_comparison} for $k \approx 14$:
        Comparison of \fbpinns, \mlfbpinns, and \newmethods,
        showing the real part of the approximate solutions (left three columns)
        and of the reference solution (right column),
        for four values of the parameters $\bmu = (\mu_1, \mu_2)$ (one per row).
        All plots share the same color map.%
    }
    \label{fig:parametric_real_k14_two_sources}

\end{figure}

\begin{figure}[!ht]
    \centering

    \labeledgrid[width=0.9\linewidth, col first=0.137, col last=0.793, row first=0.122, row last=0.852]
    {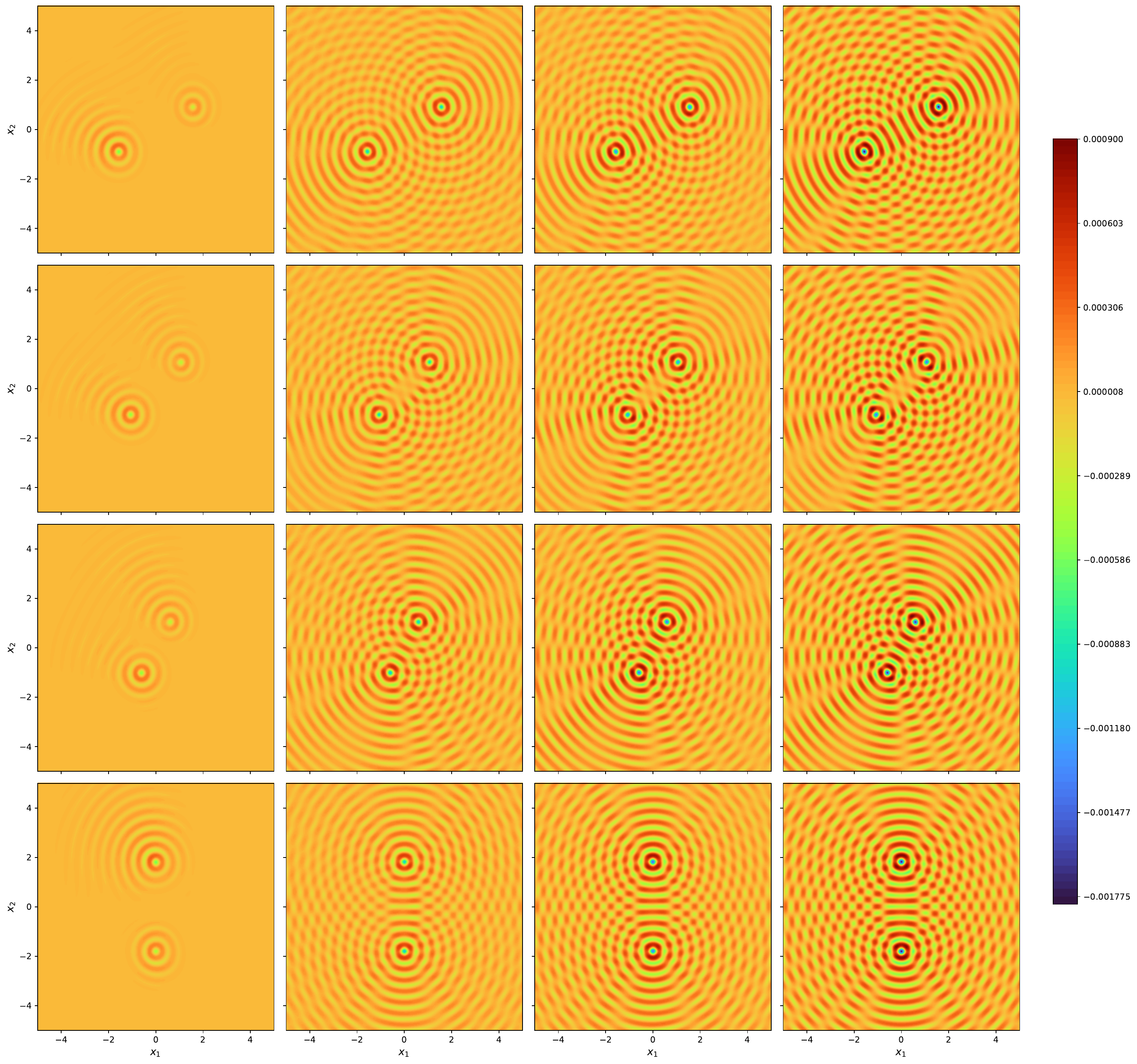}
    {\fbpinn, \mlfbpinn, \newmethod, Reference}
    {{$\bmu=(\nicefrac{\pi}{6},\,1.8)$}, {$\bmu=(\nicefrac{\pi}{4},\,1.5)$}, {$\bmu=(\nicefrac{\pi}{3},\,1.2)$}, {$\bmu=(\nicefrac{\pi}{2},\,1.8)$}}

    \caption{%
        Parametric test case with two sources from \cref{subsubsec:two_source_param_comparison} for $k \approx 14$:
        Comparison of \fbpinns, \mlfbpinns, and \newmethods,
        showing the imaginary part of the approximate solutions (left three columns)
        and of the reference solution (right column),
        for four values of the parameters $\bmu = (\mu_1, \mu_2)$ (one per row).
        All plots share the same color map.%
    }
    \label{fig:parametric_imag_k14_two_sources}

\end{figure}

The real and imaginary parts of the approximate solutions
are then depicted in
\cref{fig:parametric_real_k14_two_sources,fig:parametric_imag_k14_two_sources},
respectively, for four values of the parameters,
$\bmu \in \{(\nicefrac{\pi}{6}, 1.8), (\nicefrac{\pi}{4}, 1.5), (\nicefrac{\pi}{3}, 1.2), (\nicefrac{\pi}{2}, 1.8)\}$,
which correspond to different orientations of the pair of sources
and to different distances between them.
For the real part, all three methods capture the near field
around the two sources, whatever their position.
However, the outgoing waves obtained with \fbpinns are strongly damped,
and almost vanish a short distance away from the sources.
On the contrary, \mlfbpinns and \newmethods both capture the outgoing waves
and the interference pattern created by the two sources,
with \newmethods being visually closer to the reference solution.
The differences between the methods are even clearer on the imaginary part.
The approximation given by \fbpinns is almost zero away from the sources.
\mlfbpinns recover the waves, but with a smaller amplitude than the reference one.
\newmethods recover both the waves and their interference pattern;
the amplitude is still underestimated close to the sources,
but the solution is closer to the reference than with the other two methods.

\begin{table}[!ht]
    \centering
    \caption{%
        Parametric test case with two sources from \cref{subsubsec:two_source_param_comparison} for $k \approx 14$:
        statistics of the errors between the approximation given by each method
        and the reference solution, over $1000$ randomly sampled parameters $\bmu \in \mathcal{P}$.
        We report the mean, standard deviation (Std), minimum, and maximum of
        all error metrics defined in \cref{subsubsec:error_metrics}.
        The smallest value among the three methods is in bold.%
    }
    \label{tab:parametric_error_statistics_two_sources}
    \paramerrtable{figures/parametric/2_sources_k14/statistics_k_14.00_Nmu_1000.csv}
\end{table}

To confirm these observations,
we report in \cref{tab:parametric_error_statistics_two_sources}
statistics of the errors over $1000$ parameters
sampled uniformly at random in $\mathcal{P}$.
Since the solution has two sources, the region $D$ defined in \cref{subsubsec:error_metrics}
is now obtained by removing a disk around each of them, as
$D(\bmu) = \Omega_\mathrm{phys} \setminus \big(B(\bx_0(\bmu), n_s s) \cup B(\bx_1(\bmu), n_s s)\big)$.
On $\Omega_\mathrm{phys}$, \newmethods achieve the lowest mean errors.
As explained in \cref{subsubsec:error_metrics},
the errors on $\Omega_\mathrm{phys}$ are dominated by the near field;
in particular, the error of \fbpinns on the real part stays moderate
even though its outgoing waves are almost absent.
This is why we also report the errors on $D$.
There, the errors of \fbpinns are close to $100\%$,
which confirms that this method only captures the near field.
On $D$, \newmethods also achieve the lowest minimum and mean errors.
However, the maximum errors of \mlfbpinns and \newmethods are similar,
so that, for the hardest configurations of the two sources,
\newmethods are not significantly better than \mlfbpinns.
The amplitude errors on $D$ explain where the remaining error comes from.
The amplitude underestimated by \mlfbpinns
shows the difference between this method and \newmethods,
which supports the visual observations made in
\cref{fig:parametric_real_k14_two_sources,fig:parametric_imag_k14_two_sources}.
Since their phase errors are similar,
both \mlfbpinns and \newmethods capture the wavefronts and the interference pattern
almost correctly, and the gain brought by \newmethods lies mostly in the amplitude of the waves.

\begin{table}[!ht]
    \centering
    \caption{%
        Parametric test case with two sources from \cref{subsubsec:two_source_param_comparison} for $k \approx 14$:
        number of points $N_x$ per direction in $\Omega_\mathrm{phys}$ (FD only),
        number of dofs (counted as in \cref{tab:parametric_computation_time}),
        mean error $\varepsilon_k(D)$,
        offline and online cost of the evaluation of the solution for $1000$ randomly sampled parameters.
        The FD schemes are run on the coarsest grid whose error $\varepsilon_k(D)$
        is not larger than that of the corresponding neural approach.
    }
    \label{tab:parametric_computation_time_two_sources}
    \begin{tabular}{lrrrrr}
        \toprule
        \textbf{Method} & $\boldsymbol{N_x}$   & \textbf{dofs}                     & $\boldsymbol{\varepsilon_k(D)}$
                        & \textbf{Offline (s)} & \textbf{Online, 1000 param.\ (s)}                                                          \\
        \midrule
        \fbpinns        & ---                   & $4\,408$                          & $96.6\,\%$                      & $829.74$  & $17.94$  \\
        \mlfbpinns      & ---                   & $5\,510$                          & $46.5\,\%$                      & $1037.25$ & $24.35$  \\
        \newmethods     & ---                   & $5\,512$                          & $33.5\,\%$                      & $969.68$  & $20.70$  \\
        \midrule
        FD(\fbpinns)    & $176$                & $105\,800$                        & $96.1\,\%$                      & $1.78$    & $40.65$  \\
        FD(\mlfbpinns)  & $264$                & $236\,672$                        & $45.1\,\%$                      & $4.64$    & $88.60$  \\
        FD(\newmethods) & $320$                & $346\,112$                        & $30.8\,\%$                      & $8.83$    & $127.24$ \\
        \bottomrule
    \end{tabular}
\end{table}

\begin{figure}[!ht]
    \centering
    \begin{tikzpicture}
        \begin{axis}[
                width=0.48\linewidth,
                height=0.40\linewidth,
                xmode=log, ymode=log,
                xmin=1, xmax=100000,
                ymin=2.5, ymax=10000,
                xtick={1,10,100,1000,10000,100000},
                xticklabels={$10^0$,$10^1$,$10^2$,$10^3$,$10^4$,$10^5$},
                ytick={1,10,100,1000,10000},
                yticklabels={$10^0$,$10^1$,$10^2$,$10^3$,$10^4$},
                xlabel={Number $N$ of evaluated parameters},
                ylabel={Total cost (s)},
                legend to name=leg_parametric_two_sources,
                legend cell align=left,
                legend columns=3,
                legend style={font=\small, /tikz/every even column/.append style={column sep=0.6em}},
                grid=major,
                grid style={gray!25},
            ]
            \addplot[domain=0:5, samples=100, thick, blue]                   ({10^x}, {829.74  + 10^x*17.94/1000});
            \addlegendentry{\fbpinns}
            \addplot[domain=0:5, samples=100, thick, orange]                 ({10^x}, {1037.25 + 10^x*24.35/1000});
            \addlegendentry{\mlfbpinns}
            \addplot[domain=0:5, samples=100, thick, green!60!black]         ({10^x}, {969.68  + 10^x*20.70/1000});
            \addlegendentry{\newmethods}
            \addplot[domain=0:5, samples=100, thick, dashed, blue]           ({10^x}, {1.78    + 10^x*40.65/1000});
            \addlegendentry{FD(\fbpinns)}
            \addplot[domain=0:5, samples=100, thick, dashed, orange]         ({10^x}, {4.64    + 10^x*88.60/1000});
            \addlegendentry{FD(\mlfbpinns)}
            \addplot[domain=0:5, samples=100, thick, dashed, green!60!black] ({10^x}, {8.83    + 10^x*127.24/1000});
            \addlegendentry{FD(\newmethods)}
            \addplot[only marks, mark=*, mark size=2pt, blue]           coordinates {(36459, 1483.7)};
            \addplot[only marks, mark=*, mark size=2pt, orange]         coordinates {(16070, 1428.5)};
            \addplot[only marks, mark=*, mark size=2pt, green!60!black] coordinates {(9018, 1156.4)};
            \draw[densely dotted, thick, green!60!black] (axis cs:9018,1156.4) -- (axis cs:9018,20)
            node[anchor=east, font=\footnotesize, text=green!60!black, inner sep=2pt] {$N \approx 9020$};
            \draw[densely dotted, thick, orange] (axis cs:16070,1428.5) -- (axis cs:16070,10)
            node[anchor=east, font=\footnotesize, text=orange, inner sep=2pt] {$N \approx 16\,070$};
            \draw[densely dotted, thick, blue] (axis cs:36459,1483.7) -- (axis cs:36459,5)
            node[anchor=east, font=\footnotesize, text=blue, inner sep=2pt] {$N \approx 36\,460$};
        \end{axis}
    \end{tikzpicture}\hfill
    \begin{tikzpicture}
        \begin{axis}[
                width=0.48\linewidth,
                height=0.40\linewidth,
                xmode=log, ymode=log,
                xmin=0.75, xmax=1000,
                ymin=2000, ymax=1e9,
                xtick={1,10,100,1000,10000,100000},
                xticklabels={$10^0$,$10^1$,$10^2$,$10^3$,$10^4$,$10^5$},
                ytickten={2,3,4,5,6,7,8,9,10,11},
                yticklabels={$10^2$,$10^3$,$10^4$,$10^5$,$10^6$,$10^7$,$10^8$,$10^9$,$10^{10}$,$10^{11}$},
                xlabel={Number $N$ of evaluated parameters},
                ylabel={Total number of dofs},
                grid=major,
                grid style={gray!25},
            ]
            \addplot[domain=0:5, samples=100, thick, blue]                   ({10^x}, {4408});
            \addplot[domain=0:5, samples=100, thick, orange]                 ({10^x}, {5510});
            \addplot[domain=0:5, samples=100, thick, green!60!black]         ({10^x}, {5512});
            \addplot[domain=0:5, samples=100, thick, dashed, blue]           ({10^x}, {10^x*105800});
            \addplot[domain=0:5, samples=100, thick, dashed, orange]         ({10^x}, {10^x*236672});
            \addplot[domain=0:5, samples=100, thick, dashed, green!60!black] ({10^x}, {10^x*346112});
            \draw[densely dotted, thick, blue, Latex-Latex] (axis cs:1,4408) -- (axis cs:1,105800)
            node[anchor=west, font=\scriptsize, text=blue, inner sep=1pt] at (axis cs:1.1,22000) {$\times 24$};
            \draw[densely dotted, thick, orange, Latex-Latex] (axis cs:1,5510) -- (axis cs:1,236672)
            node[anchor=west, font=\scriptsize, text=orange, inner sep=1pt] at (axis cs:1.1,60000) {$\times 43$};
            \draw[densely dotted, thick, green!60!black, Latex-Latex] (axis cs:1,5512) -- (axis cs:1,346112)
            node[anchor=west, font=\scriptsize, text=green!60!black, inner sep=1pt] at (axis cs:1.1,850000) {$\times 63$};
        \end{axis}
    \end{tikzpicture}

    \pgfplotslegendfromname{leg_parametric_two_sources}
    \caption{%
        Parametric test case with two sources from \cref{subsubsec:two_source_param_comparison} for $k \approx 14$:
        total cost (left) and total number of stored dofs (right) of each method
        with respect to the number $N$ of evaluated parameters $\bmu$.
        Each neural approach (solid line) is compared with the FD solver of the same accuracy
        (dashed line of the same color).
        Left panel: the total cost is the offline cost plus the online cost of the $N$ evaluations;
        the dots are the break-even points.
        Right panel: the dofs are the total number of dofs stored by each method for the $N$ evaluations;
        the arrows show the ratio between the dof count of each FD solver and of the corresponding network, at $N = 1$.%
    }
    \label{fig:parametric_break_even_two_sources}
\end{figure}
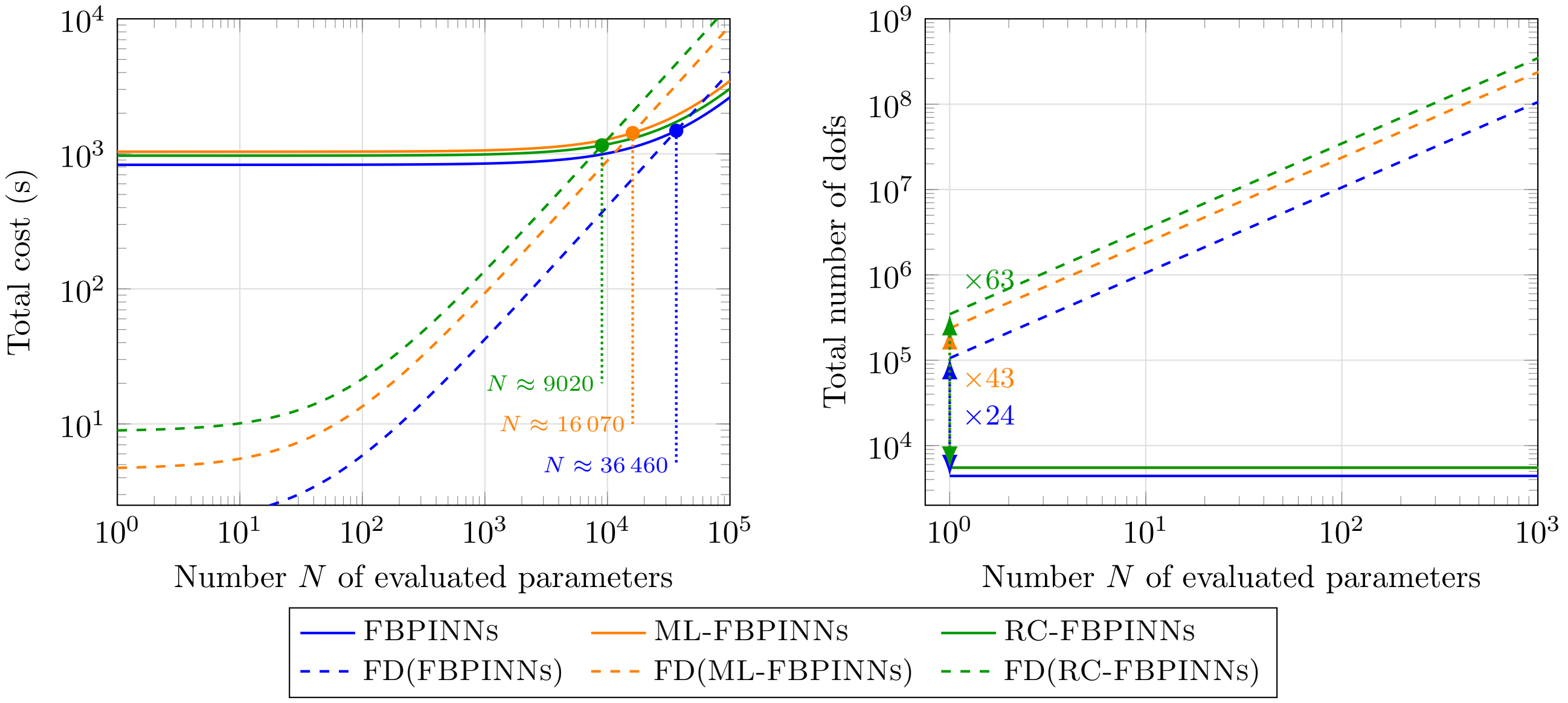

Lastly, in \cref{tab:parametric_computation_time_two_sources},
we compare the cost of the three methods
with that of the FD solver described in \cref{subsubsec:reference_solution}.
As for the problem with one source, each neural approach is compared with the FD solver of the same accuracy,
in terms of computational time and storage.
Just like before, the FD solvers have a much smaller offline cost than the three methods,
but a larger online cost.
Evaluating the neural approaches for $1000$ parameters
is up to $6$ times faster than solving the $1000$ corresponding linear systems with FD\@.
The gap is smaller than for one source,
because FD needs fewer degrees of freedom here to reach the same error.
In \cref{fig:parametric_break_even_two_sources},
we display the total cost and the total number of stored dofs of each method
with respect to the number $N$ of parameters $\bmu$.
As for one source, the dof count of the networks does not depend on $N$,
unlike FD, which is larger even for a single parameter.
For this problem, the neural approaches pay off only when the solution
is needed for several thousand configurations of the sources.
That \newmethods are more expensive than \fbpinns is expected,
since their second level is itself an \fbpinn, to which the first level is added.
This additional cost remains moderate,
given the gain in accuracy observed in \cref{tab:parametric_error_statistics_two_sources}.

\subsection{Heterogeneous Helmholtz problem}
\label{subsec:heterogeneous_comparison}

We now consider a heterogeneous medium.
We remark that this test case is not parametric,
since the heterogeneity already increases the complexity of the problem.
Hence, we will not compare computation times with FD,
as the latter would outperform the neural approaches by a large margin.
Therefore, this test case is only meant to illustrate the ability of \newmethods
to handle heterogeneous problems, and to compare them with \fbpinns and \mlfbpinns.

The heterogeneous medium is
made of a slow circular inclusion embedded in a fast background.
The inclusion $\Omega_{\mathrm{inc}} = B(\bx_c, R)$
is a disk of radius $R=1$ centered at $\bx_c = (2, 0)$.
The wave speed is
\begin{equation*}
    c(\bx) = c_{\mathrm{out}} + (c_{\mathrm{in}} - c_{\mathrm{out}}) \, \chi(\bx)
    \text{, \qquad with \quad}
    \chi(\bx) = \frac 1 2 \left( 1 - \tanh\left( \frac{\norm{\bx - \bx_c} - R}{\varepsilon} \right) \right),
\end{equation*}
where $c_{\mathrm{out}} = 4$ and $c_{\mathrm{in}} = 1$.
The function $\chi$ is a smoothed indicator function of
$\Omega_{\mathrm{inc}}$, with $\varepsilon = 0.05$.
The wavenumber is then given by
\begin{equation*}
    k(\bx) = \frac{\omega}{c(\bx)},
\end{equation*}
so that $k(\bx) \approx \omega$ inside the inclusion
and $k(\bx) \approx \nicefrac{\omega}{4}$ in the background.
The source term is given by~\eqref{eq:definition_of_source},
with a fixed center $\bmu = (-2, 0)$
and with the local wavenumber $k(\bx)$.
We take $\omega \approx 11.5$,
and, with a slight abuse of notation, we refer to this test case as $k \approx 11.5$,
which is the wavenumber inside the inclusion.
The FD reference solution is computed on a $2048 \times 2048$ grid.
The hyperparameters of the three methods are reported in \cref{sec:hyperparameters}.

\begin{figure}[!ht]
    \centering
    \includegraphics[width=0.5\linewidth]{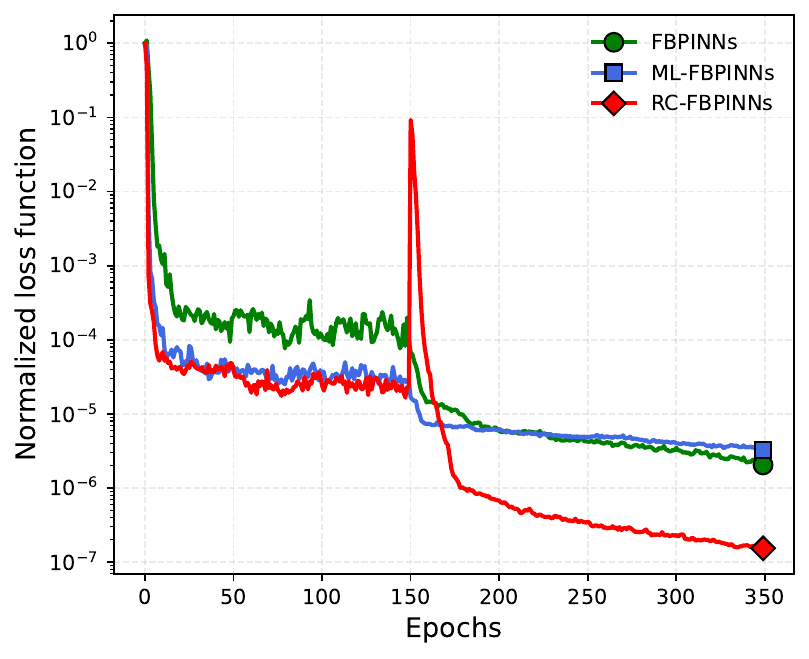}
    \caption{Heterogeneous test case from \cref{subsec:heterogeneous_comparison} for $k \approx 11.5$: Evolution of the loss function with respect to the epoch number during the optimization process, with the three methods. The starting point of the loss function is normalized to 1 for better visualization.}
    \label{fig:heterogen_loss_k_11_5}
\end{figure}

In \cref{fig:heterogen_loss_k_11_5}, we display the evolution of the loss function
during the optimization process.
For \fbpinns and \mlfbpinns, the loss function quickly reaches a plateau,
and drops when the modified source term is replaced by the correct one.
It then only decreases slowly until the end of the training.
Conversely, \newmethods train their first level until epoch $150$,
and the loss function stagnates at a level comparable to \mlfbpinns.
It exhibits a sharp peak at epoch $150$, when switching to the second level,
and then decreases significantly,
to end about one order of magnitude lower than the other two methods.

\begin{figure}[!ht]
    \centering

    \labeledgrid[col first=0.138, col last=0.791]
    {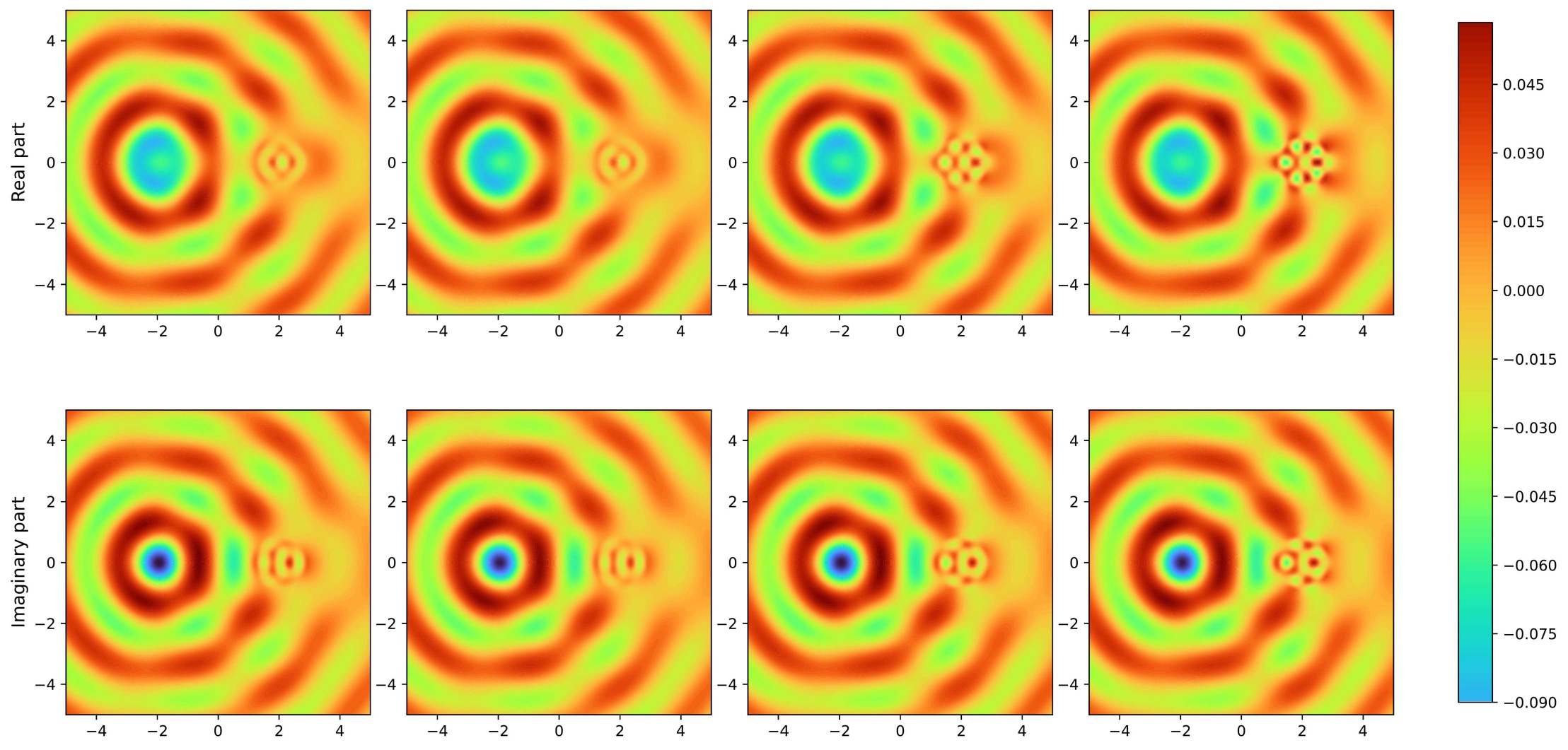}
    {\fbpinn, \mlfbpinn, \newmethod, Reference}
    {}

    \caption{%
        Heterogeneous test case from \cref{subsec:heterogeneous_comparison} for $k \approx 11.5$:
        Comparison of \fbpinns, \mlfbpinns, and \newmethods,
        showing the real part (top row) and the imaginary part (bottom row)
        of the approximate solutions (left three columns)
        and of the reference solution (right column).
        All plots share the same color map.%
    }
    \label{fig:heterogen_k_11_5}

\end{figure}

\begin{figure}[!ht]
    \centering

    \labeledgrid[col first=0.120, col last=0.855]
    {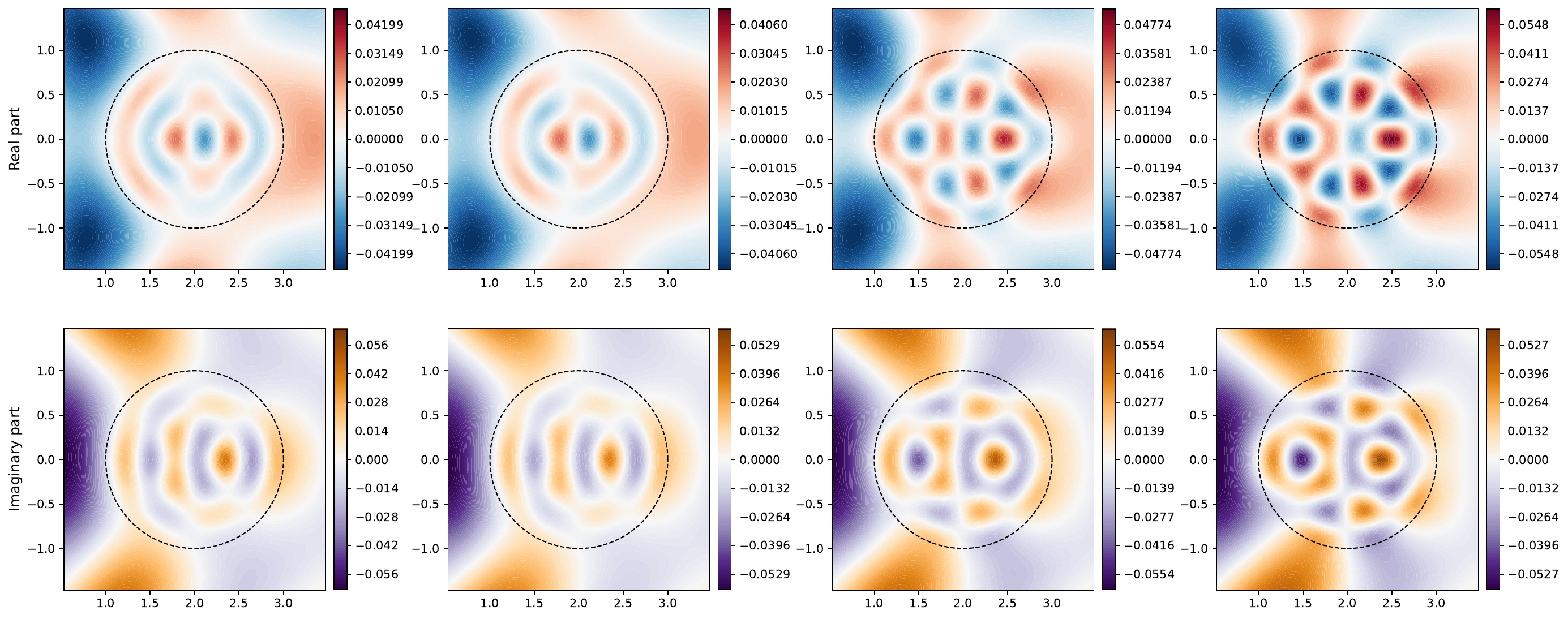}
    {\fbpinn, \mlfbpinn, \newmethod, Reference}
    {}

    \caption{%
        Heterogeneous test case from \cref{subsec:heterogeneous_comparison} for $k \approx 11.5$:
        zoom of \cref{fig:heterogen_k_11_5} on the inclusion.
        Comparison of \fbpinns, \mlfbpinns, and \newmethods,
        showing the real part (top row) and the imaginary part (bottom row)
        of the approximate solutions (first three columns)
        and of the reference solution (last column).
        The dashed circle represents the boundary of the inclusion $\Omega_{\mathrm{inc}}$.
        Each plot has its own color map.%
    }
    \label{fig:heterogen_k_11_5_zoom}

\end{figure}

Then, in \cref{fig:heterogen_k_11_5}, we display the
real and imaginary parts of the approximate and reference solutions.
Outside of the inclusion, the three approximate solutions
are visually close to the reference solution.
To highlight the finer-scale features in the inclusion,
we plot the same quantities in \cref{fig:heterogen_k_11_5_zoom},
zoomed in on the inclusion.
Inside the inclusion, the solutions obtained with \fbpinns and \mlfbpinns
do not reproduce the wave pattern of the reference solution,
and their amplitude is underestimated.
Conversely, the solution of \newmethods reproduces this pattern,
with a slightly underestimated amplitude.

\begin{table}[!ht]
    \centering
    \caption{Heterogeneous test case from \cref{subsec:heterogeneous_comparison} for $k \approx 11.5$: Comparison of errors between the approximation given by each method and the reference solution. We report the $L^2$ and $k$-weighted errors of the real (Re) and imaginary (Im) parts on the whole domain $\Omega_\mathrm{phys}$ and on the inclusion $\Omega_{\mathrm{inc}}$.}
    \label{tab:l2_errors}
    \heterrglobaltable{figures/heterogeneous/heter_errors_k_11.51.csv}
\end{table}

Lastly, in \cref{tab:l2_errors}, we report the $L^2$ and $k$-weighted errors
of the real and imaginary parts of the approximate solutions,
on the whole domain $\Omega_\mathrm{phys}$ and on the inclusion $\Omega_{\mathrm{inc}}$.
We observe that \newmethods consistently achieve the lowest errors.
Note that \mlfbpinns bring no improvement over \fbpinns on this problem.
For all methods, the errors are much larger in the inclusion,
where the wavenumber is the highest.
We observe that \newmethods improve the approximation inside the inclusion,
without fully resolving it.

\section{Conclusion}
\label{sec:conclusion}

We have introduced \newmethods, a residual-correction training strategy for multilevel
FBPINNs. The architecture is the same as that of
\mlfbpinns~\cite{multilevel}, and only the training changes. Instead of optimizing all
levels jointly, we train them one after the other. Each new level approximates the
residual of the PDE left by the levels already trained, and this residual is rescaled by
a trainable factor, setting the scale of the target seen by the
optimizer. Combined with Fourier- and Gabor-feature enrichment and with natural gradient
descent, this gives a sequence of better-scaled optimization problems.
At low wavenumbers, the three domain-decomposition architectures perform comparably
once natural gradient descent is used, and Adam fails for all of them
(\cref{subsubsec:adam_ng_comparison}).
In all the other higher-frequency test cases,
\newmethods give the most accurate approximations
when compared to \fbpinns and \mlfbpinns.

Since \newmethods and \mlfbpinns share the same ansatz, the differences between them come from the
training alone. In joint training, all levels are fitted to the same residual, which is
dominated by the near field of the source, and the outgoing waves contribute little to
the loss. In sequential training, the first level captures the dominant part of the
solution and is then frozen. The second level is trained only on what remains, and the
scaling factor brings this small remainder to a scale that the optimizer can
resolve. The experiments are consistent with this interpretation. The three methods
locate the near field equally well, and the gain of \newmethods lies in the outgoing waves.
On the heterogeneous
problem, \mlfbpinns are even slightly less accurate than \fbpinns, so the multilevel
hierarchy alone is not enough.

For the parametric problems, we also compared the cost of the trained networks with
that of a direct FD solver of matched accuracy.
For a single source
configuration, the neural approaches are not competitive in terms of computation time.
Once trained, however, \newmethods become cheaper than FD
after a certain number of parametric simulations are run;
this number is larger for the other two architectures.
Such numbers of sources are typical of frequency-domain full-waveform
inversion, where each frequency is solved for thousands of sources and the
factorization is the classical bottleneck~\cite{pratt1999,sirgue2004,marfurt1984,tournier2022geophysics}.
In this setting, a trained network has further advantages. A single network serves every
source position at a given frequency, it can be evaluated at arbitrary receiver positions
without interpolation, and its derivatives with respect to the source parameters are
obtained by automatic differentiation.

Part of this comparison depends on the implementation:
the FD solves can be parallelized,
and a higher-order scheme would need fewer points per wavelength
to reach the same accuracy.
However, a trained network can represent the solution
for a range of parameters at once
with far fewer degrees of freedom than an FD solver.
Indeed, whatever its order, a grid-based solver stores one solution vector of the size of the grid
for each configuration of the sources,
so its memory grows with the number of configurations of interest,
whereas a single network of a few thousand dofs represents them all.
The input of the network is already four-dimensional in the parametric problems above,
and we expect this advantage in dofs, rather than the gain in time,
to be the one that carries over to larger parametric settings.

This work has several limitations. All experiments are two-dimensional and use two
levels, although the method is formulated for an arbitrary number of levels. Each level
is trained once and never revisited, so an error of the coarse level can be compensated
by the finer ones but not corrected. The cost of the natural gradient step,
$\mathcal{O}(P^2 N_c) + \mathcal{O}(P^3)$ per iteration, limits the networks to a few
thousand dofs per level and explains the training times reported above.
Finally, each configuration was trained once with a fixed seed, so small differences
between methods should not be over-interpreted.

Natural next steps are the use of three or more levels and a scheme that revisits the
coarse levels after the finer ones have been trained.
It would also be interesting to modify the input or output of the network.
For instance, we tried a radial feature
enrichment, in which the squared distance $\norm{\bx-\bx_0}^2$ to the source
is added to the input of the network. It did not improve the results at high frequency,
and better ways to exploit the radial structure of the wavefield remain to be found.
One could turn to the scattered-field formulation,
commonly adopted in the geophysical literature
to avoid the point-source singularity that arises from a localized excitation,
see~\cite{song2022versatile,song2021wri}.
It consists in representing the
perturbation of the wavefield with respect to a known background solution.
Finally, testing problems where the wave speed enters the parameter vector $\bmu$ would also be of interest,
as it would give access to
sensitivities with respect to the medium, which is what an inversion requires. Together
with experiments in three dimensions on realistic velocity models, it would show whether
the break-even points reported here remain favorable at the scales of seismic imaging.

\backmatter

\bmhead{Acknowledgements}

Experiments presented in this paper were carried out using the Grid'5000 testbed,
supported by a scientific interest group hosted by Inria
and including CNRS, RENATER and several Universities as well as other organizations
(see \url{https://www.grid5000.fr}).

\section*{Statements and Declarations}

\paragraph*{Funding.} 
As part of the ``France 2030'' initiative, this work has benefited from a national grant managed by the French National Research Agency (Agence Nationale de la Recherche) attributed to the Exa-MA project of the NumPEx PEPR program, under the reference ANR-22-EXNU-0002.

\paragraph*{Competing Interests.} The authors declare that they have no competing
financial or non-financial interests that are directly or indirectly related to the work
submitted for publication.

\paragraph*{Author Contributions.} All authors contributed to the conception of the study
and to the design of the method. D.~Hrebenshchykova implemented the methods, ran the
numerical experiments and produced the figures. V.~Michel-Dansac contributed the
natural gradient and feature-enrichment components. V.~Dolean, S.~Lanteri and V.~Michel-Dansac supervised the work. The first draft was written by
D.~Hrebenshchykova, and all authors commented on and approved the final manuscript.

\paragraph*{Code Availability.} The methods are implemented in the open-source PyTorch
library Scimba~\cite{scimba}, available at \url{https://www.scimba.org/}.
The scripts reproducing the experiments of \cref{sec:numerics} will be made
publicly available upon acceptance of the paper.

\paragraph*{Data Availability.} The data supporting the figures and tables of this
article will be made publicly available upon acceptance of the paper.

\paragraph*{Use of AI Tools.} Generative AI tools were used to assist with the
writing, the literature review and the checking of the consistency of the methodology.
The authors have carefully checked all text and code, and take full responsibility for
the content of this article, both written and computational.

\begin{appendices}

    \section{Hyperparameters of the numerical experiments}
    \label{sec:hyperparameters}

    This appendix gathers the hyperparameters of all the experiments of
    \cref{sec:numerics}. It is organized by kind of setting rather than by experiment,
    so that the five cases can be compared: \cref{tab:hp_problem} holds the settings
    specific to one experiment that are not already in \cref{tab:experiment_settings},
    \cref{tab:hp_training} the training budget of every run, and
    \cref{tab:hp_optimizer} the optimizer settings and the scaling factors. The
    settings shared by all experiments are described in
    \cref{subsubsec:default_settings} and are not repeated here. In \cref{subsubsec:adam_ng_comparison},
    Adam uses $\beta = (0.9, 0.999)$ and a learning rate of $9.9 \times 10^{-3}$.

    In all tables, we label the cases as follows: (A) is the comparison of optimizers, (D) is the Dirichlet case, (P1) and (P2) are the cases with one and two sources, respectively, and (H) is the heterogeneous case.
    Moreover, \fbpinns, \mlfbpinns, and \newmethods\ are written FB, ML and RC, respectively.

    \begin{table}[!ht]
        \centering
        \small
        \caption{Settings that are specific to one experiment and are not already in
            \cref{tab:experiment_settings}.
            The first wavenumbers of the continuation are $k_1$ and $\omega_1$.
            The trainable dofs of \newmethods\ are given as
            level~$1$ $+$ level~$2$ $+$ the two real components of $\alpha^{(2)}$; they add up
            to those of \mlfbpinns\ plus two.
            In cases (A) and (D), $\alpha^{(2)}$ is not trainable and is not counted,
            so that the dofs of \newmethods\ are those of \mlfbpinns.
            The dofs include the Fourier frequencies $W$ and, when present, the trainable
            parameters of the Gabor layer.}
        \label{tab:hp_problem}
        \begin{tabular}{@{}llllc@{}}
            \toprule
            case & continuation                         & Fourier scale $\rho$                      & Gabor $k_G$
                 & trainable dofs (FB / ML / RC)                                                               \\
            \midrule
            (A)  & $10$ values, $0.57 \to 5.00$         & $k_1 \approx 0.57$                     & ---
                 & $1456$ / $1820$ / $364 + 1456$                                                              \\
            (D)  & $q \in \{2, 3, 4, 5\}$               & $\approx 7.85$ ($= k$ at $q = 2$)      & ---
                 & $6512$ / $8140$ / $1628 + 6512$                                                             \\
            (P1) & $0.57 \to 19.50$                     & $k_1 \approx 0.57$                     & $k$
                 & $4408$ / $5510$ / $1102 + 4408 + 2$                                                         \\
            (P2) & $0.57 \to 14.00$                     & $k_1 \approx 0.57$                     & $k$
                 & $4408$ / $5510$ / $1102 + 4408 + 2$                                                         \\
            (H)  & from $\omega_1 \approx 0.57$         & $\nicefrac{\omega_1}{4} \approx 0.143$
                 & $\nicefrac{\omega}{4} \approx 2.878$ & $4232$ / $5290$ / $1058 + 4232 + 2$                  \\
            \bottomrule
        \end{tabular}
    \end{table}

    \begin{table}[!ht]
        \centering
        \small
        \caption{Training budget of every run in \cref{sec:numerics}.
            The three phases are the pre-training with the modified source~\eqref{eq:wrong_rhs},
            the training with the true source $g$, and, for
            \newmethods\ only, the training of the correction level. The values of $N_c$ in the
            last two phases are those of the final wavenumber, and they are smaller at the
            earlier continuation steps (see \cref{subsubsec:default_settings}). In case (A) the two
            values separated by a slash are the NGD and the Adam settings. In case (D) there is
            no pre-training, and the values in parentheses are those used at each continuation
            step $q \in \{2, 3, 4\}$; the networks of \cref{fig:dirichlet_L_5} were instead
            given a strict $17$-second budget, which came to $20$, $15$ and $10 + 18$ epochs.
            A number in square brackets after an epoch count is the split into blocks of
            \cref{alg:newmethod_trainable_alpha}, $K_{\alpha^{(2)}}$ blocks of equal length,
            each followed by $E_{\alpha^{(2)}} = 10$ Adam steps on $\alpha^{(2)}$.}
        \label{tab:hp_training}
        \begin{tabular}{@{}llrrrrrr@{}}
            \toprule
                 &                                      & \multicolumn{2}{c}{pre-training} & \multicolumn{2}{c}{main training}
                 & \multicolumn{2}{c}{correction level}                                                                                                                                                \\
            \cmidrule(lr){3-4}\cmidrule(lr){5-6}\cmidrule(l){7-8}
            case & method                               & epochs                           & $N_c$                             & epochs        & $N_c$             & epochs        & $N_c$             \\
            \midrule
            (A)  & FB                                   & $200$/$100$                      & $3000$                            & $600$/$1200$  & $14003$           & ---           & ---               \\
                 & ML                                   & $200$/$100$                      & $3000$                            & $600$/$1200$  & $14003$           & ---           & ---               \\
                 & RC                                   & $100$/$100$                      & $3000$                            & $100$/$100$   & $3000$            & $600$/$1100$  & $14003$           \\
            \addlinespace
            (D)  & FB                                   & ---                              & ---                               & $200$ ($150$) & $20000$ ($15000$) & ---           & ---               \\
                 & ML                                   & ---                              & ---                               & $200$ ($150$) & $20000$ ($15000$) & ---           & ---               \\
                 & RC                                   & ---                              & ---                               & $50$ ($50$)   & $10000$ ($10000$) & $150$ ($100$) & $20000$ ($15000$) \\
            \addlinespace
            (P1) & FB                                   & $150$                            & $3000$                            & $600$         & $43008$           & ---           & ---               \\
                 & ML                                   & $150$                            & $3000$                            & $600$         & $43008$           & ---           & ---               \\
                 & RC                                   & $50$                             & $3000$                            & $100$         & $3000$            & $600$ [$8$]   & $43008$           \\
            \addlinespace
            (P2) & FB                                   & $50$                             & $3000$                            & $700$         & $32007$           & ---           & ---               \\
                 & ML                                   & $150$                            & $3000$                            & $600$         & $32007$           & ---           & ---               \\
                 & RC                                   & $50$                             & $3000$                            & $100$         & $3000$            & $600$ [$8$]   & $32007$           \\
            \addlinespace
            (H)  & FB                                   & $150$                            & $5000$                            & $200$         & $47295$           & ---           & ---               \\
                 & ML                                   & $150$                            & $5000$                            & $200$         & $47295$           & ---           & ---               \\
                 & RC                                   & $50$                             & $5000$                            & $100$         & $5000$            & $200$ [$4$]   & $47295$           \\
            \bottomrule
        \end{tabular}
    \end{table}

    \begin{table}[!ht]
        \centering
        \small
        \caption{Optimizer settings and scaling factors of every run in
            \cref{sec:numerics}.
            For cases (P1), (P2) and (H),
            we use the Levenberg-Marquardt strategy of \cref{subsubsec:default_settings} for the Gram matrix,
            where $\Lambda$ is initialized to some value and has a given floor $\Lambda_{\min}$.
            The column $K_{\alpha^{(2)}}$ gives the number of blocks of
            \cref{alg:newmethod_trainable_alpha}; a dash in that column means the scaling
            factor is not trainable and is given by~\eqref{eq:alpha_l}.
            For trainable $\alpha^{(2)}$, Adam is used with a learning rate
            $10^{-2}\max(1, |a_0|)$ for each of its real and imaginary parts, $a_0$ being the
            initial value of that part.
            The cases (A) and (D) are not reported because they use a fixed $\Lambda$ and a non-trainable $\alpha^{(2)}$.}
        \label{tab:hp_optimizer}
        \begin{tabular}{@{}lllllr@{}}
            \toprule
            case & method               & initial $\Lambda$  & $\Lambda_{\min}$
                 & final $\alpha^{(2)}$ & $K_{\alpha^{(2)}}$                                                   \\
            \midrule
            (P1) & FB                   & $10^{-1}$          & $10^{-5}$        & ---                    & --- \\
                 & ML                   & $10^{-2}$          & $10^{-9}$        & ---                    & --- \\
                 & RC                   & $10^{-2}$          & $10^{-5}$        & $0.0380 + 0.0393\,\iu$ & $8$ \\
            \addlinespace
            (P2) & FB                   & $10^{-1}$          & $10^{-5}$        & ---                    & --- \\
                 & ML                   & $10^{-1}$          & $10^{-3}$        & ---                    & --- \\
                 & RC                   & $10^{-4}$          & $10^{-10}$       & $0.167 + 0.154\,\iu$   & $8$ \\
            \addlinespace
            (H)  & FB                   & $10^{-2}$          & $10^{-9}$        & ---                    & --- \\
                 & ML                   & $10^{-2}$          & $10^{-10}$       & ---                    & --- \\
                 & RC                   & $10^{-2}$          & $10^{-10}$       & $0.109 + 0.0595\,\iu$  & $4$ \\
            \bottomrule
        \end{tabular}
    \end{table}

\end{appendices}

\bibliography{references}

\end{document}